\documentclass[11pt]{article}

\usepackage[a4paper,margin=1in]{geometry}
\usepackage{amsmath,amssymb,amsthm}
\numberwithin{equation}{section}
\usepackage{bm}
\usepackage{hyperref}
\usepackage{algorithm}
\usepackage{algpseudocode}
\usepackage{graphicx}
\usepackage{subcaption}
\usepackage{float}
\usepackage{cite}

\newcommand{\x}{\mathbf{x}}
\newcommand{\ii}{\mathrm{i}}

\newtheorem{theorem}{Theorem}[section]
\newtheorem{lemma}[theorem]{Lemma}
\newtheorem{proposition}[theorem]{Proposition}
\newtheorem{corollary}[theorem]{Corollary}
\newtheorem{problem}[theorem]{Problem}
\theoremstyle{remark}
\newtheorem{remark}[theorem]{Remark}

\title{A Carleman--Picard Framework for Inverse Initial-Data Recovery\\
in $K$-Component Coupled Nonlinear Schr\"odinger Systems}

\author{
Navaraj Neupane\\
\small Department of Mathematics and Statistics, UNC Charlotte, Charlotte, NC 28223, USA\\
\small \texttt{nneupan2@charlotte.edu}
}

\date{}

\begin{document}

\maketitle

\begin{abstract}
We propose a Carleman--Picard framework for the inverse recovery of initial data in coupled nonlinear Schr\"odinger systems from lateral Neumann measurements. A finite-dimensional time reduction converts the inverse problem into an overdetermined elliptic system for the temporal modal coefficients. For the resulting coupled nonlinear operator, we derive an explicit Lipschitz bound that is free of combinatorial factors in the number of components and in the truncation level, and we combine it with a componentwise Carleman estimate to construct a globally convergent reconstruction map. We prove that this map is a strict contraction for sufficiently large Carleman parameter and therefore converges from any initial guess in the admissible set to a unique fixed point. We further establish uniqueness for the truncated reduced Cauchy problem and stability with respect to noisy boundary data without additional structural assumptions on the noise. The stability of the reconstructed initial state follows directly from the modal estimate. In three synthetic tests for the two-component Manakov system, the reconstruction errors are $4$--$11\%$. Noise of up to $20\%$ in the time-dependent Neumann data changes them by less than one percentage point. The Picard iteration converges from random initial guesses. In the tested configurations with cross-phase modulation, the coupled reconstruction is clearly more accurate than decoupled scalar reconstructions.
\end{abstract}

\section{Introduction}

Let $d \geq 1$, let $\Omega \subset \mathbb{R}^d$ be a bounded domain with smooth boundary, let $T>0$, and let $K \geq 1$ be an integer. We consider the $K$-component coupled nonlinear Schr\"odinger system
\begin{equation}
\begin{cases}
\ii\,\partial_t u_j
+\Delta u_j
+\left(\displaystyle\sum_{k=1}^K \gamma_{jk}|u_k|^2\right)u_j
=0,
& (\x,t)\in\Omega\times(0,T),
\\[1mm]
u_j(\x,t)=0,
& (\x,t)\in\partial\Omega\times(0,T),
\\[1mm]
u_j(\x,0)=g_j(\x),
& \x\in\Omega,
\end{cases}
\qquad j=1,\dots,K,
\label{eq:system1}
\end{equation}
where $u_j:\Omega\times(0,T)\to\mathbb{C}$ denotes the $j$-th wave field and
$g_j:\Omega\to\mathbb{C}$ is its unknown initial state. The nonlinear interactions are prescribed by the real coupling matrix
\[
\Gamma=(\gamma_{jk})_{j,k=1}^K\in\mathbb{R}^{K\times K}.
\]
The diagonal coefficient $\gamma_{jj}$ governs the self-phase modulation of the $j$-th component, whereas an off-diagonal coefficient $\gamma_{jk}$, $j\neq k$, describes the cross-phase modulation exerted by component $k$ on component $j$.

A central special case is the two-component Manakov-type system. Setting $K=2$ and
\[
\Gamma=
\begin{pmatrix}
1 & \kappa\\
\kappa & 1
\end{pmatrix},
\qquad \kappa\in\mathbb{R},
\]
reduces \eqref{eq:system1} to
\begin{equation}
\begin{cases}
\ii\,\partial_t u_1+\Delta u_1+
\left(|u_1|^2+\kappa|u_2|^2\right)u_1=0,
\\[1mm]
\ii\,\partial_t u_2+\Delta u_2+
\left(\kappa|u_1|^2+|u_2|^2\right)u_2=0.
\end{cases}
\label{eq:system2}
\end{equation}
The choice $\kappa=1$ gives the Manakov system
\cite{Manakov1974}. In one space dimension, this system is
integrable and supports vector solitons whose collisions can
redistribute energy between the two components
\cite{RadhakrishnanLakshmananHietarinta1997}.
Our reconstruction method does not rely on integrability,
and the numerical experiments are conducted in two space
dimensions. Systems of the form \eqref{eq:system2} describe the two polarization components of light in birefringent optical fibers, where the self- and cross-phase-modulation coefficients in general differ, and systems with $K\geq2$ components arise in wavelength-division-multiplexed fiber transmission \cite{Menyuk1987,Agrawal2019}. Coupled cubic systems of the form \eqref{eq:system1} also describe mixtures of Bose--Einstein condensates in several hyperfine states \cite{HoShenoy1996,MyattEtAl1997,PitaevskiiStringari2016}; see \cite{KevrekidisFrantzeskakis2016} for a survey of coupled nonlinear Schr\"odinger models. When $\kappa=0$, the two equations decouple into independent scalar cubic nonlinear Schr\"odinger equations of the type considered in \cite{NeupaneNguyen2026NLS}, and the scalar model of \cite{NeupaneNguyen2026NLS} is contained in \eqref{eq:system1} with $K=1$ and $\Gamma=(1)$. The forward theory of cubic Schr\"odinger equations is classical; see, for instance, \cite{Cazenave2003,SulemSulem1999}.

Assuming that \eqref{eq:system1} admits a sufficiently regular solution on $\Omega\times(0,T)$, we consider the following inverse problem.

\begin{problem}[Inverse initial-data problem]
Given the lateral Neumann data
\begin{equation}
f_j(\x,t)
:=
\partial_\nu u_j(\x,t),
\qquad
(\x,t)\in\partial\Omega\times(0,T),
\qquad
j=1,\dots,K,
\label{eq:data}
\end{equation}
reconstruct the initial vector field
\[
g(\x)
=
\big(g_1(\x),\dots,g_K(\x)\big)^\top,
\qquad
\x\in\Omega.
\]
\end{problem}

In applications, the initial states $g_j$ describe the system when the observation starts, but they are rarely accessible to direct measurement, whereas the lateral data \eqref{eq:data} can be recorded on the boundary; once $g$ is known, $u$ follows from the forward problem \eqref{eq:system1}. The components cannot, in general, be recovered one at a time. Through the cross-phase terms $\gamma_{jk}|u_k|^2u_j$, the data of each component depend on the initial states of all components, and after time-dimensional reduction the modal equation of one component involves the modal coefficients of all components. The reduced nonlinear operator therefore acts on the full vector of modal coefficients, and the scalar reconstruction of \cite{NeupaneNguyen2026NLS} cannot simply be applied componentwise.

Inverse problems for Schr\"odinger equations have been studied extensively, many of them by the Bukhgeim--Klibanov method \cite{BukhgeimKlibanov1981,Klibanov1992}; see \cite{Klibanov2013,KlibanovLi2021,Isakov2017,Yamamoto2025} for surveys and monographs. For the linear equation, Lipschitz stability of a potential from a single lateral Neumann measurement was proved in \cite{BaudouinPuel2002}, with extensions to degenerate weights, discontinuous or variable principal coefficients and nonconservative lower-order terms in \cite{MercadoOssesRosier2008,BaudouinMercado2008,YuanYamamoto2010,LasieckaTriggianiZhang2004}; stability for electric and electromagnetic potentials was obtained in \cite{BellassouedChoulli2010,BellassouedKianSoccorsi2016,KianSoccorsi2019,HuangKianSoccorsiYamamoto2019}, and two potentials were reconstructed simultaneously in \cite{CarrilloMercadoMorales2026}. For nonlinear Schr\"odinger equations, coefficients have been determined from boundary data in the stationary \cite{KrupchykUhlmann2023,LaiZhou2023} and the time-dependent \cite{LaiLuZhou2024,ArrepuZhou2026} settings. These works recover coefficients, whereas here $\Gamma$ is known and the unknown is the initial state. For the linear equation, the initial state is determined through boundary observability \cite{LasieckaTriggianiZhang2004,TenenbaumTucsnak2009}, which gives uniqueness and stability but no reconstruction method for nonlinear models; for integrable matrix nonlinear Schr\"odinger equations on a semi-strip it was recovered by Weyl--Titchmarsh methods \cite{Sakhnovich2015}, and for the scalar cubic equation by a Carleman--Picard method \cite{NeupaneNguyen2026NLS}.

Our approach belongs to the Carleman-based numerical methods for nonlinear inverse problems, which include convexification \cite{Klibanov1997,BeilinaKlibanov2012,KlibanovLi2021,KlibanovLeNguyenSullivanNguyen2022,LeLeNguyen2024} and the convergent Carleman-based algorithm of \cite{BaudouinDeBuhanErvedoza2017} for the wave equation. In the Carleman contraction principle \cite{LeNguyen2022,Nguyen2023,NguyenKlibanov2022}, the nonlinearity is frozen at the current iterate and the next iterate minimizes a Carleman-weighted quadratic functional; the resulting map is a contraction, so the Picard iteration converges from any initial guess in the admissible set. Combined with time-dimensional reduction in a polynomial--exponential basis \cite{Klibanov2017,TrongEtAl2025}, this principle has been applied to parabolic, hyperbolic and elliptic problems \cite{Le2023,NguyenNguyenTruong2022,DangNguyenVu2024,AbneyEtAl2025,NguyenNguyenVu2026}, to nonlinear transport with memory \cite{NeupaneNguyen2026Transport} and to the Navier--Stokes equations with an unknown body force \cite{NguyenNguyen2026}. Time-reduced methods have also been developed for unknown damping coefficients \cite{LeNguyenNguyenPark2024} and, with quasi-reversibility \cite{Nguyen2019}, for elasticity \cite{TrongEtAl2025}, Maxwell's equations \cite{LeEtAl2025} and Navier--Stokes equations \cite{VanLeNguyen2026}. Unlike \cite{Sakhnovich2015}, our approach does not rely on integrability and allows a general real coupling matrix $\Gamma$. To the best of our knowledge, this is the first Carleman--Picard reconstruction for an inverse initial-data problem in a coupled nonlinear Schr\"odinger system.

The principal analytical step is a Lipschitz estimate for the coupled modal nonlinearity. We bound the nonlinear product in the time variable and return to modal coordinates through Bessel's inequality and Parseval's identity, which gives a constant that depends only on the norms of $\Gamma$ and on a uniform bound for the truncated field, with no combinatorial factor in the number of components or the truncation level. Combined with a componentwise Carleman estimate, it yields a Carleman--Picard map that is a strict contraction for a sufficiently large Carleman parameter $\lambda$; the threshold separates into a contribution of the coupling and one of the temporal differentiation matrix, which we quantify. In numerical experiments for the two-component system, as the cross-phase coefficient $\kappa$ increases from $0.5$ to $2$, the coupled reconstruction keeps the error between $4.0\%$ and $4.4\%$, whereas a reconstruction that ignores the coupling gives errors from $7.5\%$ to $31\%$.

The remainder of the paper is organized as follows.
Section \ref{sec:prelim} derives the time-reduced real-valued elliptic
system, establishes the structure and growth of the temporal
differentiation matrix, and recalls the Carleman estimate used in the
analysis.
Section \ref{sec:framework} establishes the Lipschitz estimate for the
coupled modal nonlinearity and develops the Carleman--Picard contraction
framework, including uniqueness for the truncated reduced Cauchy problem.
Section \ref{sec:recon} presents the reconstruction formula and stability
estimates for the reduced solution and the reconstructed initial data. Section \ref{sec:numerics} provides the numerical validation, and Section \ref{sec:conclusion} concludes the paper.

\section{Preliminaries}
\label{sec:prelim}

\subsection{Time-dimensional reduction}
\label{sec:reduction}

For the derivation and analysis below, fix $s>d/2+2$ and assume
that the forward problem \eqref{eq:system1} admits a solution
\[
u=(u_1,\ldots,u_K)^\top
\in
\left[
C^1([0,T];L^2(\Omega))
\cap
C([0,T];H^s(\Omega)\cap H_0^1(\Omega))
\right]^K.
\]
This regularity justifies the boundary traces, time differentiation,
and temporal projections used below, and ensures that the projected
modal coefficients belong to $H^s(\Omega)$.

We employ the Legendre polynomial--exponential basis
$\{\Psi_n\}_{n\geq0}$ introduced in \cite{TrongEtAl2025} and used in \cite{NeupaneNguyen2026NLS}. Let
\[
\Psi_n(t)=e^tQ_n(t),
\]
where $\{Q_n\}_{n\geq0}$ denotes the family of orthonormal shifted
Legendre polynomials on $(0,T)$. Then $\{\Psi_n\}_{n\geq0}$ is
orthonormal with respect to the weighted inner product
\[
\langle v,w\rangle_{e^{-2t}}
:=
\int_0^T e^{-2t}v(t) \overline{w(t)}\,dt,
\qquad
\|v\|_{e^{-2t}}^2
:=
\int_0^T e^{-2t}|v(t)|^2\,dt .
\]

For each component $u_j$, define the $(N+1)$-mode truncation
\begin{equation}
u_j^N(\x,t)
:=
\sum_{n=0}^N u_{j,n}(\x)\Psi_n(t),
\qquad
j=1,\dots,K,
\label{eq:truncated}
\end{equation}
where
\begin{equation}
u_{j,n}(\x)
=
\int_0^T
e^{-2t}u_j(\x,t)\Psi_n(t)\,dt,
\qquad
n=0,\dots,N,
\label{eq:modalcoeff}
\end{equation}
are the corresponding projection coefficients. Differentiating
\eqref{eq:truncated} with respect to time gives
\[
\partial_tu_j^N(\x,t)
=
\sum_{n=0}^N
u_{j,n}(\x)\Psi_n'(t).
\]

Multiplying the $j$-th equation of~\eqref{eq:system1}
by $e^{-2t}\Psi_m(t)$, integrating over $(0,T)$, and
expressing the result in terms of $u^N$ give, for
$m=0,\ldots,N$,
\begin{equation}
\Delta u_{j,m}
+
\ii\sum_{n=0}^N s_{mn}u_{j,n}
+
\mathcal{N}_{j,m}(U)
=
\mathcal E_{j,m}^{N},
\qquad
\x\in\Omega,
\qquad
j=1,\dots,K,
\label{eq:reduced5}
\end{equation}
where
\[
\mathcal E_{j,m}^{N}
:=
\int_0^T e^{-2t}
\left[
\ii\partial_t(u_j^N-u_j)
+\mathcal F_j(u^N)-\mathcal F_j(u)
\right]\Psi_m(t)\,dt,
\]
and
\[
\mathcal F_j(z)
:=
\left(\sum_{k=1}^{K}\gamma_{jk}|z_k|^2\right)z_j,
\qquad z\in\mathbb C^K,
\qquad
\mathcal F:=(\mathcal F_1,\ldots,\mathcal F_K)^\top.
\]
The term $\mathcal E_{j,m}^{N}$ accounts for the temporal
truncation error.
Also,
\begin{equation}
s_{mn}
:=
\int_0^T
e^{-2t}\Psi_n'(t)\Psi_m(t)\,dt.
\label{eq:smn}
\end{equation}
We collect these coefficients in the real matrix
\begin{equation}
S_N
:=
(s_{mn})_{m,n=0}^N
\in
\mathbb{R}^{(N+1)\times(N+1)}.
\label{eq:SN}
\end{equation}

The following lemma identifies the structure of $S_N$ and quantifies its
growth in $N$ and $T$. It is used in Section \ref{sec:framework} to make
the contraction threshold explicit.

\begin{lemma}
\label{lem:DN}
Let $S_N$ be as in \eqref{eq:SN}. Then
\[
S_N=I_{N+1}+D_N,
\qquad
(D_N)_{mn}=\int_0^T Q_m(t)Q_n'(t)\,dt,
\]
and the entries of $D_N$ are
\begin{equation}
(D_N)_{mn}
=
\begin{cases}
\dfrac{2}{T}\sqrt{(2m+1)(2n+1)}, & m<n \text{ and } n-m \text{ odd},\\[2mm]
0, & \text{otherwise}.
\end{cases}
\label{eq:DN-entries}
\end{equation}
Consequently
\begin{equation}
\|D_N\|_2
\ \le\
\|D_N\|_F
\ =\
\frac{(N+1)\sqrt{N(N+2)}}{T}
\ =\
\frac{(N+1)\sqrt{(N+1)^2-1}}{T}
\ <\
\frac{(N+1)^2}{T},
\label{eq:DN-norm}
\end{equation}
with no unspecified constant.
\end{lemma}

\begin{proof}
Since $\Psi_n=e^tQ_n$, one has $\Psi_n'=e^t(Q_n+Q_n')$ and hence
$e^{-2t}\Psi_n'\Psi_m=(Q_n+Q_n')Q_m$. Integrating over $(0,T)$ and using the
orthonormality of $\{Q_n\}$ in $L^2(0,T)$ gives
$s_{mn}=\delta_{mn}+\int_0^TQ_mQ_n'\,dt$, which is the stated decomposition.

For the entries, write $Q_n(t)=\sqrt{(2n+1)/T}\,P_n(\xi)$ with
$\xi=2t/T-1$, where $P_n$ is the Legendre polynomial on $[-1,1]$. Changing
variables,
\[
\int_0^T Q_mQ_n'\,dt
=
\frac{\sqrt{(2m+1)(2n+1)}}{T}
\int_{-1}^{1}P_m(\xi)P_n'(\xi)\,d\xi .
\]
The expansion $P_n'=\sum_{m<n,\,n-m\ \mathrm{odd}}(2m+1)P_m$ together with
$\int_{-1}^1P_m^2\,d\xi=2/(2m+1)$ gives
$\int_{-1}^1P_mP_n'\,d\xi=2$ when $m<n$ and $n-m$ is odd, and $0$ otherwise.
This proves \eqref{eq:DN-entries}.

Finally, for each $n\ge1$,
\[
\sum_{\substack{m<n\\ n-m\ \mathrm{odd}}}(2m+1)
=
\frac{n(n+1)}{2},
\]
as one checks separately for $n$ odd (where $m$ runs over the even integers
below $n$) and for $n$ even (where $m$ runs over the odd ones); both cases
give the same value. Hence
\[
\|D_N\|_F^2
=
\frac{4}{T^2}
\sum_{n=1}^{N}(2n+1)\,\frac{n(n+1)}{2}
=
\frac{2}{T^2}\sum_{n=1}^{N}n(n+1)(2n+1)
=
\frac{N(N+1)^2(N+2)}{T^2},
\]
using $\sum_{n=1}^{N}n(n+1)(2n+1)=\tfrac12 N(N+1)^2(N+2)$. Taking square
roots gives \eqref{eq:DN-norm}.
\end{proof}

\begin{remark}
\label{rem:DN-strict}
The Frobenius bound in \eqref{eq:DN-norm} is strict for every $N\ge2$:
equality $\|A\|_2=\|A\|_F$ holds only if $\operatorname{rank}A\le1$, whereas
$\operatorname{rank}D_N=N$ by \eqref{eq:DN-entries}. The size of the gap is
not quantified here.
\end{remark}

For each component, let
\[
U_j
:=
(u_{j,0},\dots,u_{j,N})^\top
\in\mathbb{C}^{N+1},
\]
and stack the component vectors as
\[
U
:=
(U_1,\dots,U_K)^\top
\in
\mathbb{C}^{K(N+1)}.
\]
The linear modal contribution in the $j$-th component of
\eqref{eq:reduced5} is then $\ii S_NU_j$.

We next derive the nonlinear modal term. Since the coupling in
\eqref{eq:system1} is of Kerr type,
\[
\left(
\sum_{k=1}^K\gamma_{jk}|u_k|^2
\right)u_j
=
\sum_{k=1}^K
\gamma_{jk}\,
u_j\,\overline{u_k}\,u_k.
\]
Because the basis functions $\Psi_n$ are real-valued,
\[
\overline{u_k^N}(\x,t)
=
\sum_{r=0}^N
\overline{u_{k,r}(\x)}\,\Psi_r(t).
\]
Hence
\[
u_j^N\overline{u_k^N}u_k^N
=
\sum_{n,r,\ell=0}^N
u_{j,n}\,
\overline{u_{k,r}}\,
u_{k,\ell}\,
\Psi_n\Psi_r\Psi_\ell.
\]
Projecting this expression against
$e^{-2t}\Psi_m(t)$ gives
\begin{equation}
\mathcal{N}_{j,m}(U)
=
\sum_{k=1}^K
\gamma_{jk}
\sum_{n,r,\ell=0}^N
c_{mnr\ell}\,
u_{j,n}\,
\overline{u_{k,r}}\,
u_{k,\ell},
\label{eq:Njm}
\end{equation}
where
\begin{equation}
c_{mnr\ell}
:=
\int_0^T
e^{-2t}
\Psi_m(t)\Psi_n(t)\Psi_r(t)\Psi_\ell(t)\,dt.
\label{eq:cmnrl}
\end{equation}
Thus the conjugation acts only on the complex modal coefficient
$u_{k,r}$ and not on the real time basis.

Equivalently, and this is the form used in Sections~\ref{sec:lipschitz}
and~\ref{sec:recon},
\begin{equation}
\mathcal{N}_{j,m}(U)
=
\big\langle \mathcal F_j(u^N),\,\Psi_m\big\rangle_{e^{-2t}},
\label{eq:Pj}
\end{equation}
so that the modal nonlinearity is the time projection of the pointwise
nonlinearity $\mathcal F_j$ evaluated at the truncated field
$u^N=(u_1^N,\dots,u_K^N)$.

For the two-component coupling
\[
\Gamma
=
\begin{pmatrix}
1 & \kappa\\
\kappa & 1
\end{pmatrix},
\]
for example,
\[
\mathcal{N}_{1,m}(U)
=
\sum_{n,r,\ell=0}^N
c_{mnr\ell}
\left(
u_{1,n}\overline{u_{1,r}}u_{1,\ell}
+
\kappa\,
u_{1,n}\overline{u_{2,r}}u_{2,\ell}
\right),
\]
with the analogous expression for $\mathcal{N}_{2,m}(U)$.

The projected \eqref{eq:reduced5}, including the residual
$\mathcal E^N$, is an exact identity for the temporal projection
of the PDE solution. The residual vanishes when each component
$u_j$ belongs to $\operatorname{span}\{\Psi_0,\ldots,\Psi_N\}$.
For reconstruction, we neglect this unknown residual and solve
the resulting approximate reduced system. Its contribution
to the reconstruction error is accounted for in Section \ref{sec:recon}.

Let
\[
\boldsymbol{\mathcal{N}}_{K,N}(U)
:=
\big(
\mathcal{N}_{1,0}(U),\dots,\mathcal{N}_{1,N}(U),
\dots,
\mathcal{N}_{K,0}(U),\dots,\mathcal{N}_{K,N}(U)
\big)^\top.
\]
Define
\begin{equation}
A_{K,N}
:=
I_K\otimes(\ii S_N)
\in
\mathbb{C}^{K(N+1)\times K(N+1)}.
\label{eq:AKN}
\end{equation}
The matrix $A_{K,N}$ is block diagonal with $K$ identical blocks
$\ii S_N$. In particular, the coupling matrix $\Gamma$ does not enter
$A_{K,N}$; all cross-component interactions are contained in
$\boldsymbol{\mathcal{N}}_{K,N}$.

The measured Neumann data \eqref{eq:data} are projected onto the same
time basis by setting
\begin{equation}
F_{j,m}(\x)
:=
\int_0^T
e^{-2t}f_j(\x,t)\Psi_m(t)\,dt,
\qquad
m=0,\dots,N,
\label{eq:Fjm}
\end{equation}
and
\begin{equation}
F_N
:=
\big(
F_{1,0},\dots,F_{1,N},
\dots,
F_{K,0},\dots,F_{K,N}
\big)^\top
\in
\mathbb{C}^{K(N+1)}.
\label{eq:FN}
\end{equation}
Neglecting the unknown temporal truncation residual gives
the approximate reduced Cauchy problem
\begin{equation}
\begin{cases}
\Delta U+A_{K,N}U+\boldsymbol{\mathcal{N}}_{K,N}(U)=0,
& \x\in\Omega,
\\[1mm]
U=0,
& \x\in\partial\Omega,
\\[1mm]
\partial_\nu U=F_N,
& \x\in\partial\Omega.
\end{cases}
\label{eq:reduced7}
\end{equation}
Thus \eqref{eq:reduced7} is an overdetermined elliptic Cauchy problem
for the modal coefficient vector $U$.

For the Carleman analysis, we rewrite \eqref{eq:reduced7} as a
real-valued system. Write
\[
u_{j,n}=p_{j,n}+\ii q_{j,n},
\]
and, for each $j$, set
\[
p_j=(p_{j,0},\dots,p_{j,N})^\top,
\qquad
q_j=(q_{j,0},\dots,q_{j,N})^\top.
\]
We then introduce
\begin{equation}
V
:=
(p_1^\top,q_1^\top,\dots,p_K^\top,q_K^\top)^\top
\in
\mathbb{R}^{2K(N+1)}.
\label{eq:Vreal}
\end{equation}

Since $S_N$ is real,
\[
\ii S_N(p_j+\ii q_j)
=
-S_Nq_j+\ii S_Np_j.
\]
Therefore multiplication by $\ii S_N$ is represented in real coordinates
by
\begin{equation}
S_{N,\mathbb R}
:=
\begin{pmatrix}
0 & -S_N\\
S_N & 0
\end{pmatrix}
\in
\mathbb{R}^{2(N+1)\times2(N+1)},
\label{eq:SNR}
\end{equation}
and hence
\begin{equation}
\widetilde{A}_{K,N}
:=
I_K\otimes S_{N,\mathbb R}
\in
\mathbb{R}^{2K(N+1)\times2K(N+1)}.
\label{eq:AKNreal}
\end{equation}
Throughout, a subscript or superscript $\mathbb R$ denotes the
real-coordinate representation of a complex object; it is not to be
confused with the amplitude bound $R$ introduced in
Section \ref{sec:framework}.

Let $\boldsymbol{\mathcal{N}}_{K,N}^{\mathbb R}$ denote the real-coordinate representation of
$\boldsymbol{\mathcal{N}}_{K,N}$. Likewise, define
\begin{equation}
F_{N,\mathbb R}
:=
\big(
\operatorname{Re}F_{1,0},\dots,\operatorname{Re}F_{1,N},
\operatorname{Im}F_{1,0},\dots,\operatorname{Im}F_{1,N},
\dots,
\operatorname{Re}F_{K,0},\dots,\operatorname{Re}F_{K,N},
\operatorname{Im}F_{K,0},\dots,\operatorname{Im}F_{K,N}
\big)^\top.
\label{eq:FNR}
\end{equation}
The ordering of $F_{N,\mathbb R}$ is chosen to agree exactly with that of $V$.

In real coordinates, the approximate reduced Cauchy
problem \eqref{eq:reduced7} becomes
\begin{equation}
\begin{cases}
\Delta V
+
\widetilde{A}_{K,N}V
+
\boldsymbol{\mathcal{N}}_{K,N}^{\mathbb R}(V)
=
0,
& \x\in\Omega,
\\[1mm]
V=0,
& \x\in\partial\Omega,
\\[1mm]
\partial_\nu V=F_{N,\mathbb R},
& \x\in\partial\Omega.
\end{cases}
\label{eq:reduced8}
\end{equation}
This real-valued overdetermined elliptic system is the starting point
for the Carleman--Picard reconstruction developed below.

\subsection{Carleman estimate}
\label{sec:carleman}

We recall the Carleman estimate used in the contraction analysis. Let
$\x_0\in\mathbb{R}^d\setminus\overline{\Omega}$ and $r(\x):=|\x-\x_0|$.
By \cite[Corollary 2.3]{NeupaneNguyen2026NLS}, there exist $\beta_0>0$
and, for every $\beta\geq\beta_0$, constants $\lambda_0=\lambda_0(\beta)>0$
and $C_0>0$, depending only on $\beta$, $\x_0$, $\Omega$ and $d$, such
that the scalar Carleman estimate holds for all $\lambda\geq\lambda_0$
and all real-valued $v\in C^2(\overline{\Omega})$ with
$v|_{\partial\Omega}=0$. Throughout the paper we fix $s>\frac d2+2$ (see
Section \ref{sec:lipschitz}), so that
$H^s(\Omega)\hookrightarrow C^2(\overline\Omega)$. Summing the scalar
estimate over the $2K(N+1)$ components of
$V\in[H^s(\Omega)]^{2K(N+1)}$ with $V|_{\partial\Omega}=0$ gives
\begin{equation}
\begin{aligned}
\int_\Omega
e^{2\lambda r^{-\beta}}
|\Delta V|^2\,d\x
\geq{}&
C_0
\int_\Omega
e^{2\lambda r^{-\beta}}
\left(
\lambda^3|V|^2
+
\lambda|\nabla V|^2
\right)\,d\x
-
C_0\lambda
\int_{\partial\Omega}
e^{2\lambda r^{-\beta}}
|\partial_\nu V|^2\,d\sigma,
\end{aligned}
\label{eq:carleman10}
\end{equation}
with the same constant $C_0$, which therefore does not depend on $K$,
$N$, $V$ or $\lambda$. The constant $C_0$ is fixed throughout.

\section{The Carleman--Picard Contraction Framework}
\label{sec:framework}

Throughout this section, $s>\frac d2+2$ is fixed as above, and we fix $M>0, R>0$.

By the Sobolev embedding
\[
H^s(\Omega)\hookrightarrow C^2(\overline{\Omega})
\hookrightarrow L^\infty(\Omega),
\]
there exists a constant $C_s>0$, depending only on $s$, $d$, and
$\Omega$, such that
\begin{equation}
|V(\x)|\leq C_s\|V\|_{[H^s(\Omega)]^{2K(N+1)}}
\qquad \text{for a.e. }\x\in\Omega .
\label{eq:Cs}
\end{equation}

For $V\in[H^s(\Omega)]^{2K(N+1)}$ let $U=(U_1,\dots,U_K)$ be the
associated complex modal vector and
\[
u_j^N(\x,t)=\sum_{n=0}^N u_{j,n}(\x)\Psi_n(t),
\qquad j=1,\dots,K,
\]
the corresponding truncated field. Define
\begin{equation}
\mathcal{H}_K
:=
\left\{
V\in[H^s(\Omega)]^{2K(N+1)}
:
V|_{\partial\Omega}=0,\;
\|V\|_{[H^s(\Omega)]^{2K(N+1)}}\leq M
\right\},
\label{eq:HK}
\end{equation}
and let
\begin{equation}
\mathcal{H}_K^R
:=
\left\{
V\in\mathcal{H}_K
:
\max_{1\le j\le K}\ \sup_{(\x,t)\in\Omega\times(0,T)}|u_j^N(\x,t)|\leq R
\right\}.
\label{eq:HKR}
\end{equation}
Thus $\mathcal{H}_K^R$ carries, in addition to the $H^s$ bound, a uniform
bound on the amplitude of the truncated field. All results of this
section and of Section \ref{sec:recon} are stated on $\mathcal{H}_K^R$.

\begin{remark}[$\mathcal H_K^R$ is a complete admissible set]
\label{rem:HKR-convex}
The map
\[
V\longmapsto
\max_j\ \sup_{\x,t}|u_j^N(\x,t)|
\]
is a maximum of seminorms of $V$ and is therefore convex; moreover it is
continuous on $[H^s(\Omega)]^{2K(N+1)}$ because $s>\frac d2+2$ gives
$H^s(\Omega)\hookrightarrow C(\overline\Omega)$ and the coefficients
$\Psi_n$ are fixed and bounded on $[0,T]$. Hence the additional constraint
in \eqref{eq:HKR} defines a closed convex subset of $\mathcal H_K$, and
$\mathcal H_K^R$ is nonempty (it contains $V=0$), closed, bounded, and
convex in $[H^s(\Omega)]^{2K(N+1)}$.
\end{remark}

\begin{remark}
The amplitude bound is compatible with the $H^s$ bound. By the
Cauchy--Schwarz inequality, \eqref{eq:Cs} and $|P_n|\le1$ on $[-1,1]$,
\[
|u_j^N(\x,t)|\le C_sM\Lambda_N,
\qquad
\Lambda_N:=\sup_{t\in[0,T]}\Big(\sum_{n=0}^{N}|\Psi_n(t)|^2\Big)^{1/2}
=\frac{e^T(N+1)}{\sqrt T},
\]
so $\mathcal H_K^R=\mathcal H_K$ whenever $R\ge C_sMe^T(N+1)/\sqrt T$.
This bound may overestimate the amplitude; in the analysis below, $R$ is
a prescribed a priori bound and the Lipschitz estimate is stated in terms
of $R$.
\end{remark}

\subsection{Lipschitz estimate for the coupled modal nonlinearity}
\label{sec:lipschitz}

We use the matrix infinity norm
\begin{equation}
\|\Gamma\|_\infty
:=
\max_{1\leq j\leq K}
\sum_{k=1}^K|\gamma_{jk}|,
\label{eq:Gammainfty}
\end{equation}
write $|\Gamma|:=(|\gamma_{jk}|)_{j,k=1}^K$ for the entrywise modulus, and
set
\begin{equation}
\Gamma_\sharp
:=
\max\big\{\|\Gamma\|_\infty,\ \||\Gamma|\|_2\big\},
\label{eq:Gammasharp}
\end{equation}
where $\|\cdot\|_2$ is the spectral norm. For symmetric $\Gamma$ one has
$\||\Gamma|\|_2\le\|\Gamma\|_\infty$ and hence
$\Gamma_\sharp=\|\Gamma\|_\infty$.

\begin{lemma}[Lipschitz estimate for the modal nonlinearity]
\label{lem:lipschitz}
The map $\boldsymbol{\mathcal{N}}_{K,N}^{\mathbb R}$ is Lipschitz on $\mathcal{H}_K^R$ with constant
\begin{equation}
L_{K,N}
=
R^2\left(\|\Gamma\|_\infty+2\||\Gamma|\|_2\right)
\ \leq\
3\,\Gamma_\sharp R^2 ,
\label{eq:lipconst}
\end{equation}
that is, for all $V,\widehat V\in\mathcal{H}_K^R$,
\begin{equation}
\left|
\boldsymbol{\mathcal{N}}_{K,N}^{\mathbb R}(V)(\x)
-
\boldsymbol{\mathcal{N}}_{K,N}^{\mathbb R}(\widehat V)(\x)
\right|
\leq
L_{K,N}
\left|V(\x)-\widehat V(\x)\right|
\label{eq:lip12}
\end{equation}
for a.e.\ $\x\in\Omega$. In particular, for a fixed uniform truncated-field
bound $R$, the constant $L_{K,N}$ contains no explicit combinatorial
dependence on the number of components $K$ or on the truncation level $N$;
dependence on $K$ may enter only through the norms of the coupling matrix
$\Gamma$. Moreover,
\begin{equation}
|\mathcal F(a)-\mathcal F(b)|
\le
L_{K,N}\,|a-b|
\qquad\text{for all } a,b\in\mathbb C^K
\text{ with } \max_{1\le j\le K}\max\{|a_j|,|b_j|\}\le R .
\label{eq:F-lip}
\end{equation}
\end{lemma}

\begin{proof}
Fix $\x\in\Omega$ and suppress it from the notation. Let $U,\widehat U$ be the
complex modal vectors associated with $V,\widehat V$, and let
\[
d_j(t):=u_j^N(t)-\widehat u_j^N(t),
\qquad j=1,\dots,K .
\]
We prove this in five steps:

\emph{Step 1 (Bessel).}
By \eqref{eq:Pj}, $\mathcal N_{j,m}(U)$ is the projection of $\mathcal F_j(u^N)$
onto $\Psi_m$. Since $\{\Psi_m\}_{m\ge0}$ is orthonormal for
$\langle\cdot,\cdot\rangle_{e^{-2t}}$, Bessel's inequality gives, for each $j$,
\begin{equation}
\sum_{m=0}^N
\big|\mathcal N_{j,m}(U)-\mathcal N_{j,m}(\widehat U)\big|^2
\ \le\
\big\|\mathcal F_j(u^N)-\mathcal F_j(\widehat u^N)\big\|_{e^{-2t}}^2 .
\label{eq:bessel-step}
\end{equation}
No factor of $N$ is generated here: the triple modal sum in \eqref{eq:Njm}
is never expanded.

\emph{Step 2 (pointwise cubic telescoping).}
For each fixed $t$, the identity
\[
a_1a_2a_3-b_1b_2b_3
=
(a_1-b_1)a_2a_3+b_1(a_2-b_2)a_3+b_1b_2(a_3-b_3)
\]
applied with
$a_1=u_j^N$, $a_2=\overline{u_k^N}$, $a_3=u_k^N$ and the corresponding hatted
quantities, together with the amplitude bound
$|u_j^N|,|\widehat u_j^N|\le R$ valid on $\mathcal H_K^R$, yields
\[
\left|
u_j^N\overline{u_k^N}u_k^N
-
\widehat u_j^N\overline{\widehat u_k^N}\widehat u_k^N
\right|
\le
R^2\big(|d_j(t)|+2|d_k(t)|\big).
\]
Summing against $|\gamma_{jk}|$ and writing
$\mathbf d(t):=\big(|d_1(t)|,\dots,|d_K(t)|\big)^\top\in\mathbb R^K$,
\begin{equation}
\big|\mathcal F_j(u^N(t))-\mathcal F_j(\widehat u^N(t))\big|
\le
R^2
\Big(
\|\Gamma\|_\infty|d_j(t)|
+
2\big(|\Gamma|\,\mathbf d(t)\big)_j
\Big).
\label{eq:pointwise-P}
\end{equation}

\emph{Step 3 (Minkowski in $j$).}
Taking the Euclidean norm over $j=1,\dots,K$ in \eqref{eq:pointwise-P} and
using the triangle inequality in $\ell^2(\{1,\dots,K\})$,
\begin{align}
\left(
\sum_{j=1}^K
\big|\mathcal F_j(u^N(t))-\mathcal F_j(\widehat u^N(t))\big|^2
\right)^{1/2}
&\le
R^2
\Big(
\|\Gamma\|_\infty\,|\mathbf d(t)|
+
2\,\big\||\Gamma|\,\mathbf d(t)\big\|
\Big)
\nonumber\\
&\le
R^2
\Big(
\|\Gamma\|_\infty+2\||\Gamma|\|_2
\Big)
|\mathbf d(t)| .
\label{eq:minkowski-step}
\end{align}
No additional combinatorial factor in $K$ is introduced in this step: the
first term is controlled by $\|\Gamma\|_\infty|\mathbf d(t)|$, while the
second is controlled by $\||\Gamma|\|_2|\mathbf d(t)|$. Any dependence on the
number of components is therefore carried only through the norms of the
coupling matrix. Steps 2 and 3 use only the amplitude bound at the fixed
time $t$; with $u^N(t)$ and $\widehat u^N(t)$ replaced by arbitrary
$a,b\in\mathbb C^K$ satisfying $\max_j\max\{|a_j|,|b_j|\}\le R$, they
prove \eqref{eq:F-lip}.

\emph{Step 4 (Parseval).}
Multiplying the square of \eqref{eq:minkowski-step} by $e^{-2t}$, integrating
over $(0,T)$, and combining with \eqref{eq:bessel-step},
\[
\sum_{j=1}^K\sum_{m=0}^N
\big|\mathcal N_{j,m}(U)-\mathcal N_{j,m}(\widehat U)\big|^2
\le
L_{K,N}^2
\sum_{k=1}^K
\big\|d_k\big\|_{e^{-2t}}^2 .
\]
Because $\{\Psi_n\}_{n=0}^N$ is orthonormal for
$\langle\cdot,\cdot\rangle_{e^{-2t}}$ and
$d_k=\sum_{n=0}^N(u_{k,n}-\widehat u_{k,n})\Psi_n$, Parseval gives
\[
\big\|d_k\big\|_{e^{-2t}}^2
=
\sum_{n=0}^N|u_{k,n}-\widehat u_{k,n}|^2,
\qquad\text{hence}\qquad
\sum_{k=1}^K\big\|d_k\big\|_{e^{-2t}}^2
=
\big|U-\widehat U\big|^2 .
\]
Therefore
\[
\big|\boldsymbol{\mathcal N}_{K,N}(U)-\boldsymbol{\mathcal N}_{K,N}(\widehat U)\big|
\le
L_{K,N}\,\big|U-\widehat U\big| .
\]

\emph{Step 5 (realification).}
The map $\mathbb C^{K(N+1)}\to\mathbb R^{2K(N+1)}$ used to define $V$ and
$\boldsymbol{\mathcal N}_{K,N}^{\mathbb R}$ is an isometry, so
$|U-\widehat U|=|V-\widehat V|$ and
$|\boldsymbol{\mathcal N}_{K,N}(U)-\boldsymbol{\mathcal N}_{K,N}(\widehat U)|
=|\boldsymbol{\mathcal N}_{K,N}^{\mathbb R}(V)-\boldsymbol{\mathcal N}_{K,N}^{\mathbb R}(\widehat V)|$.
This gives \eqref{eq:lip12}.
\end{proof}

Consequently, for every $\lambda$ and $\beta$,
\begin{equation}
\int_\Omega
e^{2\lambda r^{-\beta}}
\left|
\boldsymbol{\mathcal{N}}_{K,N}^{\mathbb R}(V)
-
\boldsymbol{\mathcal{N}}_{K,N}^{\mathbb R}(\widehat V)
\right|^2
\,d\x
\leq
L_{K,N}^2
\int_\Omega
e^{2\lambda r^{-\beta}}
|V-\widehat V|^2
\,d\x .
\label{eq:lip13}
\end{equation}

\begin{remark}[Comparison with the mode-by-mode estimate]
\label{rem:comparison}
Estimating each modal interaction coefficient in \eqref{eq:Njm}
separately introduces combinatorial factors in $K$ and $N$ and the
constant $\max_{m,n,r,\ell}|c_{mnr\ell}|$. Estimating the product in time
first and returning to modal coordinates through Bessel's inequality and
Parseval's identity avoids both. For $K=1$, the estimate gives
$L_{1,N}=3|\gamma_{11}|R^2$, which is independent of $N$ for fixed $R$.
\end{remark}

\subsection{The Carleman--Picard contraction map}
\label{sec:picard}

We assume that the measured data satisfy
$f_j\in L^2(\partial\Omega\times(0,T))$,
$j=1,\ldots,K$. For $\beta\geq\beta_0$, $\lambda\geq\lambda_0$,
$\epsilon>0$, and $\varphi\in\mathcal{H}_K^R$, define
\begin{align}
J_{K,\varphi}^{\lambda,\epsilon}(V)
:={}&
\int_\Omega
e^{2\lambda r^{-\beta}}
\left|
\Delta V
+
\widetilde A_{K,N}V
+
\boldsymbol{\mathcal{N}}_{K,N}^{\mathbb R}(\varphi)
\right|^2
\,d\x
\nonumber\\
&+
\lambda^3
\int_{\partial\Omega}
e^{2\lambda r^{-\beta}}
\left|
\partial_\nu V-F_{N,\mathbb R}
\right|^2
\,d\sigma
+
\epsilon
\|V\|_{[H^s(\Omega)]^{2K(N+1)}}^2.
\label{eq:functional15}
\end{align}
The associated Carleman--Picard map is
\begin{equation}
\mathcal{T}_{\lambda,\epsilon}^K(\varphi)
:=
\operatorname*{argmin}_{V\in\mathcal{H}_K^R}
J_{K,\varphi}^{\lambda,\epsilon}(V).
\label{eq:picardmap}
\end{equation}

\begin{proposition}
\label{prop:minimizer}
For every $\varphi\in\mathcal{H}_K^R$,
$\beta\geq\beta_0$, $\lambda\geq\lambda_0$,
and $\epsilon>0$, the functional
$J_{K,\varphi}^{\lambda,\epsilon}$ admits a unique minimizer
over $\mathcal{H}_K^R$.
\end{proposition}

\begin{proof}
By Remark \ref{rem:HKR-convex}, the set $\mathcal{H}_K^R$ is nonempty,
closed, convex, and bounded in the Hilbert space
$[H^s(\Omega)]^{2K(N+1)}$; hence it is weakly compact. Also, for a fixed $\varphi\in\mathcal{H}_K^R$, the functional
$J_{K,\varphi}^{\lambda,\epsilon}$ is convex and continuous and hence it is weakly lower semicontinuous.

Existence of a minimizer follows from the direct method of the
calculus of variations. Since $\epsilon>0$, the term
\[
\epsilon
\|V\|_{[H^s(\Omega)]^{2K(N+1)}}^2
\]
is strictly convex in $V$, and therefore
$J_{K,\varphi}^{\lambda,\epsilon}$ is strictly convex.
The minimizer is thus unique.
\end{proof}

We next establish the contraction property of
$\mathcal{T}_{\lambda,\epsilon}^K$.
Since
\[
\widetilde A_{K,N}=I_K\otimes S_{N,\mathbb R},
\]
and since the block form \eqref{eq:SNR} preserves the spectral norm, its
Euclidean operator norm satisfies
\[
\|\widetilde A_{K,N}\|
=
\|S_{N,\mathbb R}\|
=
\|S_N\| .
\]
We therefore set
\begin{equation}
C_A
:=
\|\widetilde A_{K,N}\|^2
=
\|S_{N,\mathbb R}\|^2
=
\|S_N\|^2,
\label{eq:CA}
\end{equation}
which is independent of $K$, and define
\begin{equation}
c_*
:=
\min
\left\{
\frac{C_0}{4},
\frac12
\right\}.
\label{eq:cstar}
\end{equation}

For fixed $\lambda$, $\epsilon$, and $\beta$, introduce the norm
\begin{align}
\|V\|_{\lambda,\epsilon}^2
:={}&
\int_\Omega
e^{2\lambda r^{-\beta}}
|V|^2\,d\x
+
2
\int_{\partial\Omega}
e^{2\lambda r^{-\beta}}
|\partial_\nu V|^2\,d\sigma
\nonumber\\
&+
\frac{2\epsilon}{\lambda^3}
\|V\|_{[H^s(\Omega)]^{2K(N+1)}}^2.
\label{eq:weightednorm}
\end{align}

Define
\begin{equation}
\lambda_1
:=
\max
\left\{
\lambda_0,\,
\left(
\frac{4C_A}{C_0}
\right)^{1/3},\,
\left(
\frac{C_0}{2}
\right)^{1/2},\,
\left(
\frac{L_{K,N}^2}{c_*}
\right)^{1/3}
\right\}.
\label{eq:lambda1}
\end{equation}

\begin{theorem}[Carleman contraction]
\label{thm:contraction}
Let $\epsilon>0$, $\beta\geq\beta_0$, and $\lambda>\lambda_1$. Then, for all $\varphi,\psi\in\mathcal{H}_K^R$,
\begin{equation}
\left\|
\mathcal{T}_{\lambda,\epsilon}^K(\varphi)
-
\mathcal{T}_{\lambda,\epsilon}^K(\psi)
\right\|_{\lambda,\epsilon}
\leq
q_\lambda
\|\varphi-\psi\|_{\lambda,\epsilon},
\qquad
q_\lambda
:=
\frac{L_{K,N}}
{\sqrt{c_*}\,\lambda^{3/2}}
<1.
\label{eq:contraction17}
\end{equation}
Hence $\mathcal{T}_{\lambda,\epsilon}^K$ is a strict contraction on $\mathcal{H}_K^R$ and has a unique fixed point $V_{\lambda,\epsilon}\in\mathcal{H}_K^R$; moreover, for every $V^{(0)}\in\mathcal{H}_K^R$, the iteration
\begin{equation}
V^{(k+1)}
=
\mathcal{T}_{\lambda,\epsilon}^K(V^{(k)})
\label{eq:picarditeration}
\end{equation}
converges to $V_{\lambda,\epsilon}$.
\end{theorem}

\begin{proof}
Let
\[
W
:=
\mathcal{T}_{\lambda,\epsilon}^K(\varphi),
\qquad
\widehat W
:=
\mathcal{T}_{\lambda,\epsilon}^K(\psi),
\qquad
H
:=
W-\widehat W.
\]
By \eqref{eq:picardmap}, both $W$ and $\widehat W$ belong to
$\mathcal{H}_K^R$.

Because $\mathcal{H}_K^R$ is convex, the variational inequality for the
minimizer $W$, tested in the direction $-H$, gives
\begin{align}
0\geq{}&
\int_\Omega
e^{2\lambda r^{-\beta}}
\left\langle
\Delta W
+
\widetilde A_{K,N}W
+
\boldsymbol{\mathcal{N}}_{K,N}^{\mathbb R}(\varphi),
\,
\Delta H
+
\widetilde A_{K,N}H
\right\rangle
\,d\x
\nonumber\\
&+
\lambda^3
\int_{\partial\Omega}
e^{2\lambda r^{-\beta}}
\left\langle
\partial_\nu W-F_{N,\mathbb R},
\partial_\nu H
\right\rangle
\,d\sigma
+
\epsilon
\langle W,H\rangle_{[H^s]^{2K(N+1)}}.
\label{eq:varW}
\end{align}
Similarly, the variational inequality for $\widehat W$, tested in
the direction $H$, yields the corresponding reverse inequality.
Subtracting the two inequalities gives
\begin{align}
&
\int_\Omega
e^{2\lambda r^{-\beta}}
\left\langle
\Delta H
+
\widetilde A_{K,N}H
+
\boldsymbol{\mathcal{N}}_{K,N}^{\mathbb R}(\varphi)
-
\boldsymbol{\mathcal{N}}_{K,N}^{\mathbb R}(\psi),
\,
\Delta H
+
\widetilde A_{K,N}H
\right\rangle
\,d\x
\nonumber\\
&\qquad
+
\lambda^3
\int_{\partial\Omega}
e^{2\lambda r^{-\beta}}
|\partial_\nu H|^2
\,d\sigma
+
\epsilon
\|H\|_{[H^s]^{2K(N+1)}}^2
\leq0.
\label{eq:vardiff}
\end{align}

Hence
\begin{align}
&
\int_\Omega
e^{2\lambda r^{-\beta}}
\left|
\Delta H+\widetilde A_{K,N}H
\right|^2
\,d\x
+
\lambda^3
\int_{\partial\Omega}
e^{2\lambda r^{-\beta}}
|\partial_\nu H|^2
\,d\sigma
+
\epsilon
\|H\|_{[H^s]^{2K(N+1)}}^2
\nonumber\\
&\qquad\leq
-
\int_\Omega
e^{2\lambda r^{-\beta}}
\left\langle
\boldsymbol{\mathcal{N}}_{K,N}^{\mathbb R}(\varphi)
-
\boldsymbol{\mathcal{N}}_{K,N}^{\mathbb R}(\psi),
\,
\Delta H+\widetilde A_{K,N}H
\right\rangle
\,d\x.
\label{eq:residualineq}
\end{align}

Using
\[
|\langle a,b\rangle|
\leq
\frac12|a|^2+\frac12|b|^2
\]
and multiplying the resulting inequality by $2$, we obtain
\begin{align}
&
\int_\Omega
e^{2\lambda r^{-\beta}}
\left|
\Delta H+\widetilde A_{K,N}H
\right|^2
\,d\x
+
2\lambda^3
\int_{\partial\Omega}
e^{2\lambda r^{-\beta}}
|\partial_\nu H|^2
\,d\sigma
\nonumber\\
&\qquad
+
2\epsilon
\|H\|_{[H^s]^{2K(N+1)}}^2
\leq
\int_\Omega
e^{2\lambda r^{-\beta}}
\left|
\boldsymbol{\mathcal{N}}_{K,N}^{\mathbb R}(\varphi)
-
\boldsymbol{\mathcal{N}}_{K,N}^{\mathbb R}(\psi)
\right|^2
\,d\x.
\label{eq:youngineq}
\end{align}
Since $\varphi,\psi\in\mathcal H_K^R$, Lemma \ref{lem:lipschitz} and
\eqref{eq:lip13} give
\begin{align}
&
\int_\Omega
e^{2\lambda r^{-\beta}}
\left|
\Delta H+\widetilde A_{K,N}H
\right|^2
\,d\x
+
2\lambda^3
\int_{\partial\Omega}
e^{2\lambda r^{-\beta}}
|\partial_\nu H|^2
\,d\sigma
\nonumber\\
&\qquad
+
2\epsilon
\|H\|_{[H^s]^{2K(N+1)}}^2
\leq
L_{K,N}^2
\int_\Omega
e^{2\lambda r^{-\beta}}
|\varphi-\psi|^2
\,d\x.
\label{eq:afterlip}
\end{align}

Using
\[
|a+b|^2
\geq
\frac12|a|^2-|b|^2
\]
together with
\[
|\widetilde A_{K,N}H|^2
\leq
C_A|H|^2,
\]
we obtain
\begin{align}
&
\frac12
\int_\Omega
e^{2\lambda r^{-\beta}}
|\Delta H|^2
\,d\x
-
C_A
\int_\Omega
e^{2\lambda r^{-\beta}}
|H|^2
\,d\x
\nonumber\\
&\qquad
+
2\lambda^3
\int_{\partial\Omega}
e^{2\lambda r^{-\beta}}
|\partial_\nu H|^2
\,d\sigma
+
2\epsilon
\|H\|_{[H^s]^{2K(N+1)}}^2
\nonumber\\
&\qquad\leq
L_{K,N}^2
\int_\Omega
e^{2\lambda r^{-\beta}}
|\varphi-\psi|^2
\,d\x.
\label{eq:extractlap}
\end{align}

Since $W,\widehat W\in\mathcal{H}_K^R$,
\[
H|_{\partial\Omega}=0.
\]
Applying the Carleman estimate \eqref{eq:carleman10} to $H$ gives
\begin{align}
\frac12
\int_\Omega
e^{2\lambda r^{-\beta}}
|\Delta H|^2
\,d\x
\geq{}&
\frac{C_0}{2}
\int_\Omega
e^{2\lambda r^{-\beta}}
\left(
\lambda^3|H|^2
+
\lambda|\nabla H|^2
\right)
\,d\x
\nonumber\\
&-
\frac{C_0\lambda}{2}
\int_{\partial\Omega}
e^{2\lambda r^{-\beta}}
|\partial_\nu H|^2
\,d\sigma.
\label{eq:carlemanH}
\end{align}
Substituting \eqref{eq:carlemanH} into
\eqref{eq:extractlap} and dropping the nonnegative gradient term
yields
\begin{align}
&
\left(
\frac{C_0\lambda^3}{2}
-
C_A
\right)
\int_\Omega
e^{2\lambda r^{-\beta}}
|H|^2
\,d\x
\nonumber\\
&\qquad
+
\left(
2\lambda^3
-
\frac{C_0\lambda}{2}
\right)
\int_{\partial\Omega}
e^{2\lambda r^{-\beta}}
|\partial_\nu H|^2
\,d\sigma
+
2\epsilon
\|H\|_{[H^s]^{2K(N+1)}}^2
\nonumber\\
&\qquad\leq
L_{K,N}^2
\int_\Omega
e^{2\lambda r^{-\beta}}
|\varphi-\psi|^2
\,d\x.
\label{eq:beforeabsorb}
\end{align}

By the definition of $\lambda_1$,
\[
\frac{C_0\lambda^3}{2}-C_A
\geq
\frac{C_0\lambda^3}{4},
\]
and
\[
2\lambda^3-\frac{C_0\lambda}{2}
\geq
\lambda^3.
\]
Therefore,
\begin{align}
&
\frac{C_0}{4}
\lambda^3
\int_\Omega
e^{2\lambda r^{-\beta}}
|H|^2
\,d\x
+
\lambda^3
\int_{\partial\Omega}
e^{2\lambda r^{-\beta}}
|\partial_\nu H|^2
\,d\sigma
\nonumber\\
&\qquad
+
2\epsilon
\|H\|_{[H^s]^{2K(N+1)}}^2
\leq
L_{K,N}^2
\int_\Omega
e^{2\lambda r^{-\beta}}
|\varphi-\psi|^2
\,d\x.
\label{eq:absorbed}
\end{align}

Using
\[
c_*
=
\min
\left\{
\frac{C_0}{4},
\frac12
\right\},
\]
the left-hand side satisfies
\[
\text{LHS of \eqref{eq:absorbed}}
\geq
c_*\lambda^3
\|H\|_{\lambda,\epsilon}^2.
\]
Hence
\[
c_*\lambda^3
\|H\|_{\lambda,\epsilon}^2
\leq
L_{K,N}^2
\int_\Omega
e^{2\lambda r^{-\beta}}
|\varphi-\psi|^2
\,d\x
\leq
L_{K,N}^2
\|\varphi-\psi\|_{\lambda,\epsilon}^2.
\]
Taking square roots gives
\[
\|H\|_{\lambda,\epsilon}
\leq
\frac{L_{K,N}}
{\sqrt{c_*}\lambda^{3/2}}
\|\varphi-\psi\|_{\lambda,\epsilon}.
\]
Since
\[
H
=
\mathcal{T}_{\lambda,\epsilon}^K(\varphi)
-
\mathcal{T}_{\lambda,\epsilon}^K(\psi),
\]
this proves \eqref{eq:contraction17}.

It remains only to justify the application of the Banach fixed-point
theorem. For fixed $\lambda$, $\beta$, and $\epsilon>0$, the norm
\eqref{eq:weightednorm} is equivalent to the standard
$[H^s(\Omega)]^{2K(N+1)}$ norm on $\mathcal{H}_K^R$. Indeed,
\[
\|V\|_{\lambda,\epsilon}^2
\geq
\frac{2\epsilon}{\lambda^3}
\|V\|_{[H^s(\Omega)]^{2K(N+1)}}^2,
\]
while the reverse inequality follows from boundedness of the
Carleman weight, the embedding
$H^s(\Omega)\hookrightarrow L^2(\Omega)$, and the continuity of the
normal-derivative trace
\[
H^s(\Omega)\longrightarrow L^2(\partial\Omega).
\]
Since $\mathcal{H}_K^R$ is closed in
$[H^s(\Omega)]^{2K(N+1)}$, it is complete under
$\|\cdot\|_{\lambda,\epsilon}$.
The Banach fixed-point theorem therefore yields the unique fixed
point $V_{\lambda,\epsilon}$ and convergence of
\eqref{eq:picarditeration} from every
$V^{(0)}\in\mathcal{H}_K^R$.
\end{proof}

\begin{remark}[Dependence of the contraction threshold]
\label{rem:threshold}
With the estimate \eqref{eq:lipconst}, the contribution of the nonlinearity
to the threshold \eqref{eq:lambda1} is
\[
\left(\frac{L_{K,N}^2}{c_*}\right)^{1/3}
\;\lesssim\;
\Gamma_\sharp^{2/3}R^{4/3},
\]
which contains no explicit combinatorial dependence on $K$ or $N$, for fixed
$R$ and fixed coupling-matrix norms. The remaining $N$-dependence of
$\lambda_1$ enters solely through the linear modal matrix, via
$C_A=\|\widetilde A_{K,N}\|^2=\|S_N\|^2$. By Lemma \ref{lem:DN},
$S_N=I+D_N$ with $\|D_N\|_2<(N+1)^2/T$, and therefore
\[
\left(\frac{4C_A}{C_0}\right)^{1/3}
\le
\left(\frac{4}{C_0}\right)^{1/3}
\left(1+\frac{(N+1)^2}{T}\right)^{2/3}
=
O\!\left(
\left(\frac{(N+1)^2}{T}\right)^{2/3}
\right).
\]
The explicit $N$-dependence of the sufficient Carleman parameter therefore
arises through the temporal differentiation matrix, whereas the nonlinear
contribution is controlled by $\Gamma_\sharp^{2/3}R^{4/3}$. Dependence on the
number of components enters only through the coupling-matrix norms. This
dependence is sufficient for the analysis and is not claimed to be sharp; in
particular, the estimate $|a+b|^2\ge\frac12|a|^2-|b|^2$ used to separate
$\Delta H$ from $\widetilde A_{K,N}H$ discards the structure of
$\widetilde A_{K,N}$, and a Carleman estimate established directly for the
operator $\Delta+\widetilde A_{K,N}$ would be expected to reduce the
threshold further. By Remark \ref{rem:DN-strict}, the Frobenius route used
in Lemma \ref{lem:DN} is itself not attained, so the bound above is
conservative.
\end{remark}

\begin{remark}
Theorem~\ref{thm:contraction} establishes convergence to
the unique regularized fixed point of the approximate
reduced problem. Section~\ref{sec:recon} compares this
fixed point with the projected exact PDE solution,
retaining the temporal truncation residual.
This comparison does not, by itself, establish
convergence as $N\to\infty$.
\end{remark}

\begin{corollary}[The $K=2$ Manakov-type family]
\label{cor:manakov}
For
\[
K=2,
\qquad
\Gamma
=
\begin{pmatrix}
1 & \kappa\\
\kappa & 1
\end{pmatrix},
\]
one has
\[
\|\Gamma\|_\infty=\||\Gamma|\|_2=1+|\kappa|
\]
and
\[
L_{2,N}
=
3(1+|\kappa|)R^2 .
\]
Thus the sufficient contraction condition associated with the
nonlinear term scales as
\[
\lambda
\gtrsim
(1+|\kappa|)^{2/3}R^{4/3},
\]
with no explicit dependence on the truncation level $N$ for a fixed
truncated-field bound $R$. In particular, the classical Manakov system
\cite{Manakov1974} is recovered at $\kappa=1$, where $L_{2,N}=6R^2$.
\end{corollary}

The contraction theorem gives uniqueness of the fixed point of
$\mathcal{T}_{\lambda,\epsilon}^K$; the next result gives uniqueness of a
solution of the nonlinear truncated reduced Cauchy problem itself.

\begin{corollary}
\label{cor:uniqueness}
The reduced Cauchy problem \eqref{eq:reduced8} has at most one solution in $\mathcal H_K^R$.
\end{corollary}

\begin{proof}
Let $V_1,V_2\in\mathcal H_K^R$ be two solutions of \eqref{eq:reduced8}
with the same Cauchy data, and set $H:=V_1-V_2$. Then
$H|_{\partial\Omega}=\partial_\nu H|_{\partial\Omega}=0$ and
$\Delta H+\widetilde A_{K,N}H
=-\big(\boldsymbol{\mathcal N}_{K,N}^{\mathbb R}(V_1)
-\boldsymbol{\mathcal N}_{K,N}^{\mathbb R}(V_2)\big)$ in $\Omega$. Since
$|\Delta H+\widetilde A_{K,N}H|^2\ge\frac12|\Delta H|^2-C_A|H|^2$,
\eqref{eq:lip13} gives
\[
\frac12\int_\Omega e^{2\lambda r^{-\beta}}|\Delta H|^2\,d\x
\le\big(C_A+L_{K,N}^2\big)\int_\Omega e^{2\lambda r^{-\beta}}|H|^2\,d\x .
\]
The boundary term in \eqref{eq:carleman10} vanishes, and dropping the
gradient term we obtain
\[
\Big(\frac{C_0}{2}\lambda^3-C_A-L_{K,N}^2\Big)
\int_\Omega e^{2\lambda r^{-\beta}}|H|^2\,d\x\le0
\]
for every sufficiently large $\lambda$. Choosing $\lambda$ with
$\frac{C_0}{2}\lambda^3>C_A+L_{K,N}^2$ gives $H=0$, that is, $V_1=V_2$.
\end{proof}

\begin{remark}
Corollary \ref{cor:uniqueness} concerns uniqueness for the truncated reduced Cauchy problem \eqref{eq:reduced8} within $\mathcal H_K^R$. It does not assert uniqueness for the original infinite-dimensional inverse problem prior to time truncation.
\end{remark}

\section{Reconstruction and Stability}
\label{sec:recon}

\subsection{Reconstruction of the initial data}

Let $V_{\lambda,\epsilon}\in\mathcal H_K^R$ be the fixed point obtained in
Theorem \ref{thm:contraction}. Recombining its real and imaginary parts
gives the complex modal coefficients
\[
u_{j,n}^{\mathrm{comp}},
\qquad
j=1,\dots,K,
\quad
n=0,\dots,N.
\]
The reconstructed initial data are then defined by
\begin{equation}
g_j^{\mathrm{comp}}(\x)
:=
\sum_{n=0}^N
u_{j,n}^{\mathrm{comp}}(\x)\Psi_n(0),
\qquad
j=1,\dots,K.
\label{eq:reconstruction27}
\end{equation}

The sensitivity of the reconstructed initial data to modal errors
is governed by the endpoint evaluation constant
\[
C_N
:=
\left(\sum_{n=0}^{N}|\Psi_n(0)|^2\right)^{1/2}
=
\frac{N+1}{\sqrt T},
\]
since
\[
\Psi_n(0)=(-1)^n\sqrt{\frac{2n+1}{T}}.
\]
In the following subsections, we estimate the reconstruction
error by accounting for measurement noise, regularization,
and temporal truncation.

\subsection{Stability under noisy data}

Let $u=(u_1,\ldots,u_K)^\top$ be the exact solution of
the forward problem, with noiseless Neumann measurements
$f_j^*=\partial_\nu u_j$. Let $V_N^* \in \mathcal{H}_K^R$ denote the real-coordinate
representation of its temporal projection coefficients
defined in \eqref{eq:modalcoeff}.  Throughout this subsection, assume that
\[\max_{1\le j\le K}
\sup_{(\x,t)\in\overline\Omega\times[0,T]}
|u_j(\x,t)|\le R.
\]
Set $w:=u^N-u$. Let $F_{N,\mathbb R}^*$ be the real-coordinate projected Neumann data
obtained from $f_j^*$ as in \eqref{eq:Fjm}--\eqref{eq:FNR}.

By the projected equations derived in section \ref{sec:prelim},
\begin{equation}
\begin{cases}
\Delta V_N^*
+\widetilde A_{K,N}V_N^*
+\boldsymbol{\mathcal N}_{K,N}^{\mathbb R}(V_N^*)
=\mathcal E_{N,\mathbb R},
& \x\in\Omega,\\
V_N^*=0,
& \x\in\partial\Omega,\\
\partial_\nu V_N^*=F_{N,\mathbb R}^*,
& \x\in\partial\Omega,
\end{cases}
\label{eq:exact28}
\end{equation}
where $\mathcal E_{N,\mathbb R}$ is the real-coordinate representation
of the temporal truncation residual
$(\mathcal E_{j,m}^{N})_{j,m}$, ordered consistently with $V_N^*$.

Let $V_{\lambda,\epsilon}\in \mathcal{H}_K^R$ be the regularized
fixed point associated with the noisy projected data $F_{N,\mathbb R}$.
Since
\[
V_{\lambda,\epsilon}
=
\mathcal{T}_{\lambda,\epsilon}^{K}(V_{\lambda,\epsilon}),
\]
it minimizes
$J_{K,V_{\lambda,\epsilon}}^{\lambda,\epsilon}$
over $\mathcal{H}_K^R$.

\begin{lemma}
\label{lem:residual_bound}
Under the assumptions above, the complex residual coefficients satisfy
\begin{align}
\mathcal E_{j,m}^{N}(\x)
={}&
\ii\left[
e^{-2T}\Psi_m(T)w_j(\x,T)
-\Psi_m(0)w_j(\x,0)
\right]
\nonumber\\
&+
\left\langle
\mathcal F_j(u^N)-\mathcal F_j(u),\Psi_m
\right\rangle_{e^{-2t}}.
\label{eq:residual_identity}
\end{align}
Consequently, for a.e.\ $\x\in\Omega$,
\begin{align}
|\mathcal E_{N,\mathbb R}(\x)|
\le{}&
\frac{N+1}{\sqrt T}
\left(
|w(\x,0)|+e^{-T}|w(\x,T)|
\right)
\nonumber\\
&+
L_{K,N}\,
\|w(\x,\cdot)\|_{e^{-2t}},
\label{eq:residual_bound}
\end{align}
where $|\cdot|$ is the Euclidean norm and
\[
\|w(\x,\cdot)\|_{e^{-2t}}^2
:=
\int_0^T e^{-2t}|w(\x,t)|^2\,dt.
\]
\end{lemma}

\begin{proof}
Since $u_j^N$ is the weighted orthogonal projection of $u_j$,
\[
\langle w_j,\Psi_n\rangle_{e^{-2t}}=0,
\qquad n=0,\ldots,N.
\]
Moreover,
\[
\Psi_m'-2\Psi_m
=e^t(Q_m'-Q_m)
\in\operatorname{span}\{\Psi_0,\ldots,\Psi_N\}.
\]
Integration by parts therefore gives
\begin{align*}
\int_0^T e^{-2t}\partial_t w_j\,\Psi_m\,dt
&=
\left[e^{-2t}w_j\Psi_m\right]_0^T
-
\int_0^T e^{-2t}w_j(\Psi_m'-2\Psi_m)\,dt\\
&=
e^{-2T}\Psi_m(T)w_j(\x,T)
-\Psi_m(0)w_j(\x,0).
\end{align*}
Substitution into the definition of
$\mathcal E_{j,m}^{N}$ proves
\eqref{eq:residual_identity}.

The endpoint values of the basis satisfy
\[
\left(\sum_{m=0}^N|\Psi_m(0)|^2\right)^{1/2}
=\frac{N+1}{\sqrt T},
\qquad
e^{-2T}
\left(\sum_{m=0}^N|\Psi_m(T)|^2\right)^{1/2}
=e^{-T}\frac{N+1}{\sqrt T}.
\]
Thus the Euclidean norm of the endpoint contribution is
bounded by
\[
\frac{N+1}{\sqrt T}
\left(
|w(\x,0)|+e^{-T}|w(\x,T)|
\right).
\]

Since $u^N$ and $u$ both satisfy the componentwise
amplitude bound $R$, \eqref{eq:F-lip} gives, for every
$t\in(0,T)$,
\[
|\mathcal F(u^N)-\mathcal F(u)|
\le L_{K,N}|w|.
\]
Applying Bessel's inequality componentwise gives
\[
\sum_{j=1}^K\sum_{m=0}^N
\left|
\left\langle
\mathcal F_j(u^N)-\mathcal F_j(u),\Psi_m
\right\rangle_{e^{-2t}}
\right|^2
\le
L_{K,N}^2\|w(\x,\cdot)\|_{e^{-2t}}^2.
\]
Combining these estimates and using the isometry of
realification proves~\eqref{eq:residual_bound}.
\end{proof}
Assume the hypotheses of Theorem~\ref{thm:contraction}
and define
\begin{equation}
\lambda_{\mathrm{stab}}
:=
\max\left\{
\lambda_1,\,
\sqrt{C_0},\,
\left(
\frac{4(C_A+2L_{K,N}^2)}{C_0}
\right)^{1/3}
\right\}.
\label{eq:lambdastab}
\end{equation}

\begin{theorem}
\label{thm:stability}
Let $V_N^*\in\mathcal H_K^R$ satisfy
\eqref{eq:exact28}, and let $V_{\lambda,\epsilon}$
be the regularized fixed point associated with the noisy
projected data $F_{N,\mathbb R}$. Then, for every
$\lambda>\lambda_{\mathrm{stab}}$,
\begin{align}
\|V_{\lambda,\epsilon}-V_N^*\|_{\lambda,\epsilon}^2
\le \frac{C}{\lambda^3}
\Bigg[
&\epsilon
\|V_N^*\|_{[H^s(\Omega)]^{2K(N+1)}}^2
\nonumber\\
&+\lambda^3
\int_{\partial\Omega}
e^{2\lambda r^{-\beta}}
|F_{N,\mathbb R}-F_{N,\mathbb R}^*|^2\,d\sigma
\nonumber\\
&+\int_\Omega
e^{2\lambda r^{-\beta}}
|\mathcal E_{N,\mathbb R}|^2\,d\x
\Bigg],
\label{eq:stability30}
\end{align}
where $C>0$ depends only on $C_0$.
\end{theorem}

\begin{proof}
Set
\[
H:=V_{\lambda,\epsilon}-V_N^*,
\qquad
B:=\Delta H+\widetilde A_{K,N}H,
\]
and
\[
D:=
\boldsymbol{\mathcal N}_{K,N}^{\mathbb R}
(V_{\lambda,\epsilon})
-
\boldsymbol{\mathcal N}_{K,N}^{\mathbb R}
(V_N^*).
\]
By Lemma~\ref{lem:lipschitz},
\[
|D(\x)|\le L_{K,N}|H(\x)|.
\]
Using~\eqref{eq:exact28}, we obtain
\begin{equation}
\Delta V_{\lambda,\epsilon}
+\widetilde A_{K,N}V_{\lambda,\epsilon}
+\boldsymbol{\mathcal N}_{K,N}^{\mathbb R}
(V_{\lambda,\epsilon})
=
B+D+\mathcal E_{N,\mathbb R}.
\label{eq:stabresidual}
\end{equation}
Moreover,
\[
\partial_\nu V_{\lambda,\epsilon}-F_{N,\mathbb R}
=
\partial_\nu H+F_{N,\mathbb R}^*-F_{N,\mathbb R}.
\]

Since $V_{\lambda,\epsilon}$ minimizes
$J_{K,V_{\lambda,\epsilon}}^{\lambda,\epsilon}$
over the convex set $\mathcal H_K^R$, the variational
inequality in the direction $V_N^*-V_{\lambda,\epsilon}=-H$
gives
\begin{align}
&\int_\Omega e^{2\lambda r^{-\beta}}|B|^2\,d\x
+\lambda^3\int_{\partial\Omega}
e^{2\lambda r^{-\beta}}|\partial_\nu H|^2\,d\sigma
+\epsilon\|H\|_{[H^s]^{2K(N+1)}}^2
\nonumber\\
&\le
-\int_\Omega e^{2\lambda r^{-\beta}}
\langle D+\mathcal E_{N,\mathbb R},B\rangle\,d\x
\nonumber\\
&\quad
-\lambda^3\int_{\partial\Omega}
e^{2\lambda r^{-\beta}}
\langle F_{N,\mathbb R}^*-F_{N,\mathbb R},
\partial_\nu H\rangle\,d\sigma
-\epsilon
\langle V_N^*,H\rangle_{[H^s]^{2K(N+1)}}.
\label{eq:stabineq1}
\end{align}

By Young's inequality and $|D|\le L_{K,N}|H|$,
$|\langle D+\mathcal E_{N,\mathbb R},B\rangle|
\le\frac12|B|^2+L_{K,N}^2|H|^2+|\mathcal E_{N,\mathbb R}|^2$; applying
Young's inequality also to the boundary and regularization terms in
\eqref{eq:stabineq1}, we obtain
\begin{align}
&\frac12\int_\Omega
e^{2\lambda r^{-\beta}}|B|^2\,d\x
+\frac{\lambda^3}{2}\int_{\partial\Omega}
e^{2\lambda r^{-\beta}}|\partial_\nu H|^2\,d\sigma
+\frac{\epsilon}{2}
\|H\|_{[H^s]^{2K(N+1)}}^2
-L_{K,N}^2\int_\Omega
e^{2\lambda r^{-\beta}}|H|^2\,d\x
\nonumber\\
&\le
\int_\Omega
e^{2\lambda r^{-\beta}}
|\mathcal E_{N,\mathbb R}|^2\,d\x
+\frac{\lambda^3}{2}\int_{\partial\Omega}
e^{2\lambda r^{-\beta}}
|F_{N,\mathbb R}-F_{N,\mathbb R}^*|^2\,d\sigma
+\frac{\epsilon}{2}
\|V_N^*\|_{[H^s]^{2K(N+1)}}^2.
\label{eq:stabineq2}
\end{align}
Since $|B|^2\ge\frac12|\Delta H|^2-C_A|H|^2$ and, by
\eqref{eq:carleman10} with $H|_{\partial\Omega}=0$ and the gradient term
dropped,
$\int_\Omega e^{2\lambda r^{-\beta}}|\Delta H|^2\,d\x
\ge C_0\lambda^3\int_\Omega e^{2\lambda r^{-\beta}}|H|^2\,d\x
-C_0\lambda\int_{\partial\Omega}e^{2\lambda r^{-\beta}}|\partial_\nu H|^2\,d\sigma$,
the left-hand side of \eqref{eq:stabineq2} is at least
\[
\Big(\frac{C_0}{4}\lambda^3-\frac{C_A+2L_{K,N}^2}{2}\Big)
\int_\Omega e^{2\lambda r^{-\beta}}|H|^2\,d\x
+\Big(\frac{\lambda^3}{2}-\frac{C_0}{4}\lambda\Big)
\int_{\partial\Omega}e^{2\lambda r^{-\beta}}|\partial_\nu H|^2\,d\sigma
+\frac{\epsilon}{2}\|H\|_{[H^s]^{2K(N+1)}}^2 .
\]
For $\lambda>\lambda_{\mathrm{stab}}$ the two coefficients are at least
$\frac{C_0}{8}\lambda^3$ and $\frac{\lambda^3}{4}$, so by the definition
of $\|\cdot\|_{\lambda,\epsilon}$ this expression is at least
$c_{\mathrm{stab}}\lambda^3\|H\|_{\lambda,\epsilon}^2$ with
$c_{\mathrm{stab}}:=\min\{C_0/8,1/8\}$. Together with
\eqref{eq:stabineq2}, this proves \eqref{eq:stability30} with
$C=1/c_{\mathrm{stab}}$.
\end{proof}

\begin{remark}
Estimate~\eqref{eq:stability30} separates the reconstruction
error into contributions from regularization, measurement
noise, and the temporal truncation residual. The last
contribution is controlled by
Lemma~\ref{lem:residual_bound}.

Moreover, Bessel's inequality gives
\[
\int_{\partial\Omega} e^{2\lambda r^{-\beta}}
|F_{N,\mathbb R}-F_{N,\mathbb R}^*|^2\,d\sigma
\le
\sum_{j=1}^K
\int_{\partial\Omega}\int_0^T
e^{2\lambda r^{-\beta}}e^{-2t}
|f_j-f_j^*|^2\,dt\,d\sigma.
\]
Thus square-integrable perturbations of the time-dependent
measurements control the projected data discrepancy with
constant one, independently of $N$, without additional
structural assumptions on the noise.

For fixed $N$ and $\lambda$, the estimate controls the
reconstruction error but does not imply exact recovery as
the noise and regularization vanish unless the truncation
residual also vanishes.
\end{remark}

\subsection{Stability of the reconstructed initial data}

Let
\[
g_{N,j}^*(\x)
:=
\sum_{n=0}^N u_{j,n}(\x)\Psi_n(0)
=
u_j^N(\x,0),
\qquad j=1,\ldots,K,
\]
and set
\[
g_N^*:=(g_{N,1}^*,\ldots,g_{N,K}^*)^\top.
\]
Here $u_{j,n}$ are the temporal projection coefficients
of the exact PDE solution, whose real-coordinate
representation is $V_N^*$.
Thus $g_N^*$ approximates the true initial field
$g=u(\cdot,0)$, with
\[
g_N^*-g=w(\cdot,0).
\]

\begin{corollary}
\label{cor:gstability}
Under the hypotheses of Theorem~\ref{thm:stability},
\begin{equation}
\|g^{\mathrm{comp}}-g_N^*\|_{L^2(\Omega)^K}
\le
C_N\|V_{\lambda,\epsilon}-V_N^*\|_{\lambda,\epsilon}.
\label{eq:gstability}
\end{equation}
Consequently,
\begin{align}
\|g^{\mathrm{comp}}-g\|_{L^2(\Omega)^K}
\le{}&
\|w(\cdot,0)\|_{L^2(\Omega)^K}
+\frac{C_N\sqrt C}{\lambda^{3/2}}
\Bigg[
\epsilon\|V_N^*\|_{[H^s(\Omega)]^{2K(N+1)}}^2
\nonumber\\
&\quad
+\lambda^3\int_{\partial\Omega}
e^{2\lambda r^{-\beta}}
|F_{N,\mathbb R}-F_{N,\mathbb R}^*|^2\,d\sigma
+\int_\Omega e^{2\lambda r^{-\beta}}
|\mathcal E_{N,\mathbb R}|^2\,d\x
\Bigg]^{1/2}.
\label{eq:gstability2}
\end{align}
where $C_N=(N+1)/\sqrt T$ and $C$ is the constant
in Theorem~\ref{thm:stability}.
\end{corollary}

\begin{proof}
For each $j$ and $\x\in\Omega$, the Cauchy--Schwarz
inequality gives
\begin{align*}
|g_j^{\mathrm{comp}}(\x)-g_{N,j}^*(\x)|^2
&=
\left|
\sum_{n=0}^N
\bigl(u_{j,n}^{\mathrm{comp}}(\x)-u_{j,n}(\x)\bigr)
\Psi_n(0)
\right|^2\\
&\le
C_N^2\sum_{n=0}^N
|u_{j,n}^{\mathrm{comp}}(\x)-u_{j,n}(\x)|^2.
\end{align*}
Integrating over $\Omega$, summing over $j$, and using
the isometry of realification yield
\[
\|g^{\mathrm{comp}}-g_N^*\|_{L^2(\Omega)^K}^2
\le
C_N^2
\|V_{\lambda,\epsilon}-V_N^*\|_
{[L^2(\Omega)]^{2K(N+1)}}^2.
\]
Since $e^{2\lambda r^{-\beta}}\ge1$, the definition
of $\|\cdot\|_{\lambda,\epsilon}$ implies
\[
\|V_{\lambda,\epsilon}-V_N^*\|_
{[L^2(\Omega)]^{2K(N+1)}}
\le
\|V_{\lambda,\epsilon}-V_N^*\|_{\lambda,\epsilon}.
\]
This proves~\eqref{eq:gstability}.

Finally, $g_N^*-g=w(\cdot,0)$, so the triangle
inequality gives
\[
\|g^{\mathrm{comp}}-g\|_{L^2(\Omega)^K}
\le
C_N\|V_{\lambda,\epsilon}-V_N^*\|_{\lambda,\epsilon}
+
\|w(\cdot,0)\|_{L^2(\Omega)^K}.
\]
Applying Theorem~\ref{thm:stability}
proves~\eqref{eq:gstability2}.
\end{proof}

\begin{remark}
Estimate~\eqref{eq:gstability2} controls the error relative
to the true initial field $g$. Temporal truncation enters
through the endpoint error $w(\cdot,0)$ and the residual
$\mathcal E_{N,\mathbb R}$, which is bounded in
Lemma~\ref{lem:residual_bound}. The estimate does not,
by itself, establish convergence as $N\to\infty$, since
the sufficient Carleman threshold and the endpoint
evaluation constant $C_N$ depend on $N$.
\end{remark}

\section{Numerical experiments}
\label{sec:numerics}

We test the method on the two-component Manakov-type system
\eqref{eq:system2}. Unless stated otherwise, $\kappa=1$, so that the
data are generated by the classical Manakov system. The experiments
address four questions: whether the method recovers structurally
different pairs of initial states, including complex-valued ones; how
the reconstruction responds to noise in the time-dependent Neumann
data; whether accounting for the coupling matters, that is, whether the
coupled reconstruction improves on two decoupled scalar reconstructions
of the type considered in \cite{NeupaneNguyen2026NLS}; and how the
reconstruction error depends on the truncation level $N$, in relation
to the error decomposition of Corollary~\ref{cor:gstability}.

\subsection{Computational setting}
\label{sec:numsetup}

\paragraph{Forward problem and data.}
Let $d=2$, $\Omega=(-1,1)^2$ and $T=0.12$. The forward problem
\eqref{eq:system1} is solved by Strang splitting \cite{Strang1968}, with the linear part
advanced by the Crank--Nicolson scheme \cite{CrankNicolson1947,DelfourFortinPayre1981} and the nonlinear part
integrated exactly by a pointwise phase rotation, as in time-splitting
methods for Gross--Pitaevskii equations \cite{BaoJakschMarkowich2003}, on a uniform
$65\times65$ grid with time step $5\times10^{-5}$. The Neumann data
\eqref{eq:data} are computed by second-order one-sided differences at
the temporal quadrature nodes described below, by linear interpolation
between time steps, and interpolated along the edges onto the coarser
$33\times33$ grid used for the inverse problem. Since the
forward and inverse discretizations differ, the synthetic data are not
generated by the discrete operator that is later inverted. Because
$\Gamma$ is real and $u_j=0$ on $\partial\Omega$, the mass
$\|u_j(\cdot,t)\|_{L^2(\Omega)}$ of each component is conserved; in all
forward simulations the relative mass drift is below $5\cdot10^{-15}$,
since both substeps of the splitting conserve the discrete mass.

\paragraph{Noise.}
Noisy data are generated on the inverse grid by
\begin{equation}
f_j^\delta
=
f_j+\delta\,\frac{\|f\|}{\|\xi\|}\,\xi_j,
\qquad j=1,\dots,K,
\label{eq:num-noise}
\end{equation}
where the entries of $\xi_j$ are independent standard complex Gaussian
variables and $\|\cdot\|$ is the discrete norm of
$L^2(\partial\Omega\times(0,T))^K$. Thus $\|f^\delta-f\|=\delta\|f\|$
exactly. We use $\delta\in\{0,\,0.05,\,0.10,\,0.20\}$ for Tests~1--3. As in
\cite{NeupaneNguyen2026NLS}, Tests~1--3 use one noise realization per
noise level, generated with a fixed seed, and we report the individual
errors. The coupling study of Section~\ref{sec:numcoupling} compares two
reconstructions from the same noisy data; there we use $5$ realizations
and report means and standard deviations, so that the comparison does
not depend on a single noise sample. By the
remark following Theorem~\ref{thm:stability}, perturbations of this
form control the projected data discrepancy with constant one,
independently of $N$.

\paragraph{Strength of the coupling.}
For a given initial state, let $F_{N,\mathbb R}^{(\kappa)}$ denote the
projected Neumann data \eqref{eq:FNR} generated with coupling constant
$\kappa$, and set
\begin{equation}
D_{\kappa,N}
:=
\frac{\|F_{N,\mathbb R}^{(\kappa)}-F_{N,\mathbb R}^{(0)}\|}
{\|F_{N,\mathbb R}^{(\kappa)}\|},
\label{eq:num-Dkappa}
\end{equation}
with the norm of $L^2(\partial\Omega)^{2K(N+1)}$. The quantity
$D_{\kappa,N}$ measures the part of the projected data produced by
cross-phase modulation. We compare it with the projected noise level
$\delta_N:=\|F^\delta_{N,\mathbb R}-F_{N,\mathbb R}^*\|/\|F_{N,\mathbb R}^*\|$,
measured in the same norm. If $D_{\kappa,N}$ is not clearly larger than
$\delta_N$, the effect of the coupling may be difficult to resolve at
that noise level, and the experiments would mainly test the scalar
method. The coupling acts through a nonlinear phase of order
$\kappa A^2T$, where $A$ is the amplitude of the initial state; we scale
all initial states to $A=3$, so that $A^2T=1.08$. For Test~1 this gives
$D_{1,N}=12.63\%$, while $\delta_N\approx2.0\%$ at $\delta=5\%$.

\paragraph{Time reduction.}
The projections \eqref{eq:modalcoeff} and \eqref{eq:Fjm} are evaluated
by Gauss--Legendre quadrature \cite{GolubWelsch1969} with $n_q=80$ nodes on $(0,T)$ for all
values of $N\le20$ used below, for which
the computed functions $\Psi_0,\dots,\Psi_N$ are orthonormal in the
weighted space $L^2(0,T;e^{-2t}dt)$ up to rounding error. The matrix $S_N$ is not
computed by quadrature but from the exact expression of
Lemma~\ref{lem:DN}. The coefficients \eqref{eq:cmnrl} are never
assembled: to evaluate $\mathcal N_{j,m}(U)$ in \eqref{eq:Njm}, the
truncated field $u^N$ is evaluated at the quadrature nodes,
$\mathcal F_j(u^N)$ is computed pointwise, and the result is projected
onto $\Psi_m$. This is the representation used in the proof of
Lemma~\ref{lem:lipschitz}; it costs $O(n_q)$ operations per spatial point
and mode, instead of $O(N^3)$ for the sum over the coefficients.

\begin{figure}[htbp]

\centering
\includegraphics[width=0.6\textwidth]{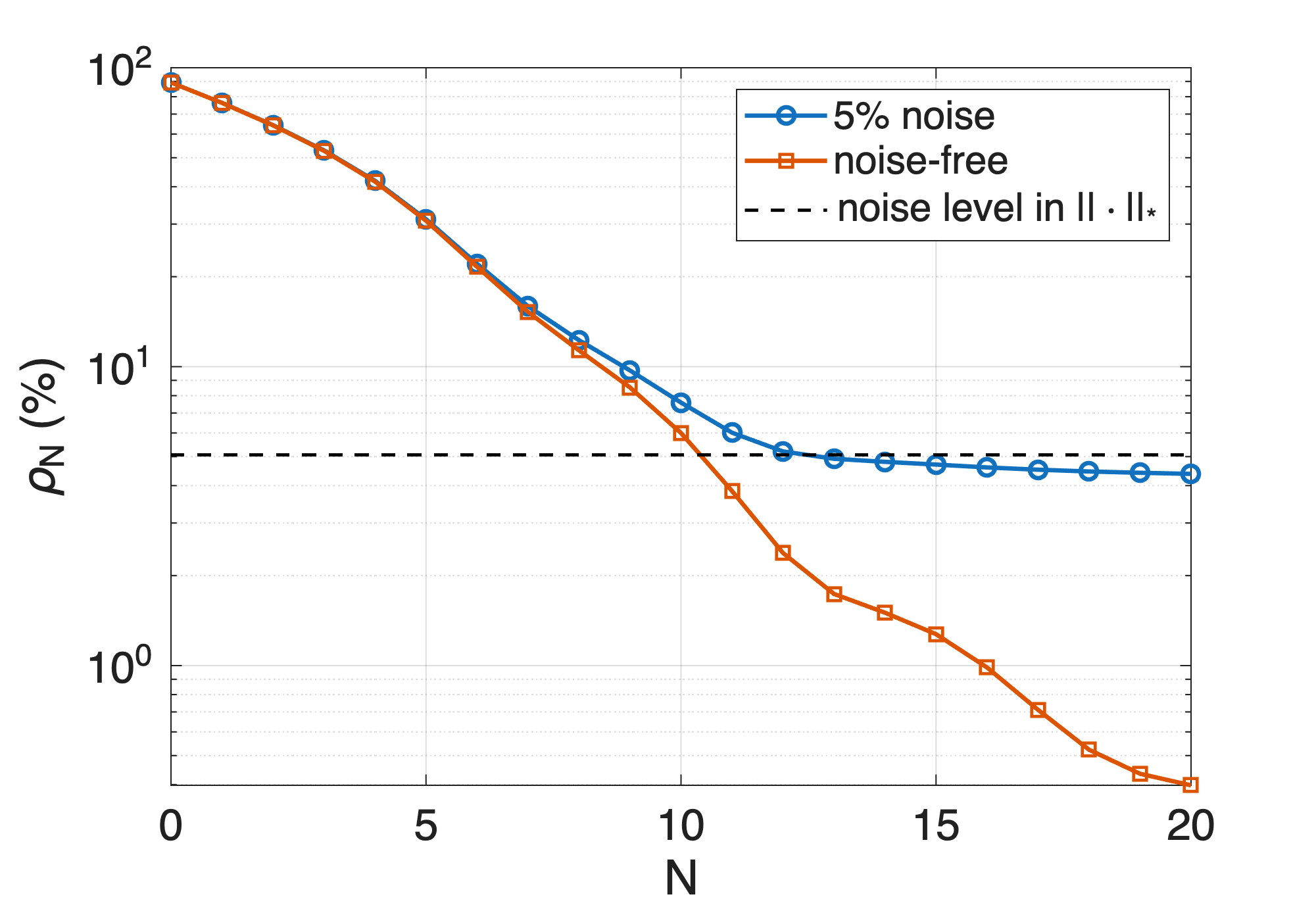}
\caption{Data-only projection residual $\rho_N$ in \eqref{eq:num-rhoN} for
Test~1, in percent, for $\delta=5\%$ and $\delta=0$; the dashed line is
the noise level $\|f^\delta-f\|_\ast/\|f^\delta\|_\ast$.}
\label{fig:rhoN}
\end{figure}

\paragraph{Choice of the truncation level.}
Writing $\|v\|_{\ast}^2:=\sum_{j=1}^K\int_{\partial\Omega}\int_0^T
e^{-2t}|v_j|^2\,dt\,d\sigma$ and
$f_{j,N}^\delta:=\sum_{m=0}^N F_{j,m}^\delta\Psi_m$, the relative
projection residual
\begin{equation}
\rho_N
:=
\frac{\|f^\delta-f_N^\delta\|_\ast}{\|f^\delta\|_\ast}
\label{eq:num-rhoN}
\end{equation}
depends only on the data and is nonincreasing in $N$.
Figure~\ref{fig:rhoN} shows $\rho_N$ for $N=0,\dots,20$ for Test~1,
with noise-free data and with $\delta=5\%$, together with the noise
level measured in the same weighted norm,
$\|f^\delta-f\|_\ast/\|f^\delta\|_\ast$; this differs from $\delta$,
which is measured without the weight $e^{-2t}$. For noisy data, $\rho_N$
may show a knee or a slower decrease over the tested range once the
signal is resolved, because further modes increasingly fit the noise;
this is an empirical feature of the curve, not a guaranteed plateau. As
a baseline we take $N=12$. For $\delta=5\%$, the noise level in the
weighted norm is $5.07\%$. The noisy curve decreases by $1.57$ and
$0.81$ percentage points from $N=10$ to $N=11$ and from $N=11$ to
$N=12$, but by less than $0.3$ percentage points per step from $N=12$
on; at $N=12$ it equals $5.20\%$, within $0.14$ percentage points of
the noise level. It falls below the noise level at $N=13$ and keeps
decreasing slowly, as further modes fit the noise, while the noise-free
curve keeps decreasing (Figure~\ref{fig:rhoN}). Like $\lambda$ and
$\epsilon$, $N$ is thus chosen once on Test~1 and then used for all
tests; it is not a separate data-driven selection for each test, and
Section~\ref{sec:numtrunc} shows that the more oscillatory Test~2 would
profit from a larger $N$. The truncation study and the stress test use
other values. For $N=12$ and $T=0.12$,
$\|S_N\|_2=969.786$, $\|D_N\|_2=969.783$ and $\|D_N\|_F=1404.16$; the
last value equals the exact expression $(N+1)\sqrt{N(N+2)}/T$ of
Lemma~\ref{lem:DN}.

\paragraph{Reconstruction parameters.}
The Carleman weight uses $\x_0=(0,-11)$ and $\beta=2$. The
regularization term in \eqref{eq:functional15} is discretized as
\[
\epsilon\sum_{\mu=1}^{2K(N+1)}\ \sum_{a+b\le4}
\big\|\partial_x^a\partial_y^bV_\mu\big\|_{L^2(\Omega)}^2,
\]
where $V_\mu$ are the real components of $V$, all derivatives,
including mixed and odd ones, are approximated by finite differences
(centred where possible and one-sided near $\partial\Omega$), and the
integrals by the trapezoidal rule. This is a discrete
$[H^4(\Omega)]^{2K(N+1)}$ norm without Carleman weight, as in
\eqref{eq:functional15}, so $s=4>d/2+2$. As baseline values we take
$\lambda=300$ and $\epsilon=10^{-8}$ and keep them fixed in all
experiments. Table~\ref{tab:sensitivity} shows how the error for Test~1
with noise-free data depends on these choices. For
$\epsilon\le10^{-8}$ the error varies by less than $0.03$ percentage
points over $50\le\lambda\le500$, and the baseline gives the smallest
value. A noticeable increase occurs only for $\epsilon=10^{-6}$ at
small $\lambda$: relative to the Carleman-weighted terms, the unweighted
penalty has a weight of order $\epsilon e^{-2\lambda r^{-\beta}}$, which
is largest for small $\lambda$. The observed step ratio
$q_{\mathrm{obs}}$ defined in Section~\ref{sec:numrecon} lies between
$0.23$ and $0.25$ for all entries of the table, so in this range the
speed of convergence of the computed iteration hardly depends on
$\lambda$.
The constants $\beta_0$, $\lambda_0$ and $C_0$ in \eqref{eq:carleman10}
are not known quantitatively, so we cannot verify that
$\beta\ge\beta_0$ or that this value of $\lambda$ exceeds
$\lambda_{\mathrm{stab}}$ in \eqref{eq:lambdastab}. The experiments
therefore show the behavior of the method at the selected parameters;
they do not verify that these parameters lie in the sufficient regime of
Theorems~\ref{thm:contraction} and~\ref{thm:stability}.

\begin{table}[htbp]
\centering
\caption{Relative error $E$ (\%) for Test~1 with noise-free data, for
several values of $\lambda$ and $\epsilon$. The boxed entry marks the
baseline values used in all experiments.}
\label{tab:sensitivity}
\begin{tabular}{c|ccc}
\hline
$\lambda\ \backslash\ \epsilon$
& $10^{-10}$ & $10^{-8}$ & $10^{-6}$ \\
\hline
$50$  & $4.11$ & $4.11$ & $4.65$ \\
$100$ & $4.11$ & $4.11$ & $4.18$ \\
$300$ & $4.09$ & \fbox{$4.09$} & $4.10$ \\
$500$ & $4.11$ & $4.11$ & $4.11$ \\
\hline
\end{tabular}
\end{table}

\paragraph{Implementation of the Picard map.}
Each Picard step is computed as the minimizer of
$J^{\lambda,\epsilon}_{K,V^{(k)}}$ over the subspace
$\{V\in[H^s(\Omega)]^{2K(N+1)}:V|_{\partial\Omega}=0\}$, without the
bounds that define $\mathcal H_K^R$. After discretization this is a
linear least-squares problem. Once the nonlinear term is frozen at
$V^{(k)}$, the matrix $\widetilde A_{K,N}$ couples only the modes of the
same component, and it acts on every component in the same way; the
components interact only through
$\boldsymbol{\mathcal N}^{\mathbb R}_{K,N}(V^{(k)})$. Hence one
least-squares operator serves all $K$ components and all Picard steps.
Since $\epsilon>0$, the discrete minimizer exists and is unique. We
solve the normal equations with a sparse Cholesky factorization,
computed once, and one step of iterative refinement (corrected
semi-normal equations), because sparse QR exceeded the memory available
in MATLAB Online on the $33\times33$ grid. In a separate Octave~8.4
environment, this solver agreed with sparse QR to a relative difference
of at most $1.3\cdot10^{-13}$ for the first Picard step of Test~1 with
$(\lambda,\epsilon)\in\{(50,10^{-10}),(300,10^{-8}),(500,10^{-10}),(500,10^{-6})\}$
(script \texttt{compare\_solvers.m}). In every Picard step we also record
the relative gradient $\|A_{\mathrm{LS}}^*(A_{\mathrm{LS}}c-b)\|/\|A_{\mathrm{LS}}^*b\|$.

The map $\mathcal T^K_{\lambda,\epsilon}$ minimizes over
$\mathcal H_K^R$. To check feasibility we fix, before the inversion,
\[
R:=2\max_{j,\x,t}|u_j^N|,
\qquad
M:=10\,\|V_N^*\|_{[H^s(\Omega)]^{2K(N+1)}},
\]
computed from the truncated exact solution on the computational grid.
These bounds use the exact solution, which is available in synthetic
experiments but not from measured data; fixing them before the inversion
does not make them a priori bounds. They serve only to assess
feasibility and do not influence the reconstruction; they are checked
after every step (Algorithm~\ref{alg:cp}). Whenever these discrete
bounds hold, the unconstrained discrete minimizer is also the minimizer
of the discrete functional over the discrete counterpart of
$\mathcal H_K^R$, because it minimizes over a larger set and the
discrete functional is strictly convex. This identifies the computed
step with a discrete analogue of $\mathcal T^K_{\lambda,\epsilon}(V^{(k)})$;
it does not establish equality with the continuous minimizer. The check
does not enforce the bounds: if an iterate violates them, the violation
is recorded and reported, and the iteration continues. It is stopped
early only if the amplitude of an iterate exceeds $100A$, which we treat
as divergence. For every run we record whether the stopping criterion
below was met, the final residuals, and, with all quantities evaluated
on the computational grid,
\begin{align}
M_{\mathrm{obs}}
&:=
\max\Big\{\|V_N^*\|_{[H^s(\Omega)]^{2K(N+1)}},\
\max_k\|V^{(k)}\|_{[H^s(\Omega)]^{2K(N+1)}}\Big\},
\nonumber\\
R_{\mathrm{obs}}
&:=
\max\Big\{\max_{j,\x,t}|u_j|,\ \max_{j,\x,t}|u_j^N|,\
\max_k\max_{j,\x,t}|u_j^{N,(k)}|\Big\}.
\label{eq:num-obs}
\end{align}
These quantities describe the observed discrete norms and
amplitudes of the computed solutions. They provide diagnostics
for the admissibility assumptions but do not establish
membership in the continuous admissible set or the hypotheses
of the continuous contraction theorem.
In Algorithm~\ref{alg:cp}, the step is measured in the Euclidean norm
of the coefficient vector, $\tau=10^{-6}$ and $k_{\max}=30$; $V^{(0)}=0$
unless stated otherwise.

\begin{algorithm}[htbp]
\caption{Carleman--Picard reconstruction of the initial data}
\label{alg:cp}
\begin{algorithmic}[1]
\Require Neumann data $f_j^\delta$, $j=1,\dots,K$; parameters
$N,\lambda,\beta,\x_0,\epsilon,\tau,k_{\max}$; bounds $R$, $M$
\Ensure Reconstructed initial data $g^{\mathrm{comp}}$
\State Compute $\Psi_0,\dots,\Psi_N$ and $S_N$, and form
$\widetilde A_{K,N}$ by \eqref{eq:AKNreal}
\State Compute $F_{N,\mathbb R}^\delta$ from $f^\delta$ by
\eqref{eq:Fjm}--\eqref{eq:FNR}
\State Set $V^{(0)}=0$
\For{$k=0,1,\dots,k_{\max}-1$}
  \State Evaluate $\boldsymbol{\mathcal N}^{\mathbb R}_{K,N}(V^{(k)})$
  by \eqref{eq:Njm}
  \State $V^{(k+1)}\gets$ minimizer of
  $J^{\lambda,\epsilon}_{K,V^{(k)}}$ over $\{V:V|_{\partial\Omega}=0\}$
  \State Record $\|V^{(k+1)}\|_{[H^s(\Omega)]^{2K(N+1)}}$ and
  $\max_{j,\x,t}|u_j^{N,(k+1)}|$, and check them against $M$ and $R$
  \If{$\|V^{(k+1)}-V^{(k)}\|<\tau\|V^{(k+1)}\|$}
    \State \textbf{break}
  \EndIf
\EndFor
\State Compute $g^{\mathrm{comp}}$ from the final iterate by
\eqref{eq:reconstruction27}
\end{algorithmic}
\end{algorithm}

\paragraph{Error measures.}
We report the relative errors
\begin{equation}
E_j:=\frac{\|g_j^{\mathrm{comp}}-g_j\|_{L^2(\Omega)}}{\|g_j\|_{L^2(\Omega)}},
\qquad
E:=\frac{\|g^{\mathrm{comp}}-g\|_{L^2(\Omega)^K}}{\|g\|_{L^2(\Omega)^K}},
\label{eq:num-errors}
\end{equation}
and, to separate the effect of the time truncation from that of the
inversion,
\begin{equation}
E_{\mathrm{proj}}:=\frac{\|g_N^*-g\|_{L^2(\Omega)^K}}{\|g\|_{L^2(\Omega)^K}},
\qquad
E_{\mathrm{modal}}:=\frac{\|g^{\mathrm{comp}}-g_N^*\|_{L^2(\Omega)^K}}{\|g\|_{L^2(\Omega)^K}},
\qquad
E\le E_{\mathrm{modal}}+E_{\mathrm{proj}}.
\label{eq:num-errors2}
\end{equation}
Since $g_N^*-g=w(\cdot,0)$, the quantity $E_{\mathrm{proj}}$ is the
relative size of the first term on the right-hand side of
\eqref{eq:gstability2}. It is computed from the forward solution and
does not depend on $\lambda$, $\epsilon$ or the noise; it is the error
that remains even when the modal coefficients are recovered exactly.
The quantity $E_{\mathrm{modal}}$ is the relative size of the left-hand
side of \eqref{eq:gstability}. It contains the effects of the
regularization, the spatial discretization, the noise and the truncation
residual $\mathcal E_{N,\mathbb R}$ that the reduced system neglects, so
it does not isolate the error of the inverse solver from the temporal
truncation. All errors and relative residuals in this
section are reported in percent.

\subsection{Test cases}
\label{sec:numtests}

Except for the probe in Section~\ref{sec:numcoupling}, all initial
states have the form
\[
g_j=A\,\frac{\phi_j\,\chi}{\max_{\overline\Omega}|\phi_j\,\chi|}\,e^{\ii\theta_j},
\qquad
\chi(\x):=\exp\Big(2-\frac{1}{1-x^2}-\frac{1}{1-y^2}\Big),
\]
with $\x=(x,y)$, $A=3$, and $\theta_j=0$ unless stated otherwise. The
window $\chi$ equals one at the origin and vanishes on $\partial\Omega$
together with all its derivatives, so every $g_j$ is smooth and
compatible with the boundary condition $u_j=0$.

\emph{Test 1.} A vertical ellipse and two bumps,
\[
\phi_1=e^{-x^2/0.25^2-(y-0.05)^2/0.5^2},
\qquad
\phi_2=e^{-((x-0.35)^2+y^2)/0.3^2}+e^{-((x+0.35)^2+y^2)/0.3^2}.
\]
Both components are real and have different shapes, so that the
effect of cross-phase modulation on the reconstruction can be seen. Test~1 is also used in the
sensitivity study of Table~\ref{tab:sensitivity} and in the coupling
study of Section~\ref{sec:numcoupling}.

\emph{Test 2.} A ring and a quadrupole,
\[
\phi_1=\frac{|\x|^2}{a_0^2}\,e^{-|\x|^2/a_0^2},
\qquad
\phi_2=\frac{x^2-y^2}{a_0^2}\,e^{-|\x|^2/a_0^2}, \quad a_0=0.33.
\]
Both components are real. The ring $g_1$ vanishes at the origin, and
$g_2$ has four lobes of alternating sign; the two components have the
same radial scale and overlap fully. Their radial structure contains
higher spatial frequencies than the profiles of Test~1, and higher
spatial frequencies produce faster oscillations in time, so this test is
the most demanding for the time truncation and is used in the
truncation study of Section~\ref{sec:numtrunc}.

\emph{Test 3.} A spiral vortex and a triangular vortex lattice. Here
the profiles are complex-valued and $\theta_j=0$; with $z=x+\ii y$,
\[
\phi_1=z\,e^{-|\x|^2/0.45^2}\,e^{4\ii |\x|^2},
\qquad
\phi_2=(z-z_1)(z-z_2)(z-z_3)\,e^{-|\x|^2/0.45^2},
\qquad
z_k=0.35\,e^{\ii(\pi/2+2\pi(k-1)/3)}.
\]
The modulus of $g_1$ is a ring that vanishes at the origin, and its
phase winds once around the origin, so $g_1$ is a vortex of charge one;
the factor $e^{4\ii |\x|^2}$ twists the phase radially, so that
$\mathrm{Re}\,g_1$ and $\mathrm{Im}\,g_1$ form two interlocking spiral
arms. The component $g_2$ vanishes at the vertices $z_1,z_2,z_3$ of an
equilateral triangle, and its phase winds once around each of them:
$g_2$ is a lattice of three vortices of charge one, a configuration of
the kind that forms in rotating Bose--Einstein condensates
\cite{PitaevskiiStringari2016}. This test checks the recovery of
complex-valued initial states with several phase singularities. Since
the phases vary in space, they also affect the evolution of the
intensities $|u_j|^2$; a constant phase would not, because the system is
invariant under $u_j\mapsto e^{\ii c_j}u_j$ for constants $c_j$.

We show the exact and reconstructed initial states and the relative
pointwise error
\[
\frac{|\mathrm{Re}(g_j^{\mathrm{comp}}-g_j)|}{\max_{\overline\Omega}|\mathrm{Re}\,g_j|},
\]
and for Test~3 also the imaginary parts and the corresponding error.

\emph{Stress test.} In addition, we take $g_1$ and $g_2$ shaped as the
letters Y and X, built from smooth ridges of width $0.2$ along the
strokes. For this test, we used $N=16$.

\subsection{Reconstruction results}
\label{sec:numrecon}

\begin{figure}[htbp]
\centering
\begin{subfigure}[b]{0.31\textwidth}
\centering
\includegraphics[width=\linewidth]{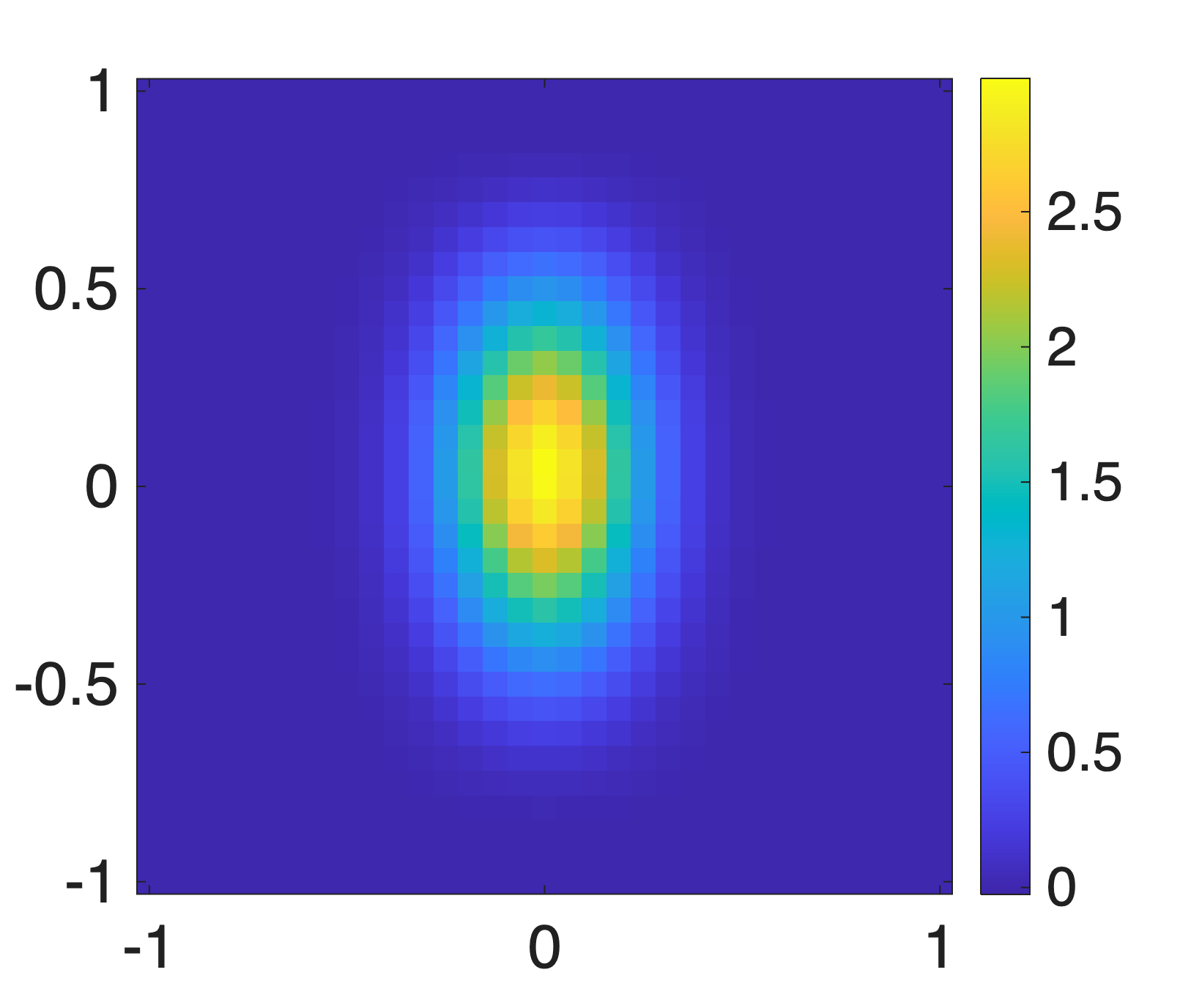}
\caption{True $g_1$}
\end{subfigure}\hfill
\begin{subfigure}[b]{0.31\textwidth}
\centering
\includegraphics[width=\linewidth]{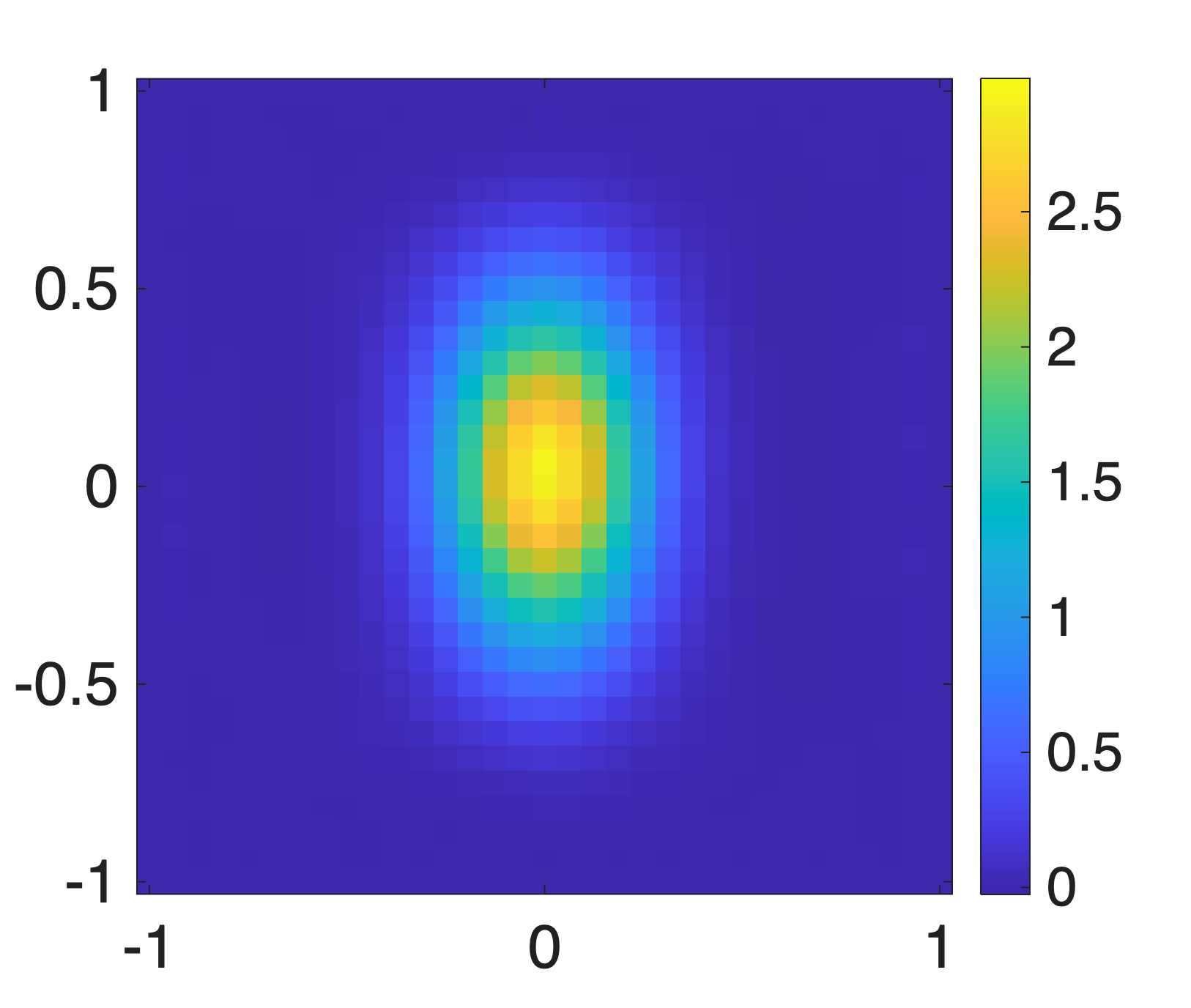}
\caption{Computed $\mathrm{Re}\,g_1$}
\end{subfigure}\hfill
\begin{subfigure}[b]{0.31\textwidth}
\centering
\includegraphics[width=\linewidth]{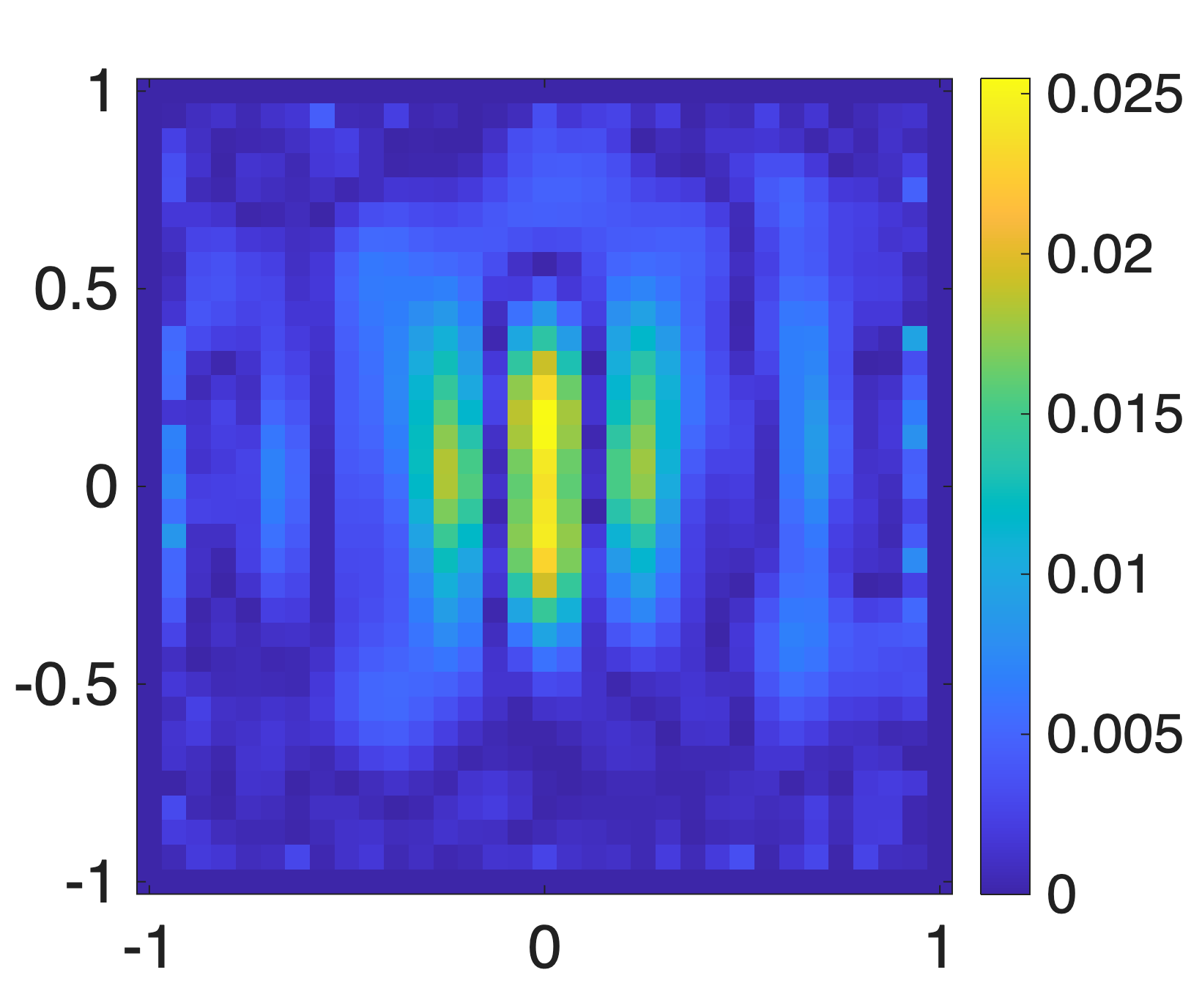}
\caption{Error $\mathrm{Re}\,g_1$}
\end{subfigure}

\medskip
\begin{subfigure}[b]{0.31\textwidth}
\centering
\includegraphics[width=\linewidth]{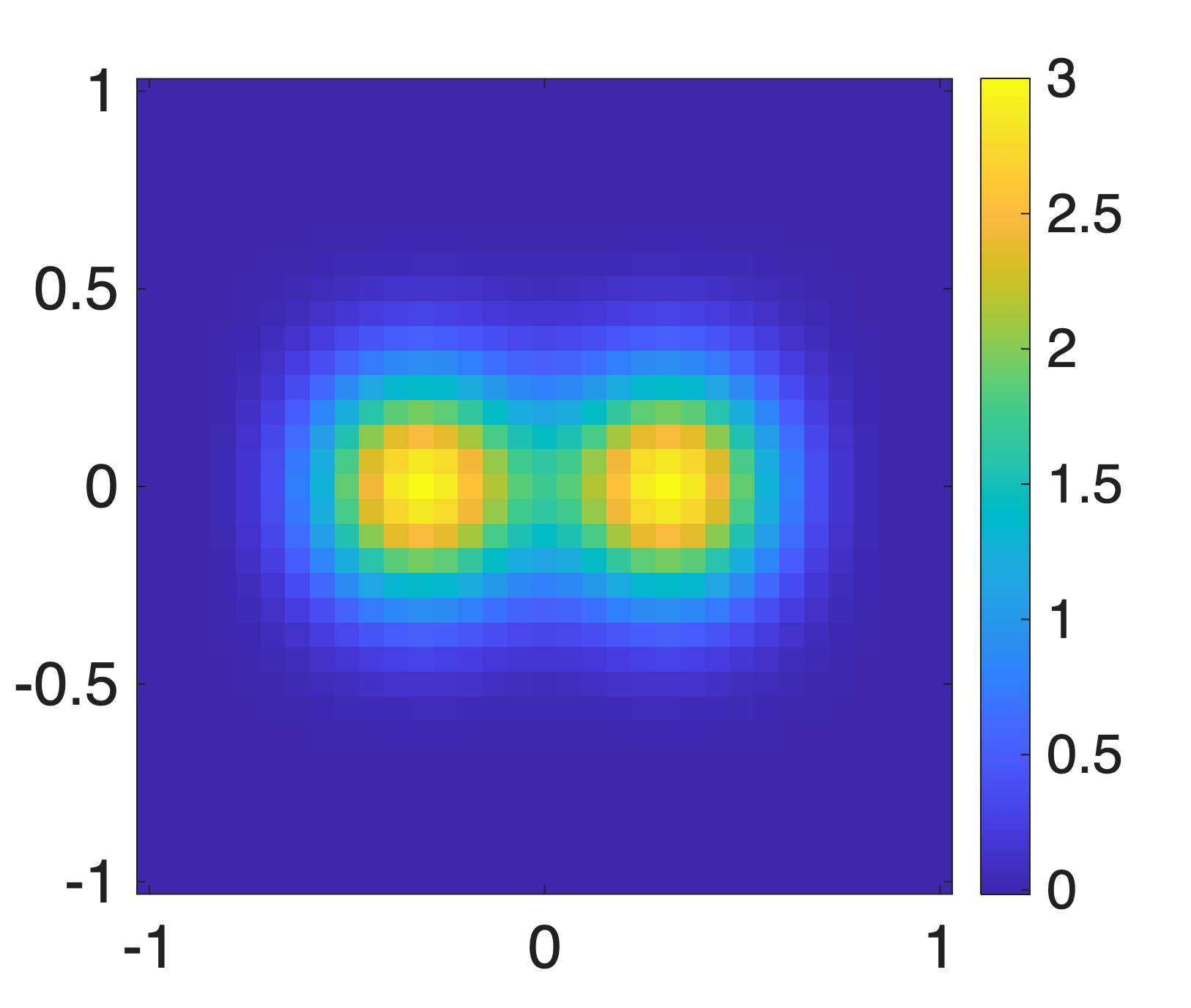}
\caption{True $g_2$}
\end{subfigure}\hfill
\begin{subfigure}[b]{0.31\textwidth}
\centering
\includegraphics[width=\linewidth]{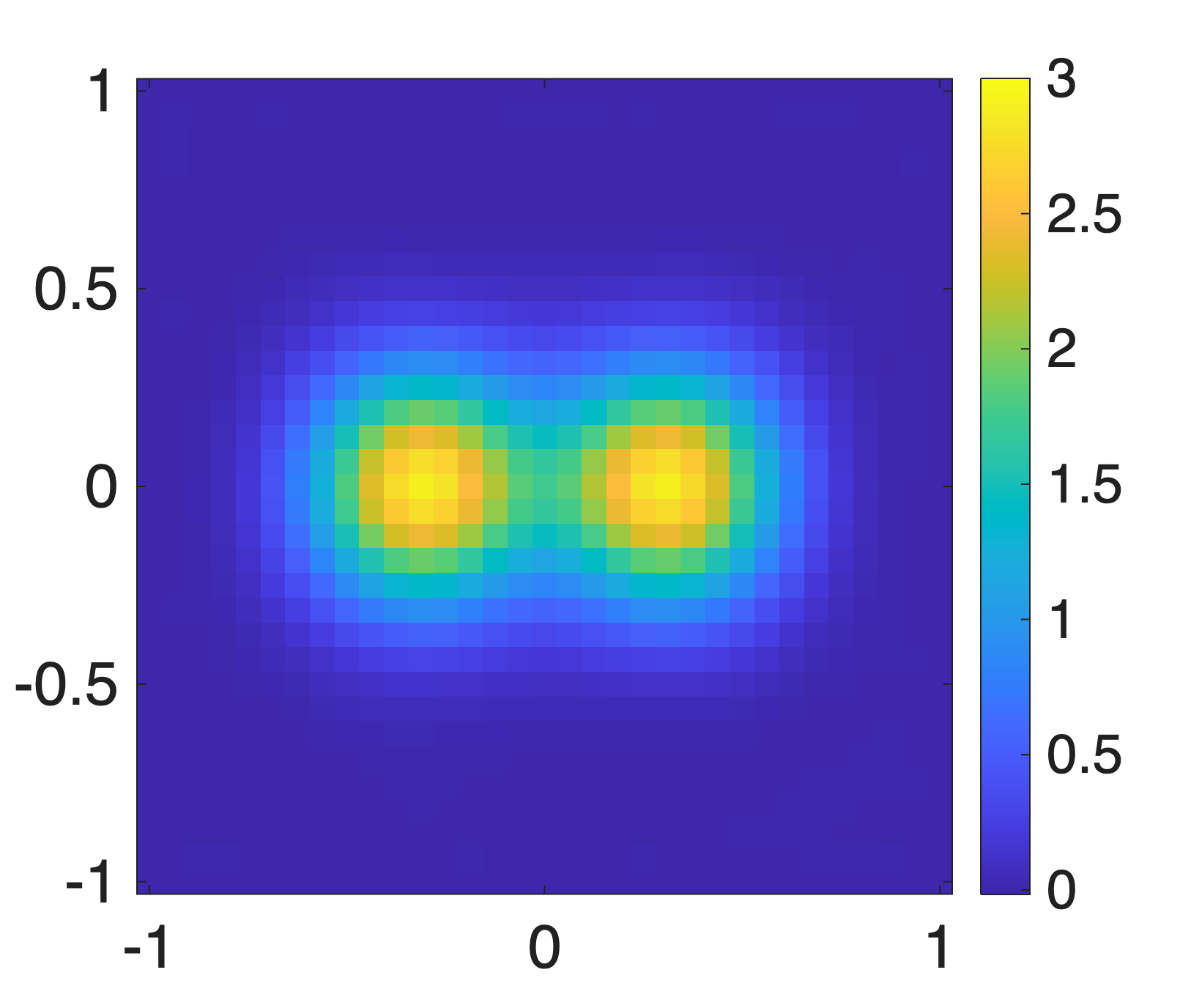}
\caption{Computed $\mathrm{Re}\,g_2$}
\end{subfigure}\hfill
\begin{subfigure}[b]{0.31\textwidth}
\centering
\includegraphics[width=\linewidth]{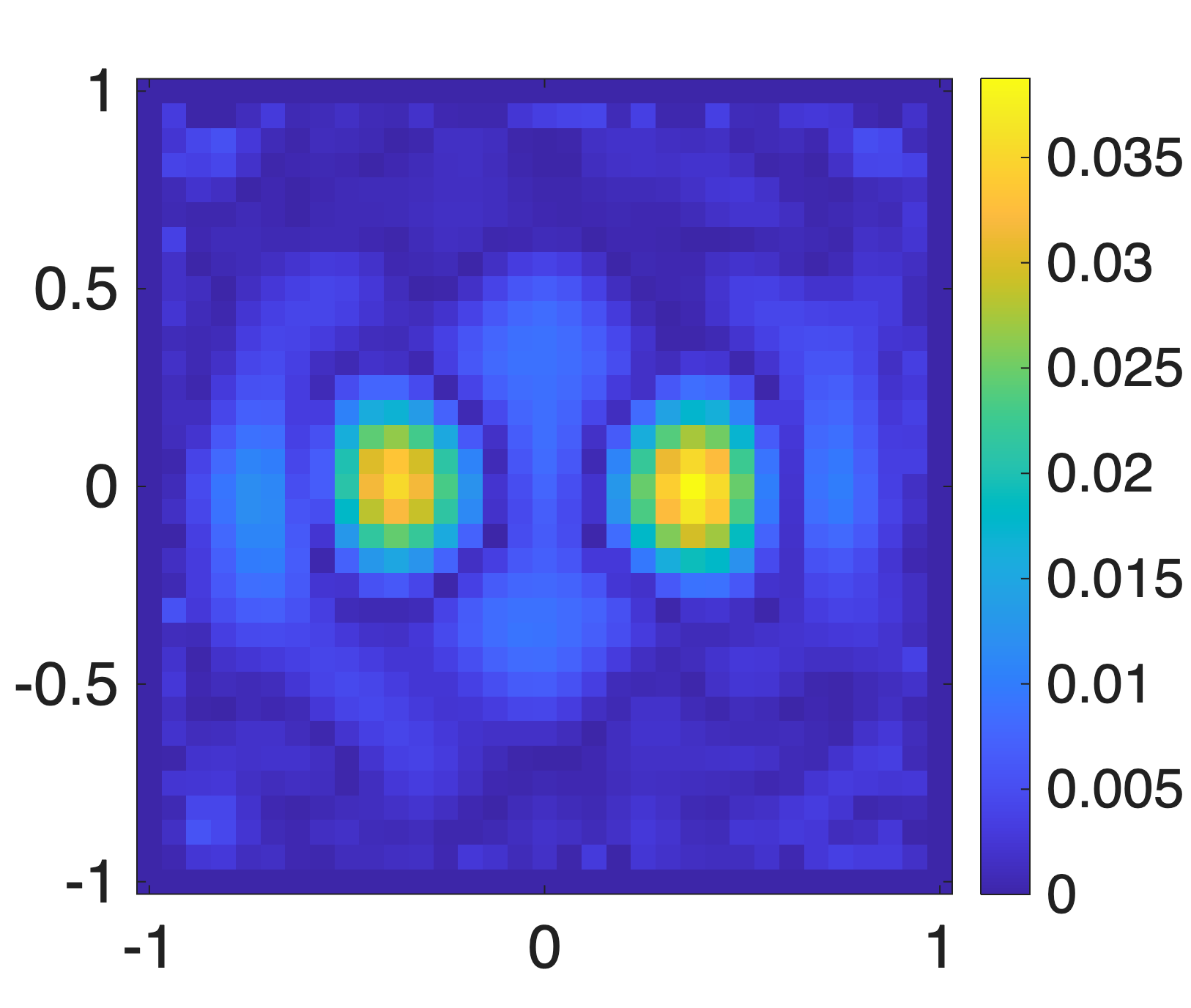}
\caption{Error $\mathrm{Re}\,g_2$}
\end{subfigure}
\caption{Test~1 with $\delta=10\%$: true initial states, real parts of the
computed initial states, and the relative pointwise error of the real part
$|\mathrm{Re}(g_j^{\mathrm{comp}}-g_j)|/\max|\mathrm{Re}\,g_j|$. The
spurious imaginary part of the reconstruction (about $3\%$ of $\|g\|$) is
not shown.}
\label{fig:test1}
\end{figure}

\begin{figure}[htbp]
\centering
\begin{subfigure}[b]{0.31\textwidth}
\centering
\includegraphics[width=\linewidth]{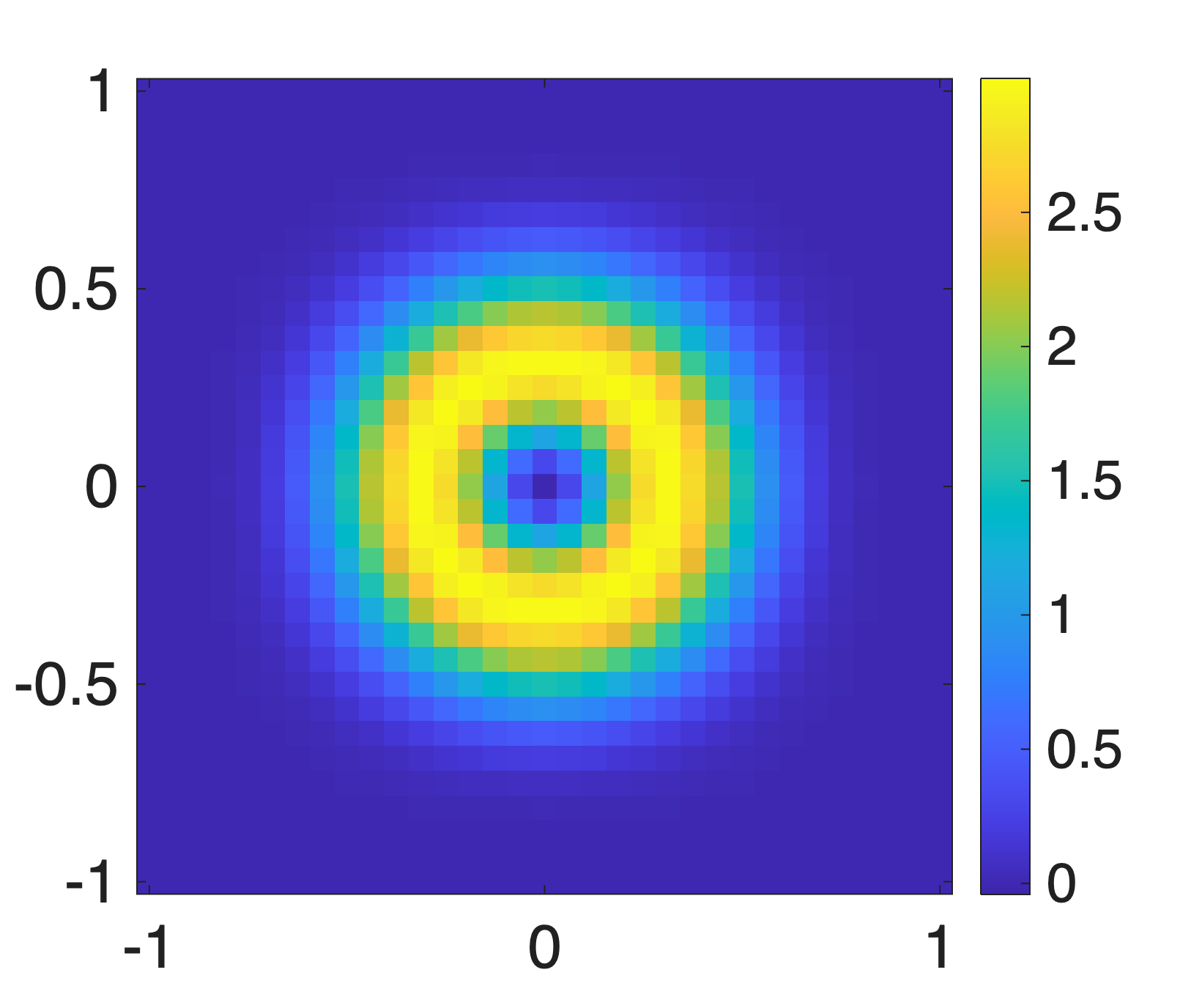}
\caption{True $g_1$}
\end{subfigure}\hfill
\begin{subfigure}[b]{0.31\textwidth}
\centering
\includegraphics[width=\linewidth]{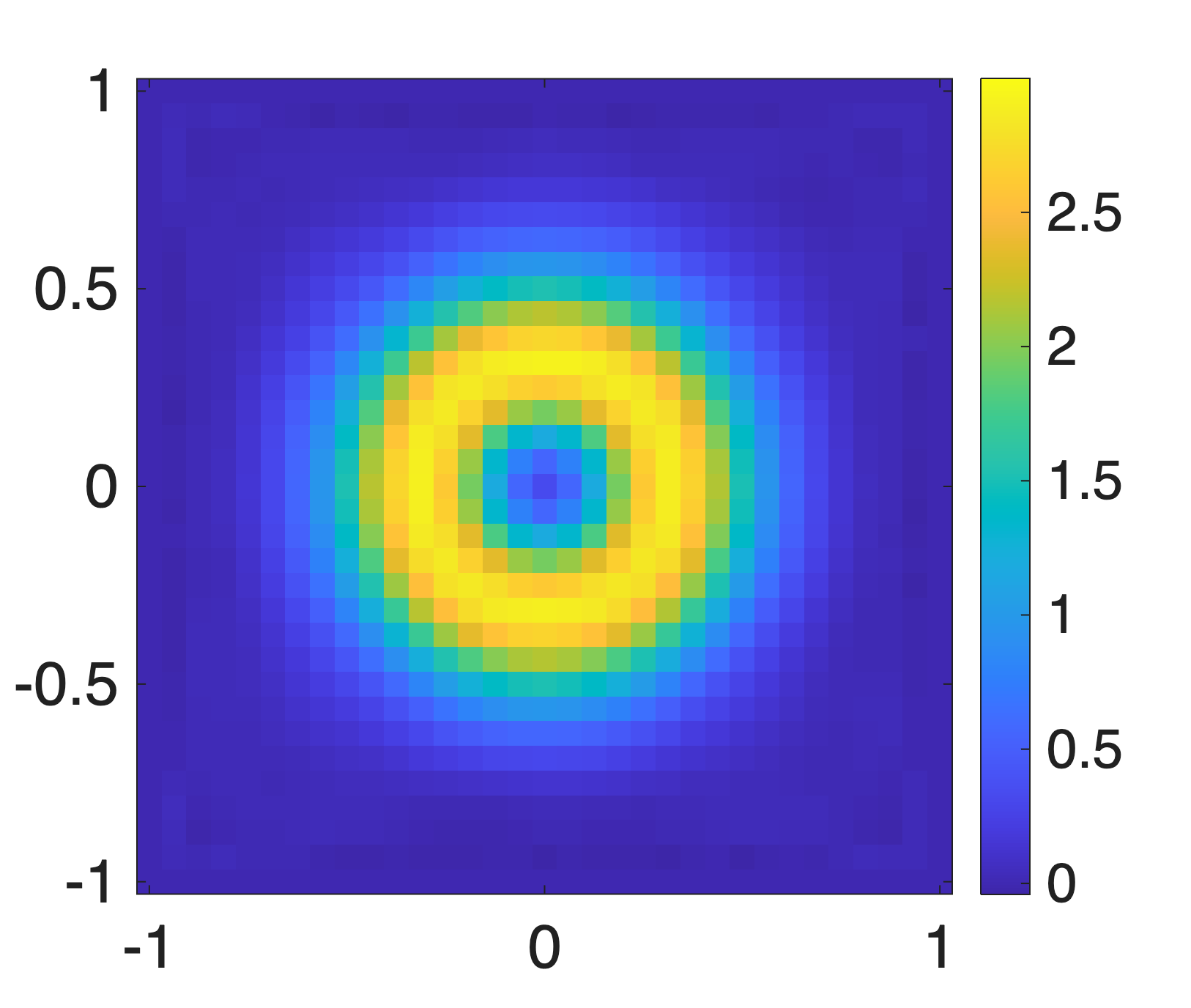}
\caption{Computed $\mathrm{Re}\,g_1$}
\end{subfigure}\hfill
\begin{subfigure}[b]{0.31\textwidth}
\centering
\includegraphics[width=\linewidth]{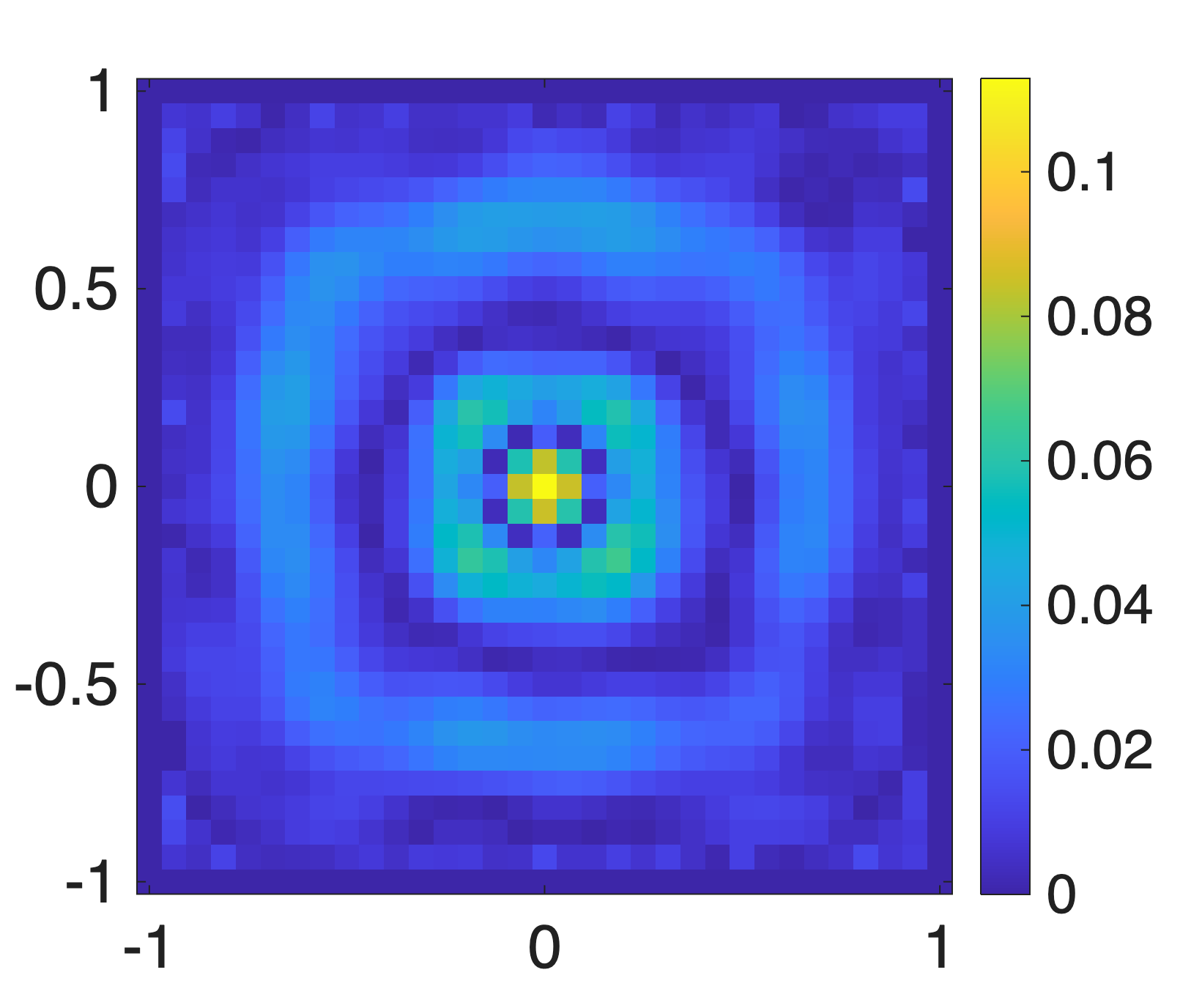}
\caption{Error $\mathrm{Re}\,g_1$}
\end{subfigure}

\medskip
\begin{subfigure}[b]{0.31\textwidth}
\centering
\includegraphics[width=\linewidth]{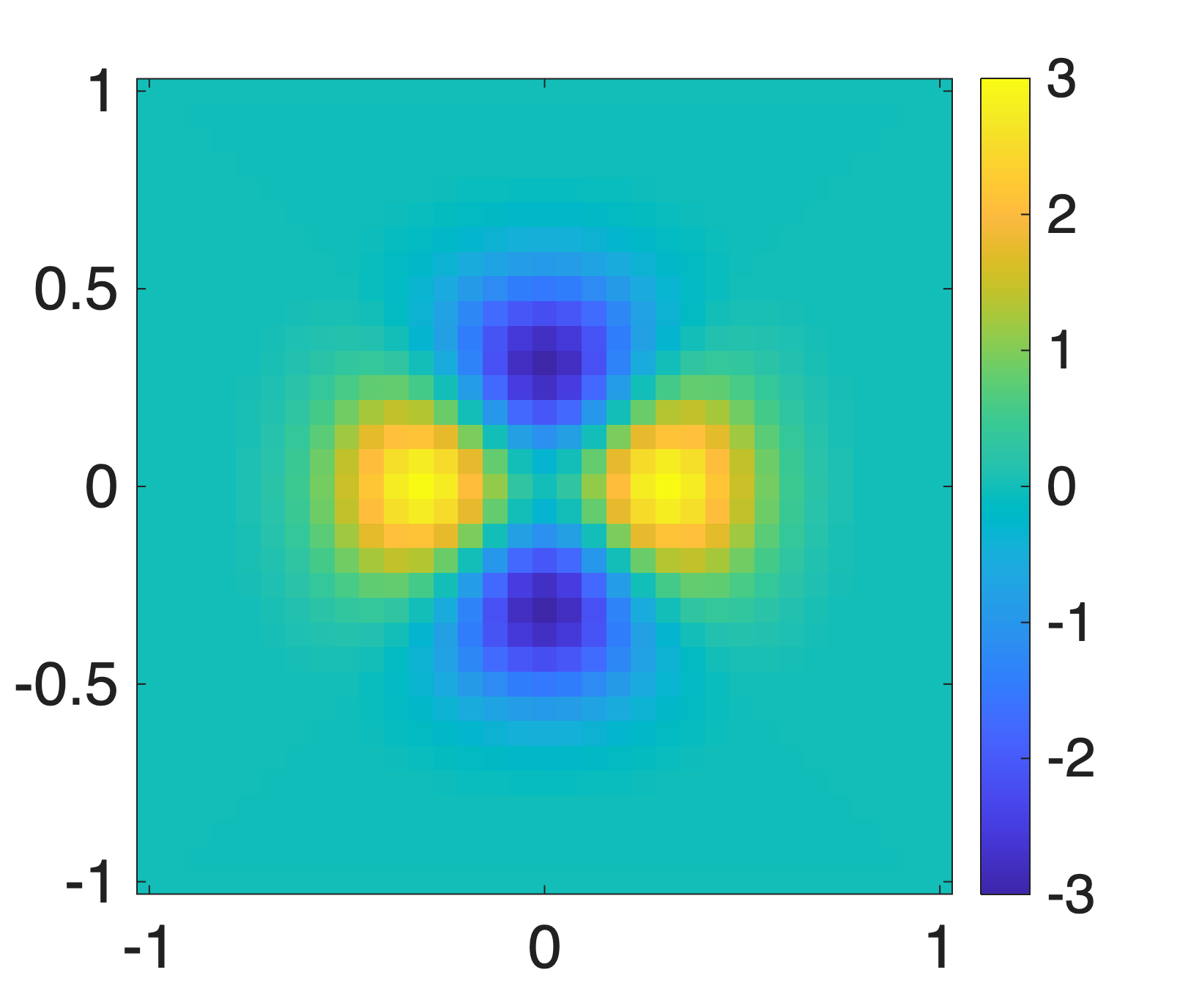}
\caption{True $g_2$}
\end{subfigure}\hfill
\begin{subfigure}[b]{0.31\textwidth}
\centering
\includegraphics[width=\linewidth]{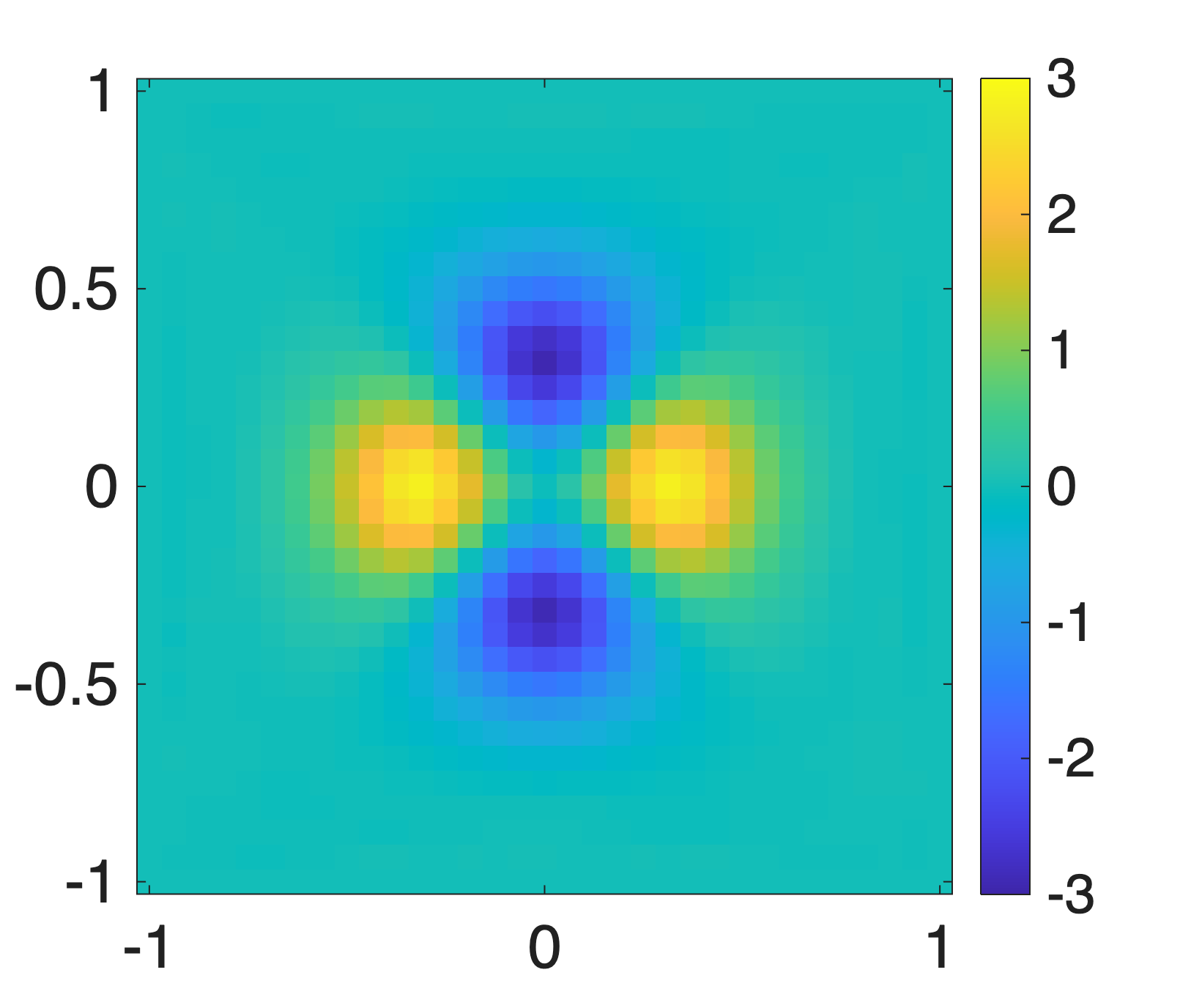}
\caption{Computed $\mathrm{Re}\,g_2$}
\end{subfigure}\hfill
\begin{subfigure}[b]{0.31\textwidth}
\centering
\includegraphics[width=\linewidth]{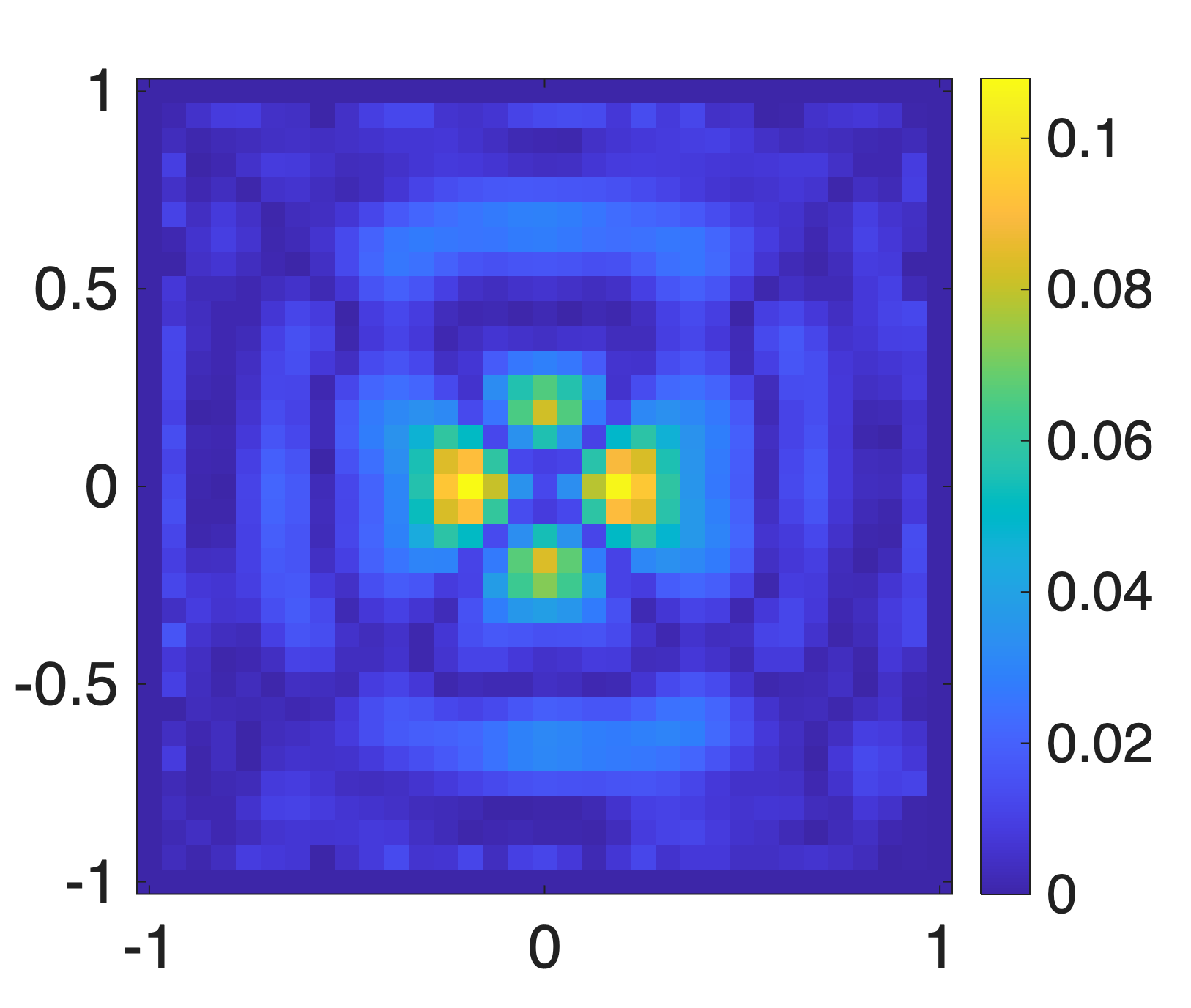}
\caption{Error $\mathrm{Re}\,g_2$}
\end{subfigure}
\caption{Test~2 with $\delta=10\%$: true initial states, real parts of the
computed initial states, and the relative pointwise error of the real part
$|\mathrm{Re}(g_j^{\mathrm{comp}}-g_j)|/\max|\mathrm{Re}\,g_j|$. The
spurious imaginary part of the reconstruction (about $8\%$ of $\|g\|$) is
not shown; it is the larger part of the error.}
\label{fig:test2}
\end{figure}

\begin{figure}[htbp]
\centering
\begin{subfigure}[b]{0.27\textwidth}
\centering
\includegraphics[width=\linewidth]{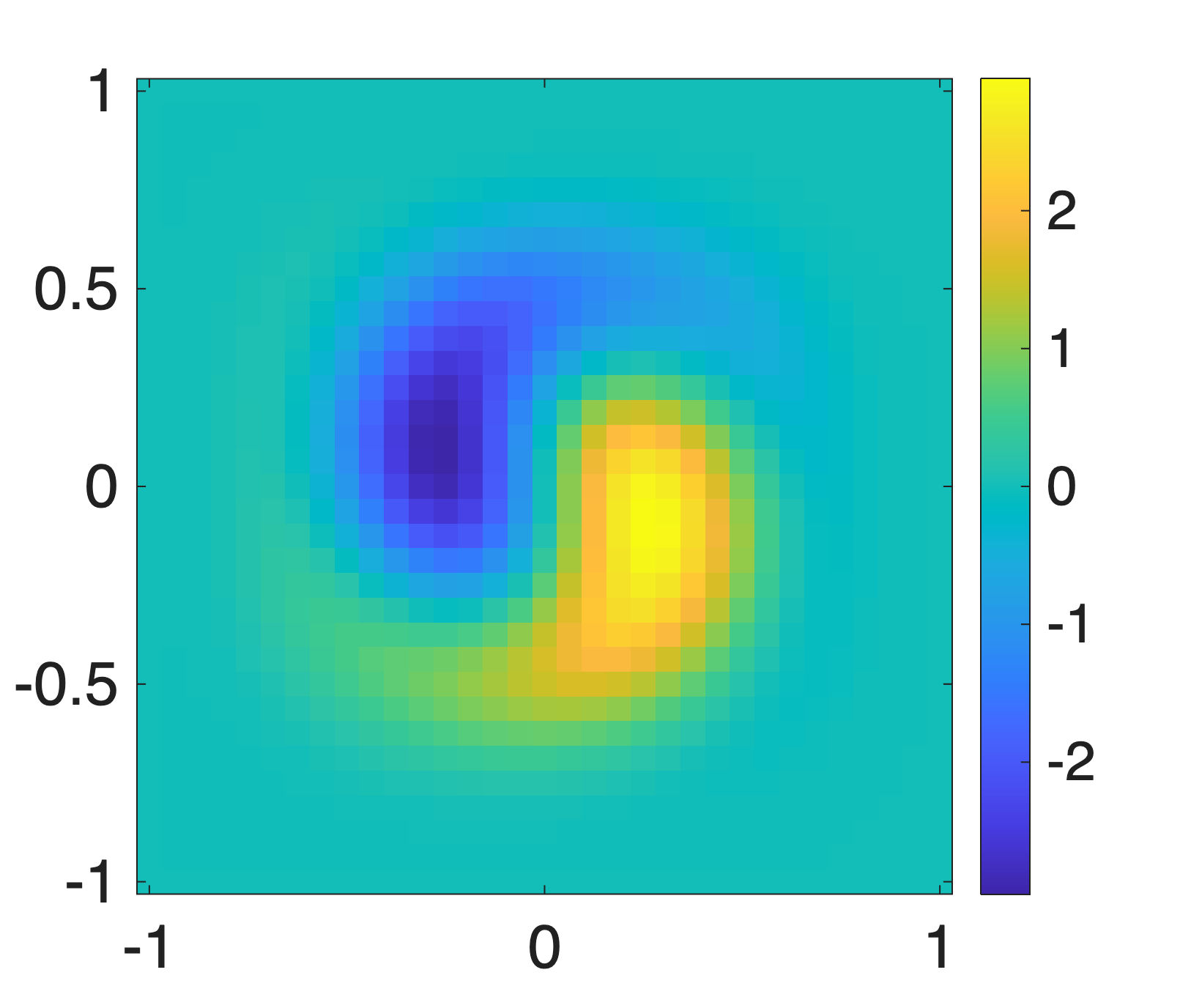}
\caption{True $\mathrm{Re}\,g_1$}
\end{subfigure}\hfill
\begin{subfigure}[b]{0.27\textwidth}
\centering
\includegraphics[width=\linewidth]{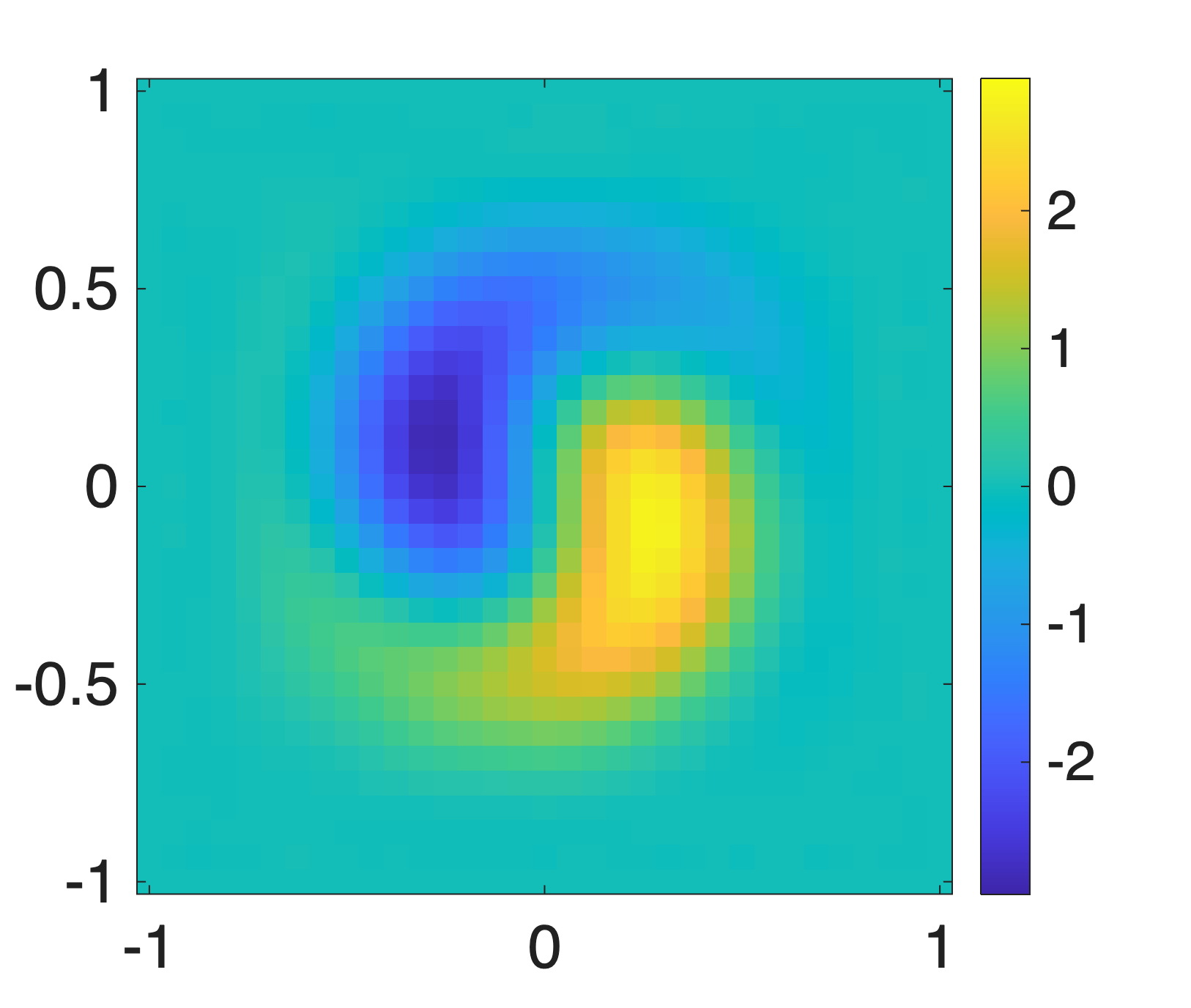}
\caption{Computed $\mathrm{Re}\,g_1$}
\end{subfigure}\hfill
\begin{subfigure}[b]{0.27\textwidth}
\centering
\includegraphics[width=\linewidth]{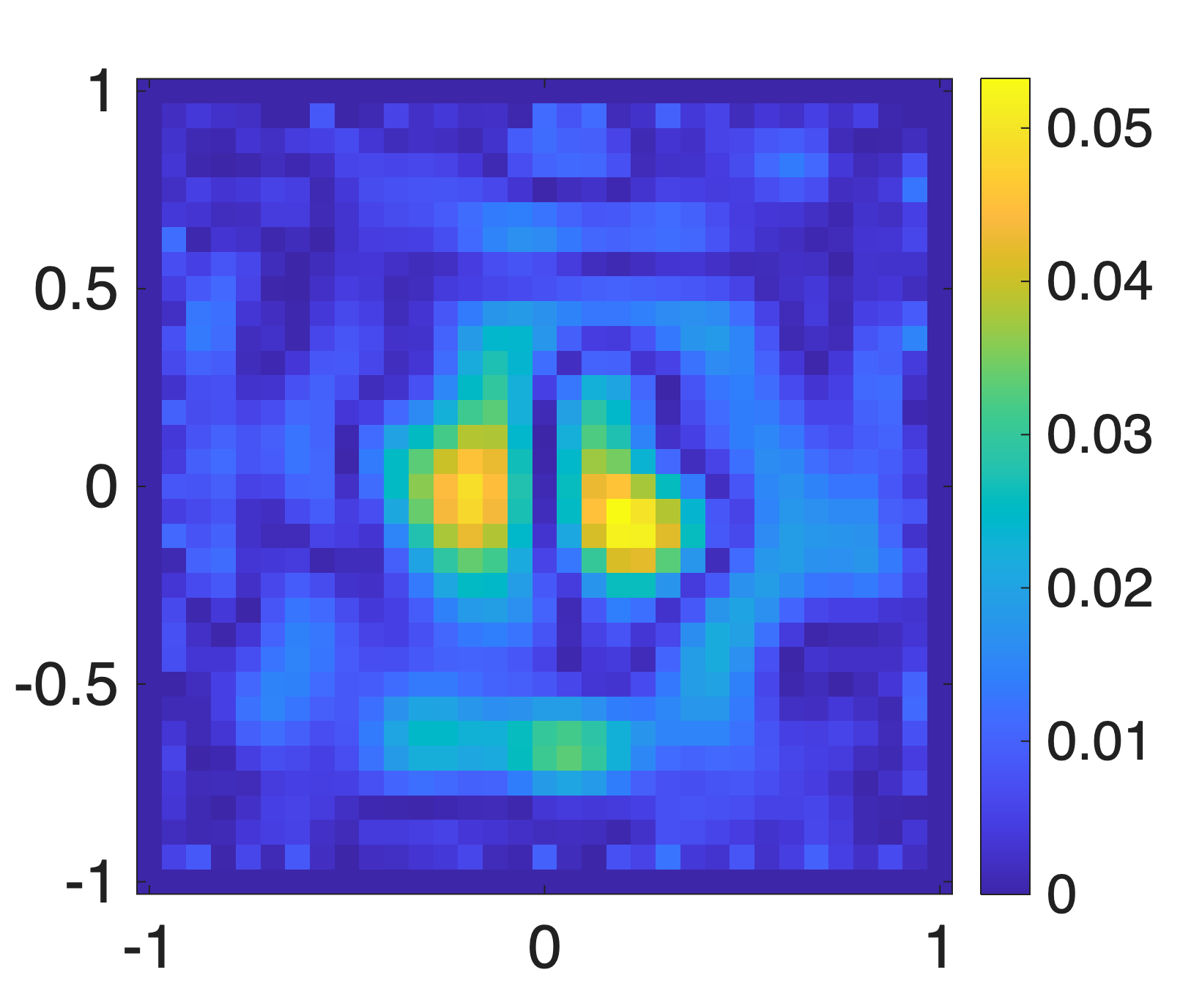}
\caption{Error $\mathrm{Re}\,g_1$}
\end{subfigure}

\medskip
\begin{subfigure}[b]{0.27\textwidth}
\centering
\includegraphics[width=\linewidth]{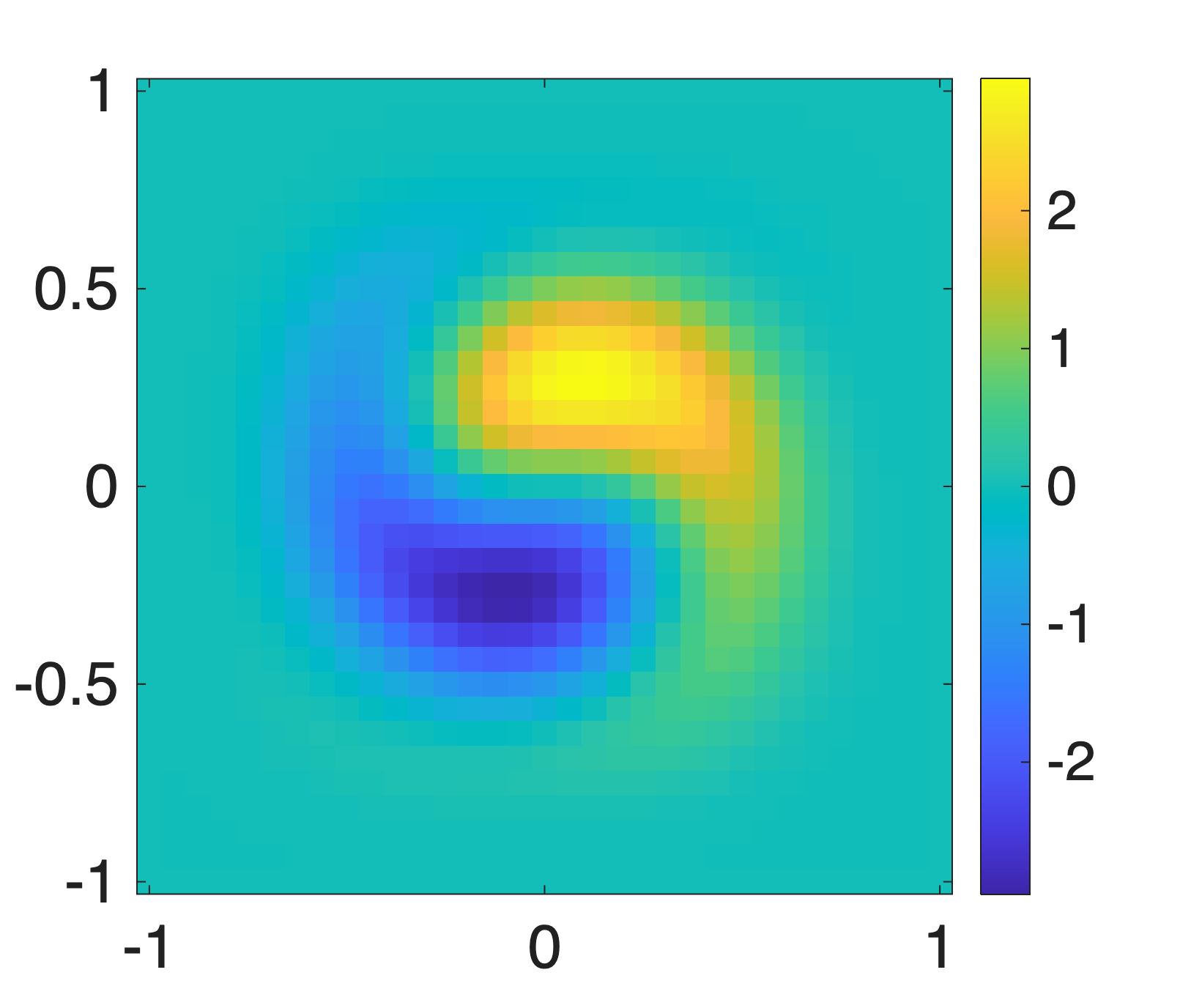}
\caption{True $\mathrm{Im}\,g_1$}
\end{subfigure}\hfill
\begin{subfigure}[b]{0.27\textwidth}
\centering
\includegraphics[width=\linewidth]{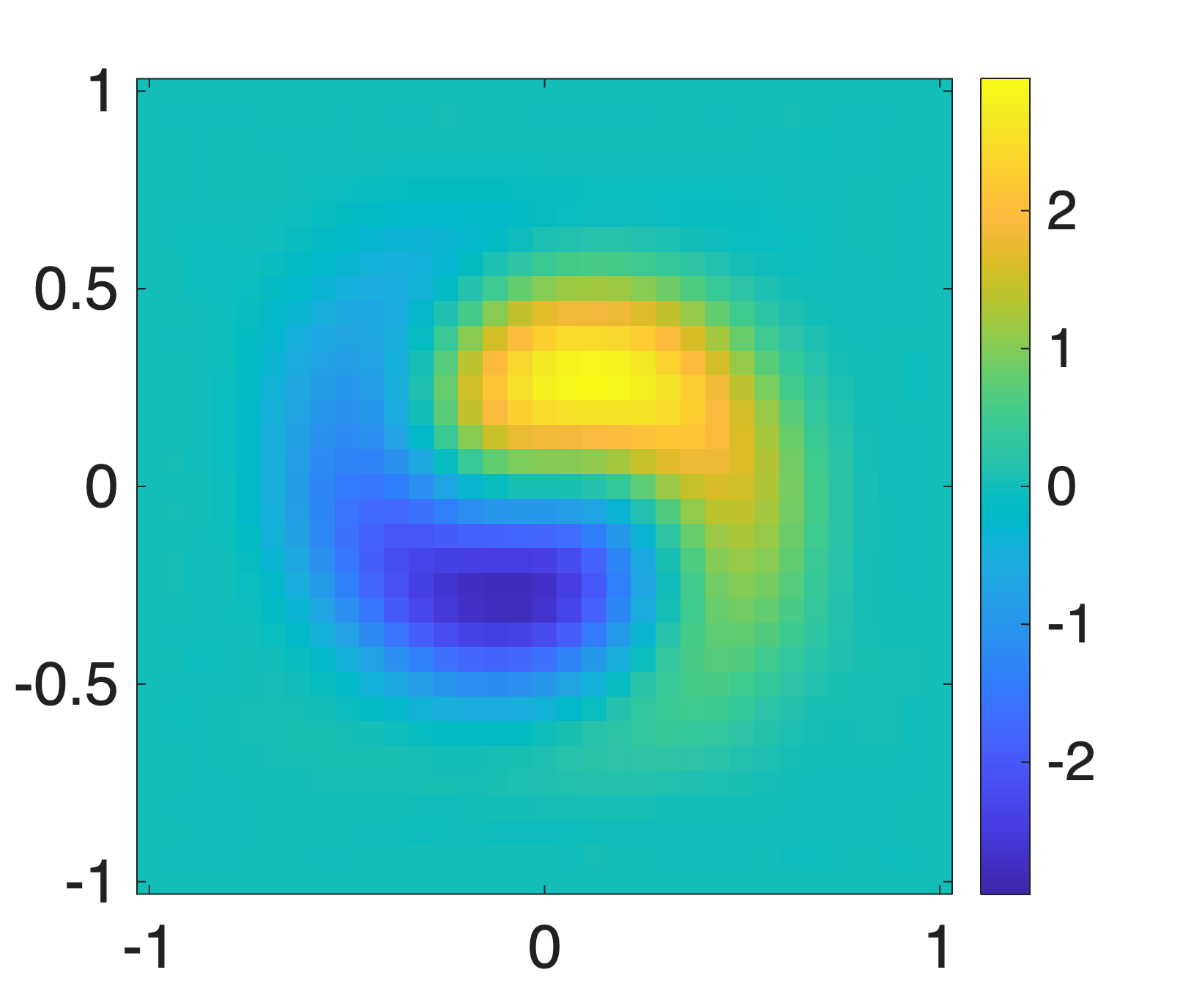}
\caption{Computed $\mathrm{Im}\,g_1$}
\end{subfigure}\hfill
\begin{subfigure}[b]{0.27\textwidth}
\centering
\includegraphics[width=\linewidth]{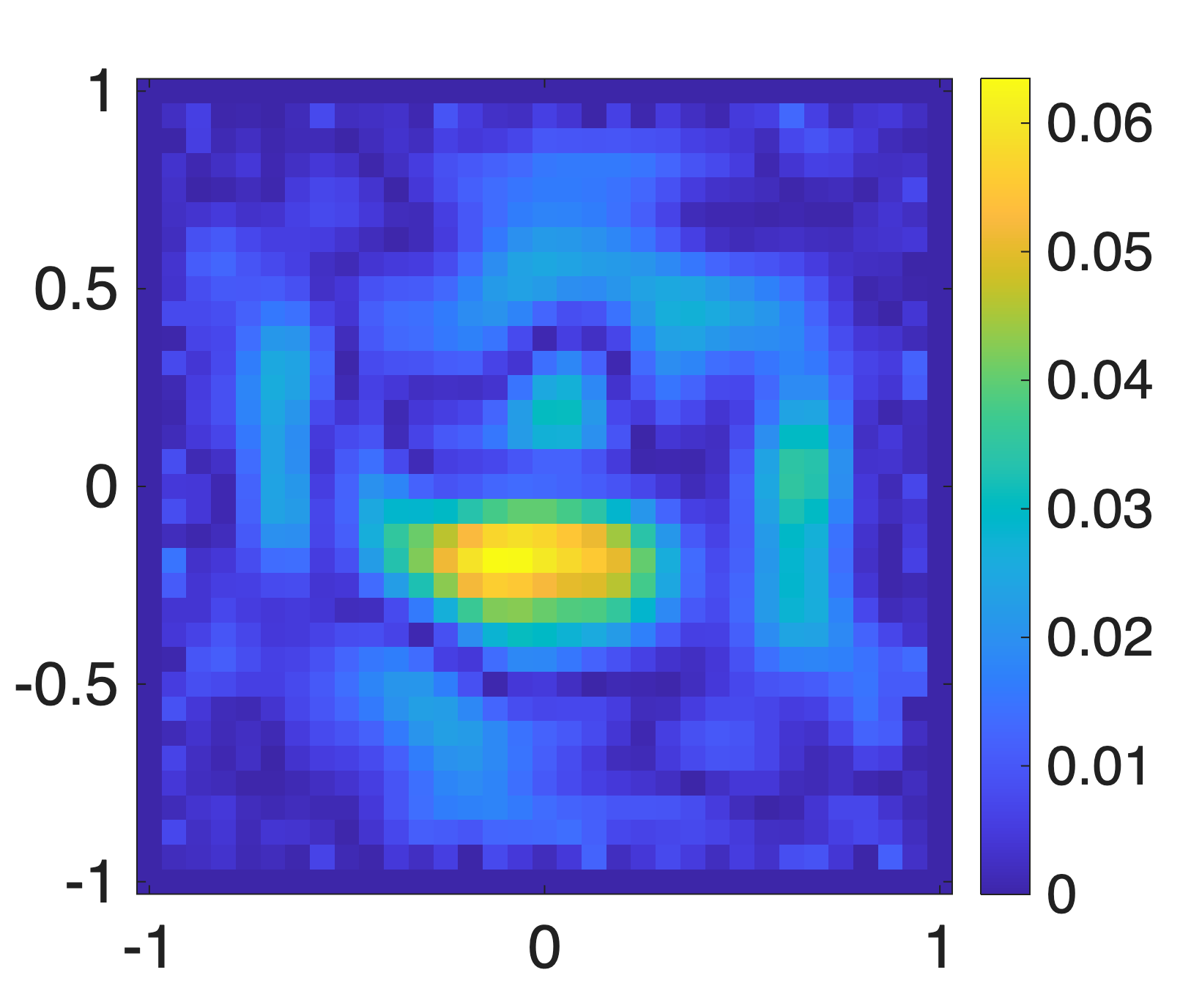}
\caption{Error $\mathrm{Im}\,g_1$}
\end{subfigure}

\medskip
\begin{subfigure}[b]{0.27\textwidth}
\centering
\includegraphics[width=\linewidth]{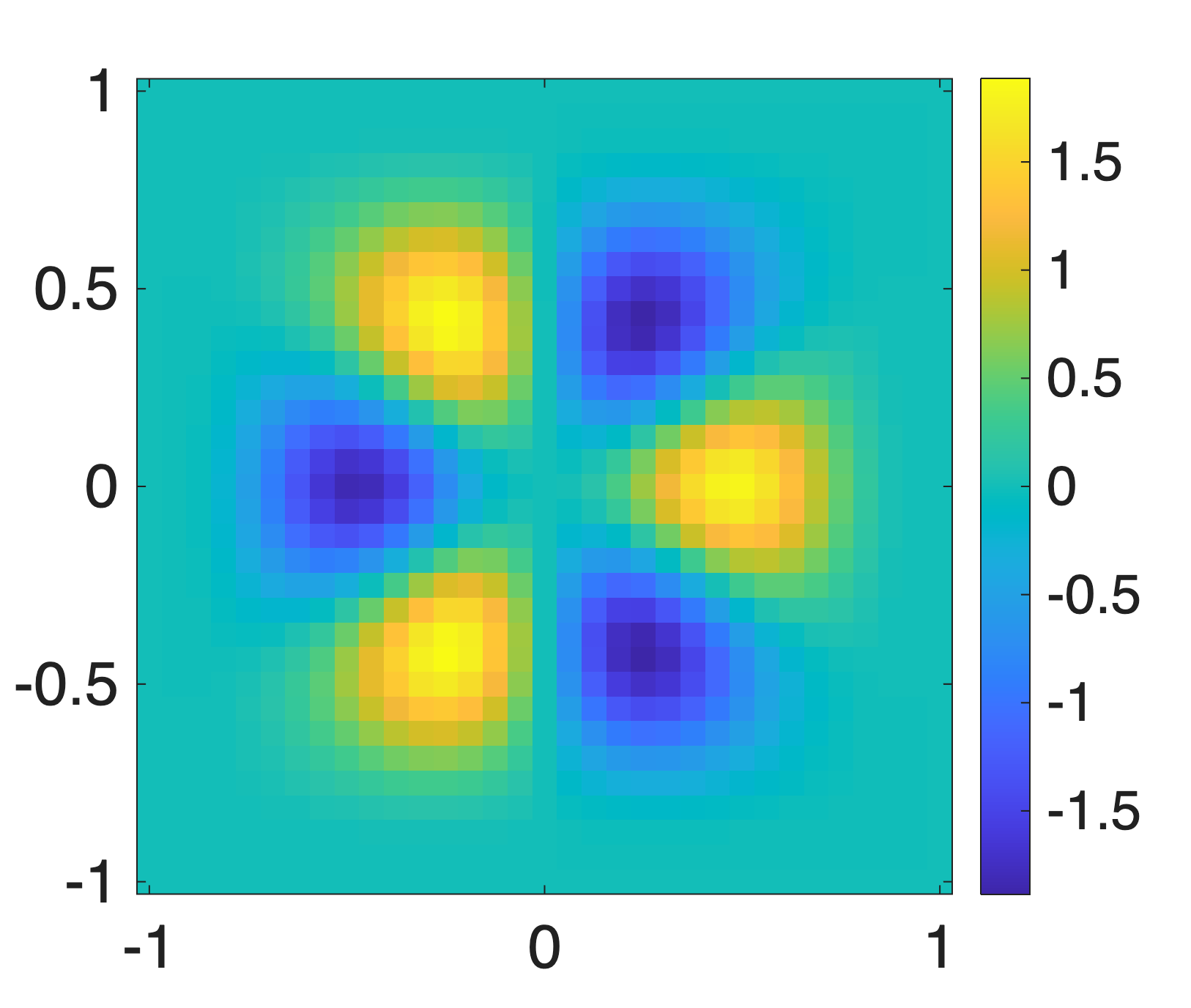}
\caption{True $\mathrm{Re}\,g_2$}
\end{subfigure}\hfill
\begin{subfigure}[b]{0.27\textwidth}
\centering
\includegraphics[width=\linewidth]{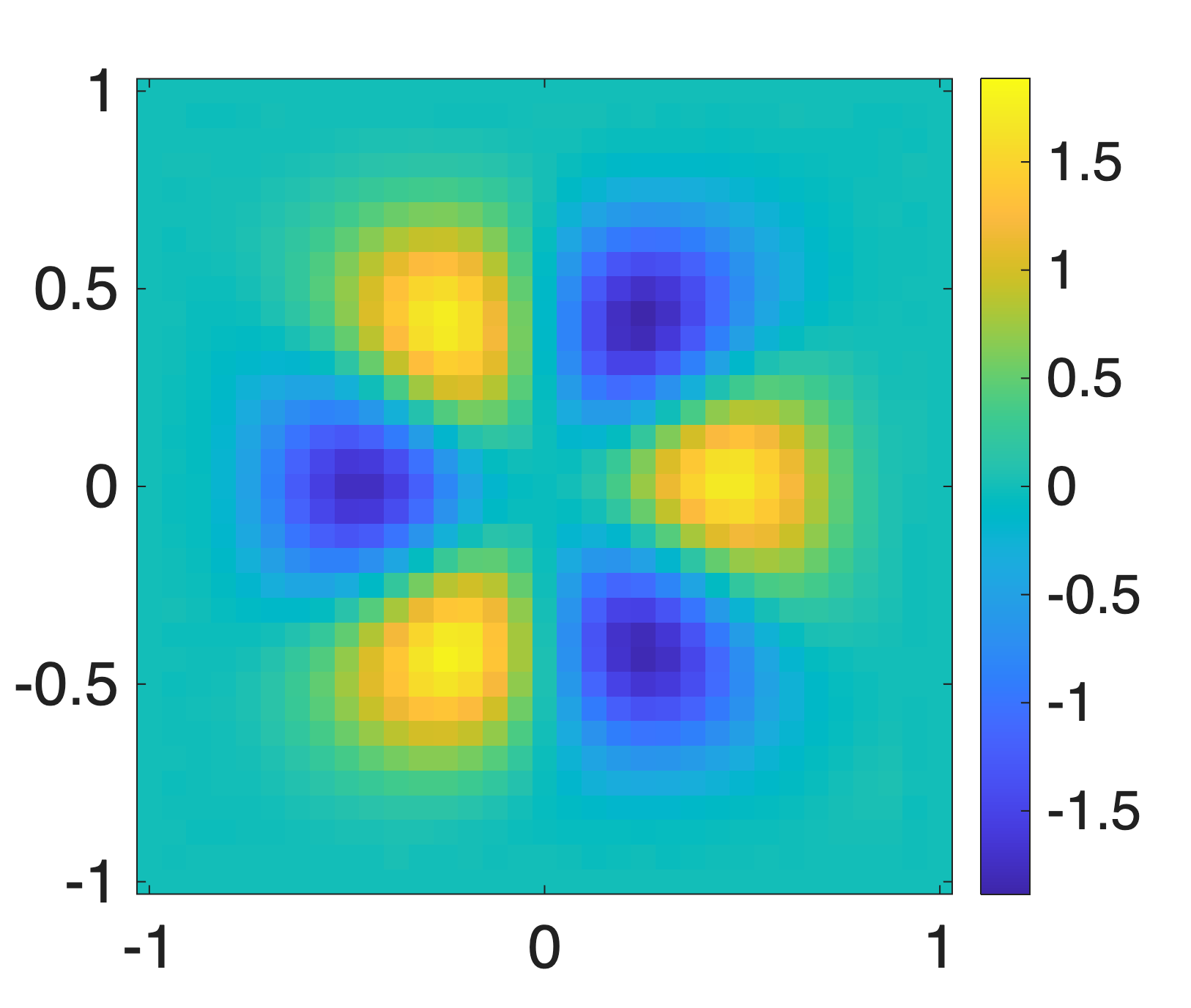}
\caption{Computed $\mathrm{Re}\,g_2$}
\end{subfigure}\hfill
\begin{subfigure}[b]{0.27\textwidth}
\centering
\includegraphics[width=\linewidth]{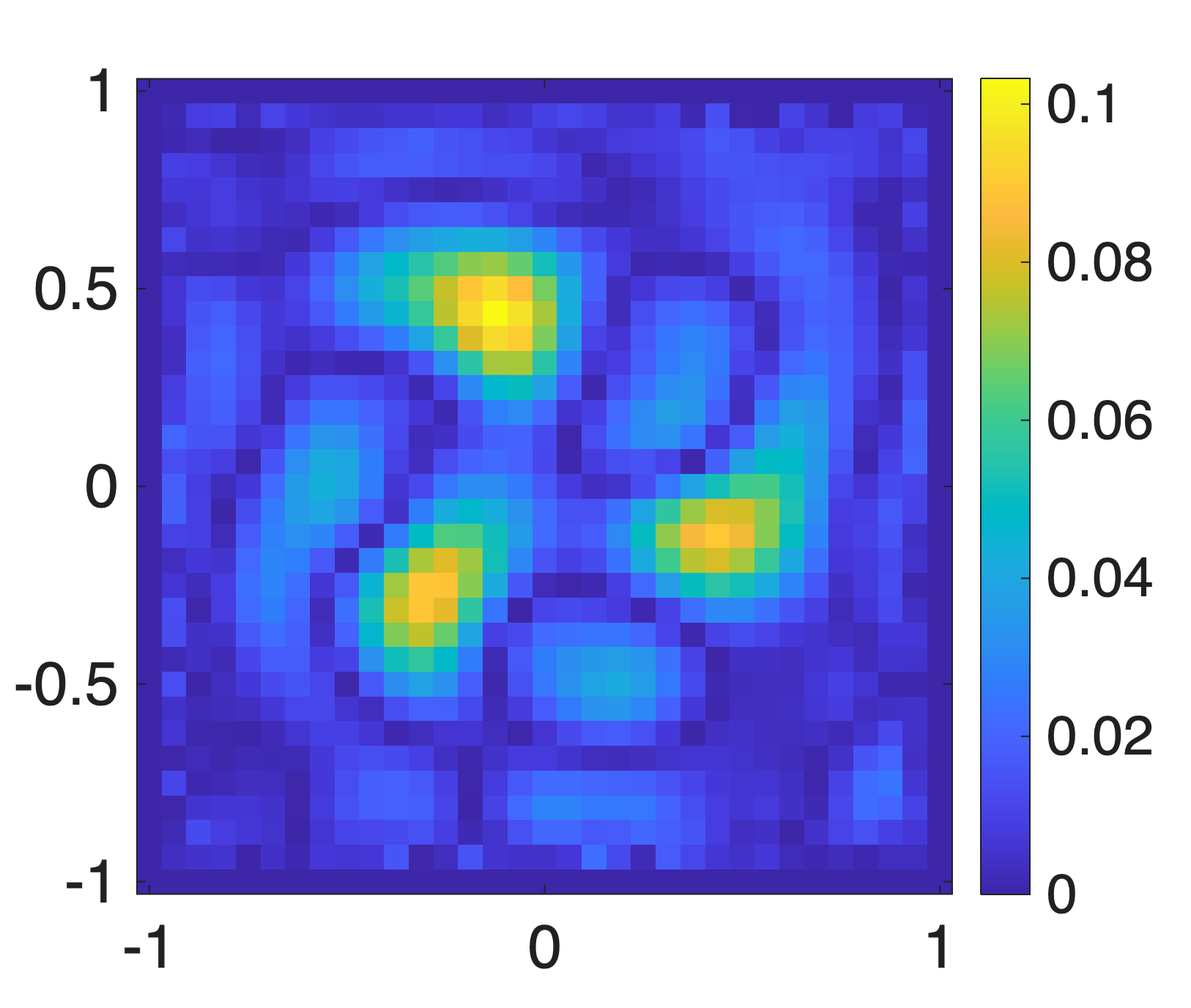}
\caption{Error $\mathrm{Re}\,g_2$}
\end{subfigure}

\medskip
\begin{subfigure}[b]{0.27\textwidth}
\centering
\includegraphics[width=\linewidth]{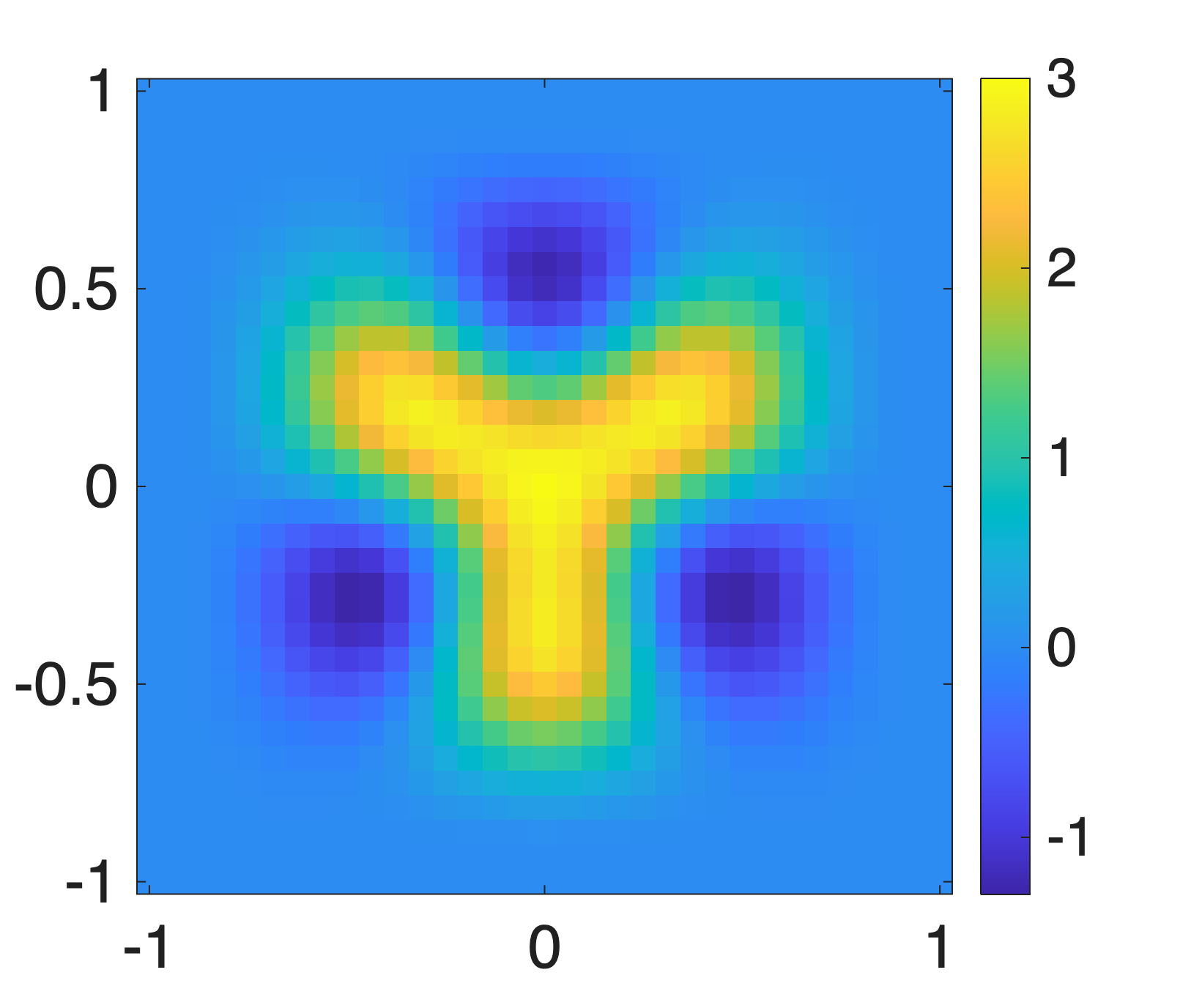}
\caption{True $\mathrm{Im}\,g_2$}
\end{subfigure}\hfill
\begin{subfigure}[b]{0.27\textwidth}
\centering
\includegraphics[width=\linewidth]{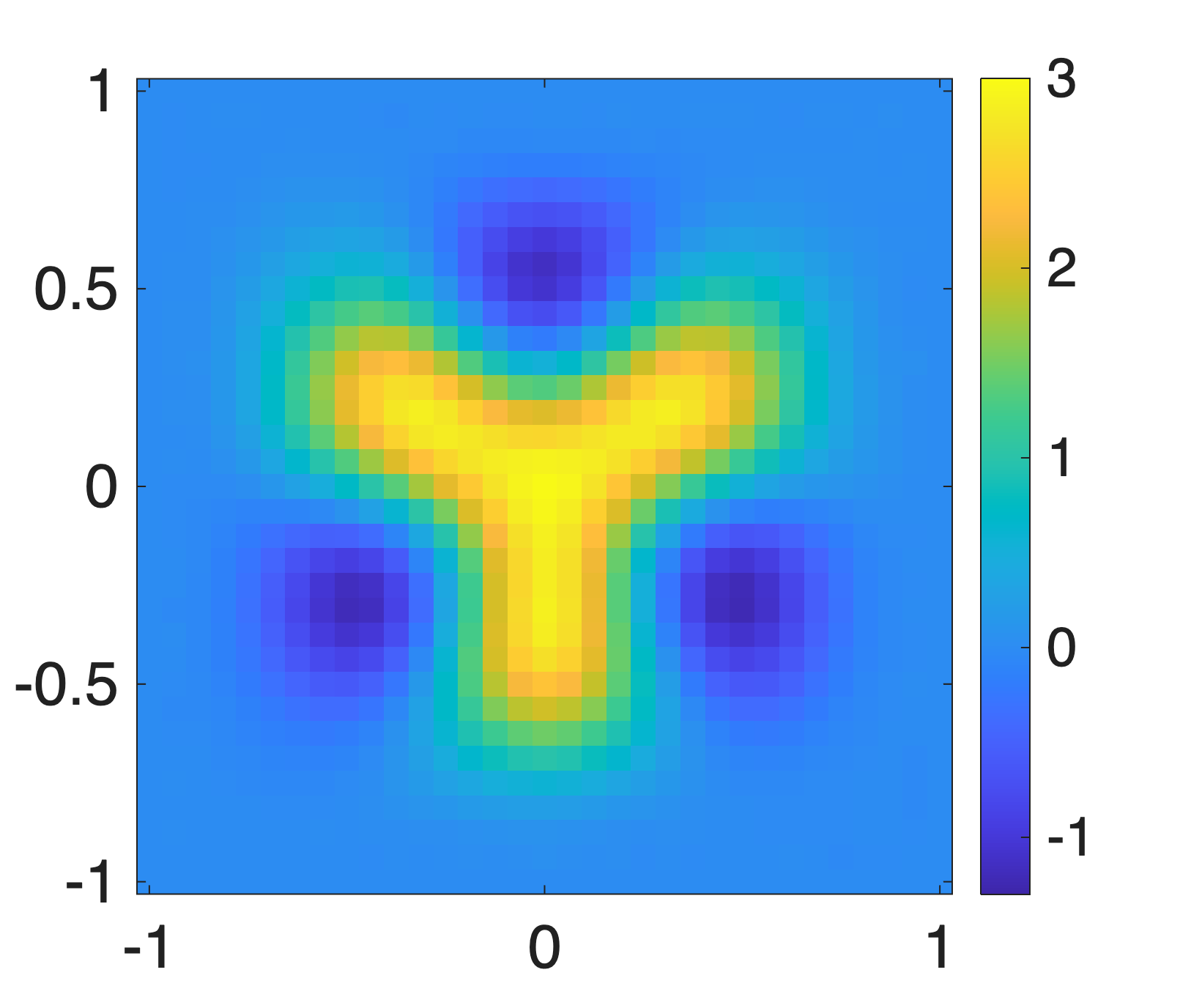}
\caption{Computed $\mathrm{Im}\,g_2$}
\end{subfigure}\hfill
\begin{subfigure}[b]{0.27\textwidth}
\centering
\includegraphics[width=\linewidth]{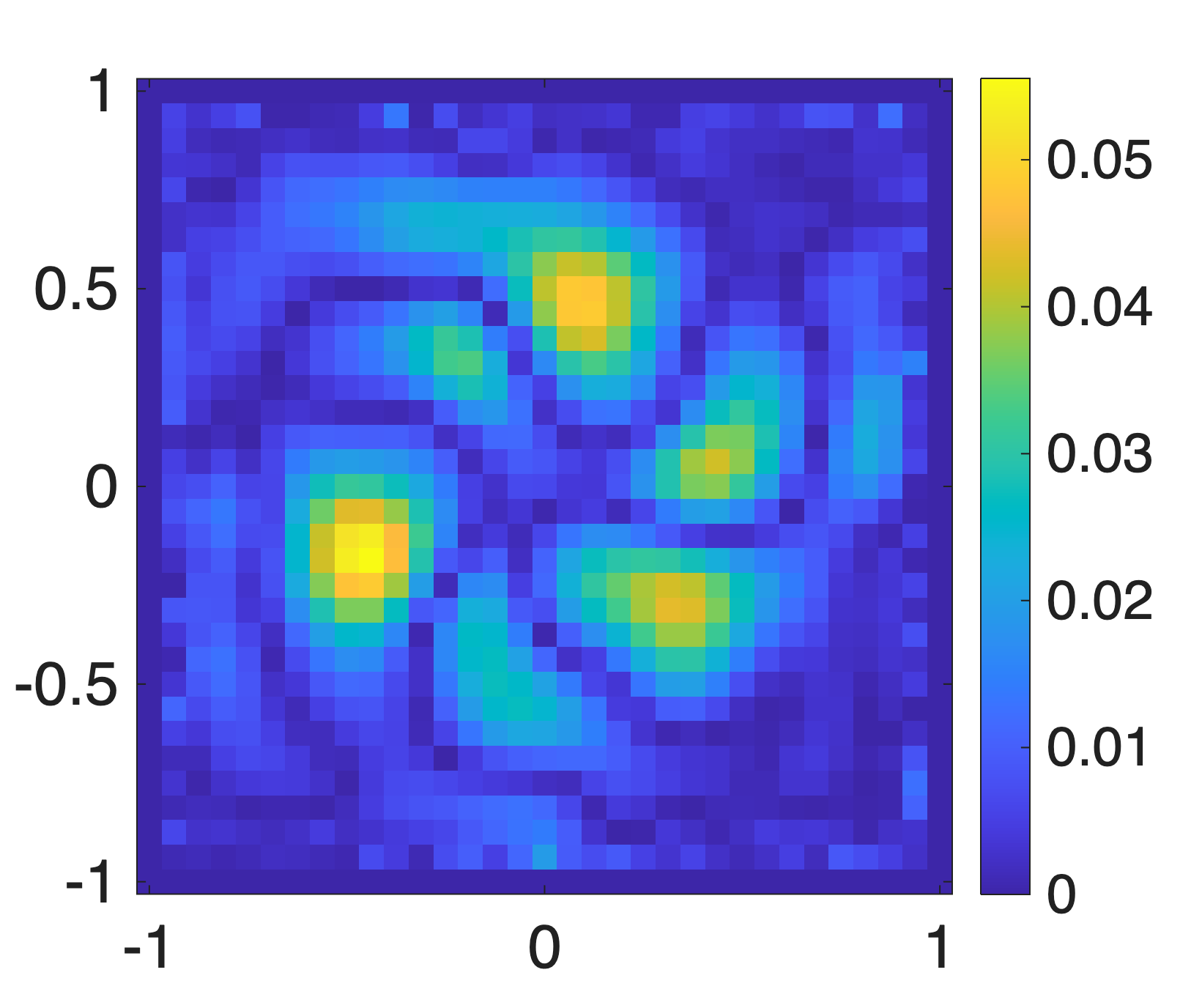}
\caption{Error $\mathrm{Im}\,g_2$}
\end{subfigure}
\caption{Test~3 with $\delta=10\%$: real and imaginary parts of the true
and computed initial states, and the relative pointwise errors
$|\mathrm{Re}(g_j^{\mathrm{comp}}-g_j)|/\max|\mathrm{Re}\,g_j|$ and
$|\mathrm{Im}(g_j^{\mathrm{comp}}-g_j)|/\max|\mathrm{Im}\,g_j|$. Since
$\max|\mathrm{Re}\,g_2|\approx1.8$ is smaller than $\max|g_2|=3$, the
relative error in~(i) appears larger than in the other panels.}
\label{fig:test3}
\end{figure}

Figures~\ref{fig:test1}--\ref{fig:test3} show the reconstructions with
$\delta=10\%$, and Table~\ref{tab:recon} lists the errors for all three
tests and noise levels. Without noise, the relative error is $4.09\%$
for Test~1, $10.26\%$ for Test~2 and $4.87\%$ for Test~3. Test~2, with
a ring and a sign-changing quadrupole, is the most difficult. In
Test~3 the spiral vortex and the vortex lattice are reconstructed with
$E_1=4.66\%$ and $E_2=5.08\%$, so the complex-valued initial states are
recovered about as accurately, in the relative $L^2$ norm, as the real
states of Test~1.
The projection error is $1.96\%$ for Test~1, $5.40\%$ for Test~2 and
$2.21\%$ for Test~3. In all three tests, the discrepancy from the
projected exact initial state exceeds the endpoint projection error:
$E_{\mathrm{modal}}$ is $4.52\%$ against $E_{\mathrm{proj}}=1.96\%$,
$11.35\%$ against $5.40\%$, and $5.21\%$ against $2.21\%$. Since
$E_{\mathrm{modal}}$ also contains the effect of the truncation
residual, this comparison does not separate the inverse solver from the
temporal truncation; for Test~2, a larger $N$ reduces the error, see
Section~\ref{sec:numtrunc}.

Noise in the Neumann data changes the error by at most $0.73$
percentage points, at $\delta=20\%$: $E$ increases from $10.26\%$ to
$10.36\%$, $10.49\%$ and $10.85\%$ for Test~2 and from $4.87\%$ to
$4.94\%$, $5.09\%$ and $5.60\%$ for Test~3 at $\delta=5\%$, $10\%$ and
$20\%$. The largest change in a single component occurs for the vortex
lattice of Test~3, from $5.08\%$ to $5.92\%$. For Test~1 the errors at
$\delta=5\%$ and $10\%$ are slightly smaller than without noise
($4.04\%$ and $4.05\%$ against $4.09\%$), and at $\delta=20\%$ the
error is $4.24\%$; with one noise realization per level, these small
differences do not establish a systematic improvement. The projection onto the $N+1$ temporal
modes reduces the relative noise level to $\delta_N=2.00$--$2.01\%$ at
$\delta=5\%$, $3.99$--$4.03\%$ at $\delta=10\%$ and $7.98$--$8.05\%$ at
$\delta=20\%$. The projection removes the part of the noise outside the
span of $\Psi_0,\dots,\Psi_N$; perturbations concentrated in the retained
temporal modes may be attenuated less. The effect on the reconstruction
is much smaller still. The noise does show in the regularity of the iterates: the
largest discrete $H^4$ norm $M_{\mathrm{obs}}$ grows from at most $1.2$
times $\|V_N^*\|_{[H^4(\Omega)]^{2K(N+1)}}$ without noise to
$1.9$--$2.9$ times this norm at $\delta=10\%$ and $3.1$--$5.6$ times at
$\delta=20\%$, which is still below $M$.

For the real initial states of Tests~1 and~2, part of the error is a
spurious imaginary part: $\|\mathrm{Im}\,g^{\mathrm{comp}}\|/\|g\|$ is
about $3.0\%$ for Test~1 and $8.1$--$8.6\%$ for Test~2, where it is
the larger part of the error, while the reconstruction does not impose
real-valued initial states. In all runs every iterate satisfied the bounds $R$
and $M$, the stopping criterion was met, and the relative gradient of
the least-squares problems was below $3\cdot10^{-16}$. The observed
amplitude $R_{\mathrm{obs}}$ is $3.02$, $4.32$ and at most $3.90$ for
Tests~1--3. In Tests~2 and~3 it exceeds $A$ because the amplitude grows
during the evolution; for instance, the ring of Test~2 partly focuses
toward its centre.

In Figure~\ref{fig:test1}, no structure of one component appears in
the reconstruction of the other.

\begin{table}[htbp]
\centering
\caption{Relative errors \eqref{eq:num-errors}--\eqref{eq:num-errors2}
in percent, number of Picard iterations, observed step ratio
$q_{\mathrm{obs}}$ and observed amplitude $R_{\mathrm{obs}}$. For
$\delta>0$, one noise realization (fixed seed).}
\label{tab:recon}
\footnotesize
\begin{tabular}{cccccccccc}
\hline
Test & $\delta$ & $E_1$ & $E_2$ & $E$ & $E_{\mathrm{modal}}$ & $E_{\mathrm{proj}}$ & it. & $q_{\mathrm{obs}}$ & $R_{\mathrm{obs}}$ \\
\hline
1 & $0$    & $4.46$ & $3.84$ & $4.09$ & $4.52$ & $1.96$ & $9$ & $0.241$ & $3.02$ \\
  & $5\%$  & $4.36$ & $3.83$ & $4.04$ & $4.47$ &        & $9$ & $0.240$ & $3.02$ \\
  & $10\%$ & $4.33$ & $3.87$ & $4.05$ & $4.48$ &        & $9$ & $0.239$ & $3.02$ \\
  & $20\%$ & $4.48$ & $4.07$ & $4.24$ & $4.64$ &        & $9$ & $0.236$ & $3.02$ \\
\hline
2 & $0$    & $10.44$ & $9.89$ & $10.26$ & $11.35$ & $5.40$ & $14$ & $0.472$ & $4.32$ \\
  & $5\%$  & $10.57$ & $9.93$ & $10.36$ & $11.44$ &        & $14$ & $0.479$ & $4.32$ \\
  & $10\%$ & $10.72$ & $10.02$ & $10.49$ & $11.56$ &       & $14$ & $0.489$ & $4.32$ \\
  & $20\%$ & $11.09$ & $10.35$ & $10.85$ & $11.88$ &       & $14$ & $0.506$ & $4.32$ \\
\hline
3 & $0$    & $4.66$ & $5.08$ & $4.87$ & $5.21$ & $2.21$ & $10$ & $0.414$ & $3.86$ \\
  & $5\%$  & $4.68$ & $5.19$ & $4.94$ & $5.27$ &        & $10$ & $0.415$ & $3.87$ \\
  & $10\%$ & $4.80$ & $5.37$ & $5.09$ & $5.41$ &        & $10$ & $0.416$ & $3.88$ \\
  & $20\%$ & $5.28$ & $5.92$ & $5.60$ & $5.89$ &        & $10$ & $0.418$ & $3.90$ \\
\hline
\end{tabular}
\end{table}

\begin{figure}[htbp]
\centering
\begin{subfigure}[b]{0.48\textwidth}
\centering
\includegraphics[width=\linewidth]{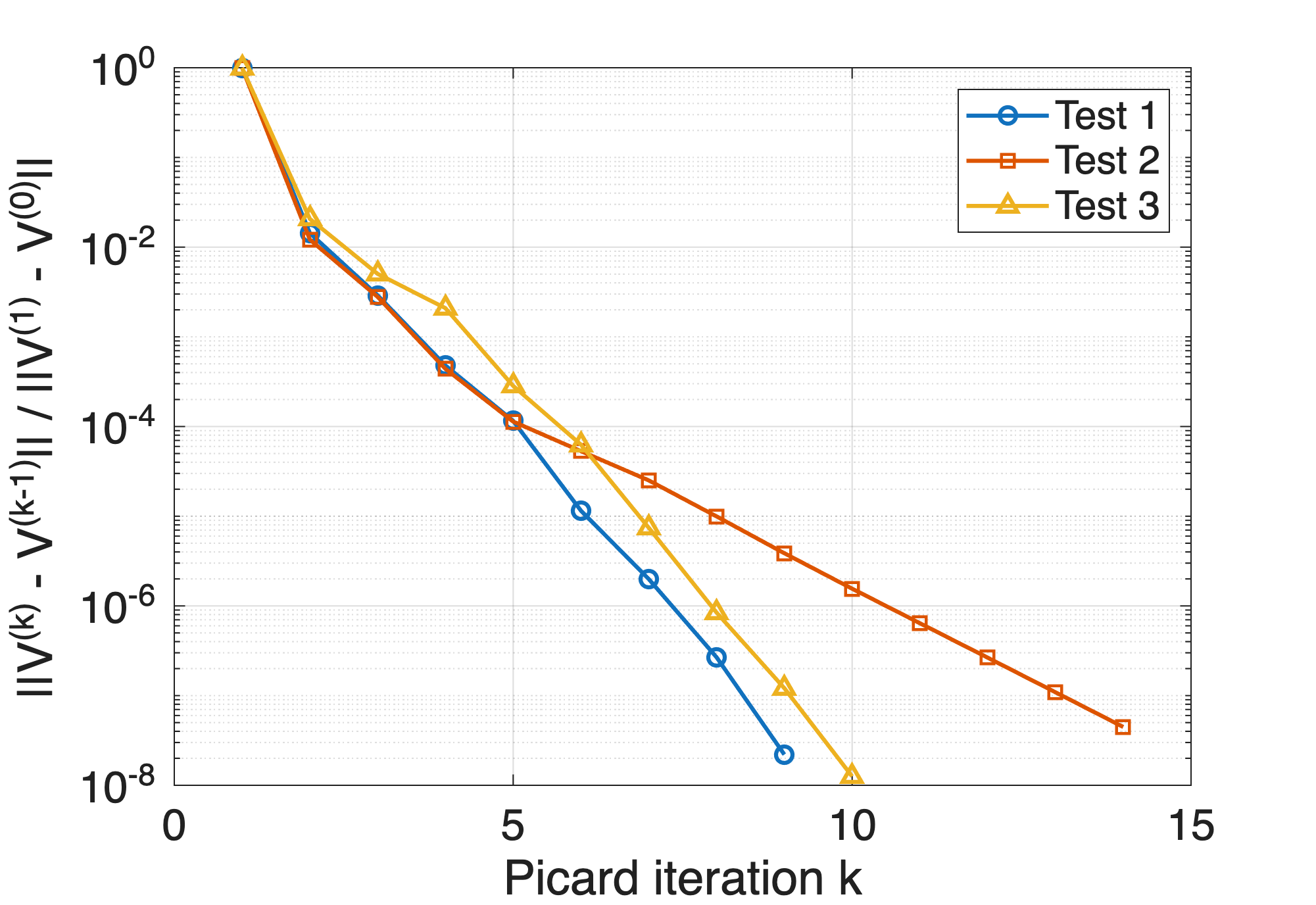}
\caption{Tests 1--3}
\end{subfigure}\hfill
\begin{subfigure}[b]{0.48\textwidth}
\centering
\includegraphics[width=\linewidth]{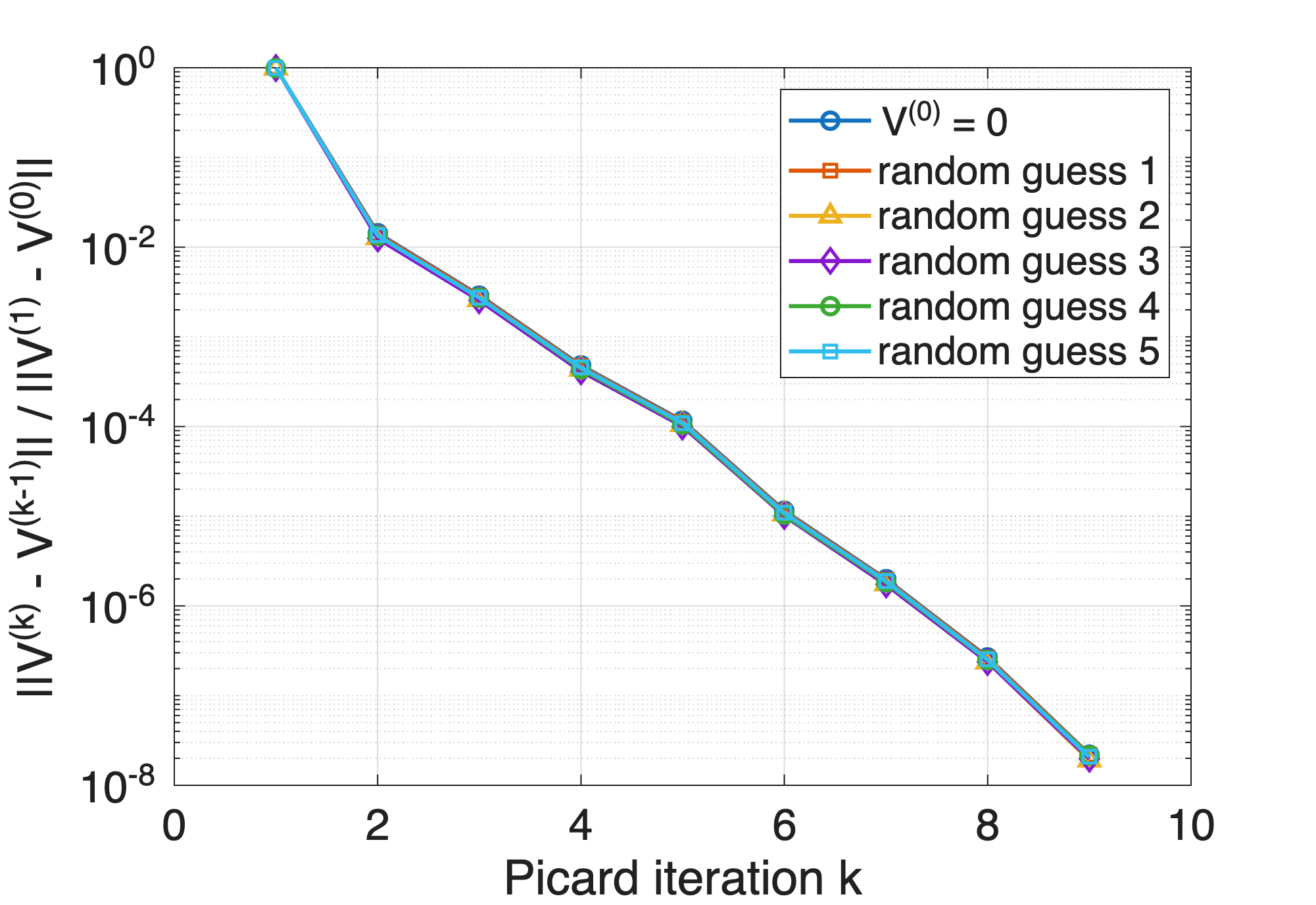}
\caption{Test 1, six initial guesses}
\end{subfigure}
\caption{Convergence of the Picard iteration with $\delta=0$: the steps
$\|V^{(k)}-V^{(k-1)}\|$ in the norm \eqref{eq:weightednorm}, divided by
the first step. (a) Tests~1--3 from $V^{(0)}=0$. (b) Test~1 from
$V^{(0)}=0$ and from five random initial guesses; the six curves
coincide.}
\label{fig:picard}
\end{figure}

Theorem~\ref{thm:contraction} predicts convergence from every initial
guess in $\mathcal H_K^R$. Figure~\ref{fig:picard}(a) shows the steps
$\|V^{(k)}-V^{(k-1)}\|$ in the norm \eqref{eq:weightednorm}, divided by
the first step, for the three tests with $\delta=0$. In the same norm we
report the observed step ratio
\[
q_{\mathrm{obs}}
:=
\max_{k\ge3}
\frac{\|V^{(k)}-V^{(k-1)}\|}{\|V^{(k-1)}-V^{(k-2)}\|},
\]
leaving out the first step, which starts from $V^{(0)}=0$. This is a
property of the computed iterates, not an evaluation of the contraction
constant of Theorem~\ref{thm:contraction}. Figure~\ref{fig:picard}(b)
shows Test~1 with $\delta=0$ started from $V^{(0)}=0$ and from $5$
random initial guesses. In each guess every mode of every component is
a random combination of $\sin(p\pi(x+1)/2)\sin(q\pi(y+1)/2)$,
$p,q\le3$, and the guess is scaled so that $\max_{j,\x,t}|u_j^N|=A$.
All five guesses satisfy the bounds $R$ and $M$: their amplitude is
$A$, and their discrete $H^4$ norms are between $61$ and $86$, against
$M=15940$. All six runs need $9$ iterations, and the final
reconstructions differ from the one started at $V^{(0)}=0$ by at most
$1.2\cdot10^{-6}\%$ in the relative $L^2$ norm, so the tested initial
guesses lead to practically identical reconstructions. Without noise the iteration needs $9$, $14$ and $10$
steps for Tests~1--3, with $q_{\mathrm{obs}}=0.241$, $0.472$ and
$0.414$.

For the stress test with the letters Y and X ($N=16$) we obtain
$E=7.38\%$ with $\delta=0$ and $E=8.13\%$ with $\delta=10\%$, with
$E_{\mathrm{proj}}=4.69\%$.

\subsection{Effect of the coupling}
\label{sec:numcoupling}

To isolate the role of the coupling, we generate the data of Test~1 with
$\kappa_{\mathrm{true}}\in\{0,\,0.5,\,1,\,2\}$ and reconstruct each data
set in two ways: with the correct coupling $\kappa=\kappa_{\mathrm{true}}$,
and with the decoupled model $\kappa=0$. The second choice amounts to
applying the scalar method of \cite{NeupaneNguyen2026NLS} to each
component separately. For $\kappa_{\mathrm{true}}=0$ the two
reconstructions coincide by construction. The results are listed in
Table~\ref{tab:coupling}.

The coupling signal $D_{\kappa,N}$ grows from $6.24\%$ at
$\kappa_{\mathrm{true}}=0.5$ to $25.66\%$ at $\kappa_{\mathrm{true}}=2$,
roughly in proportion to $\kappa_{\mathrm{true}}$ in the tested range,
and is well above the projected noise level $\delta_N\approx2.0\%$ at
$\delta=5\%$. With the correct coupling, the error stays between
$4.03\%$ and $4.40\%$ for all $\kappa_{\mathrm{true}}$. The decoupled
reconstruction degrades to $7.55\%$, $14.85\%$ and $31.08\%$ for
$\kappa_{\mathrm{true}}=0.5$, $1$ and $2$; in this range its error is
about $1.2\,D_{\kappa,N}$, so the error caused by ignoring cross-phase
modulation is of the size of the coupling signal in the data. With
$5\%$ noise the mean errors change by less than $0.1$ percentage points,
and the difference between the two reconstructions, at least $3.4$
percentage points, is much larger than the standard deviations over the
noise realizations, which are at most $0.16$ percentage points.

\begin{table}[htbp]
\centering
\caption{Test~1 with coupled and decoupled reconstruction.
$D_{\kappa,N}$ is defined in \eqref{eq:num-Dkappa}; the errors are $E$
from \eqref{eq:num-errors}, in percent. For $\delta=5\%$, means $\pm$
standard deviations over $5$ noise realizations.}
\label{tab:coupling}
\begin{tabular}{cccccc}
\hline
& & \multicolumn{2}{c}{$\delta=0$} & \multicolumn{2}{c}{$\delta=5\%$}\\
$\kappa_{\mathrm{true}}$ & $D_{\kappa_{\mathrm{true}},N}$
& coupled & decoupled & coupled & decoupled \\
\hline
$0$   & $0$     & $4.03$ & $4.03$  & $4.09\pm0.07$ & $4.09\pm0.07$ \\
$0.5$ & $6.24$  & $4.04$ & $7.55$  & $4.10\pm0.07$ & $7.53\pm0.11$ \\
$1$   & $12.63$ & $4.09$ & $14.85$ & $4.15\pm0.08$ & $14.82\pm0.12$ \\
$2$   & $25.66$ & $4.40$ & $31.08$ & $4.45\pm0.16$ & $31.05\pm0.13$ \\
\hline
\end{tabular}
\end{table}

\begin{figure}[htbp]
\centering
\begin{subfigure}[b]{0.31\textwidth}
\centering
\includegraphics[width=\linewidth]{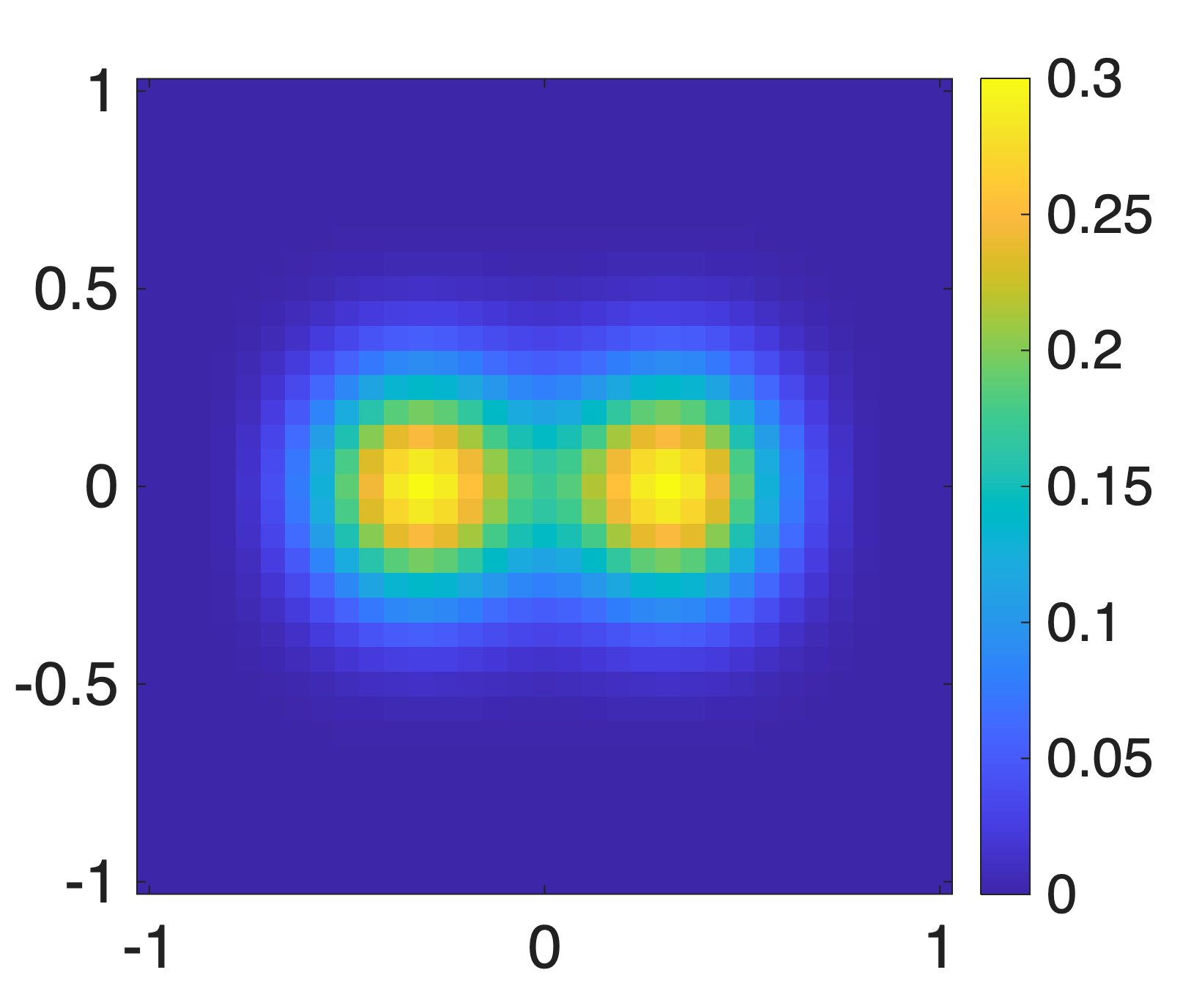}
\caption{True $g_2$}
\end{subfigure}\hfill
\begin{subfigure}[b]{0.31\textwidth}
\centering
\includegraphics[width=\linewidth]{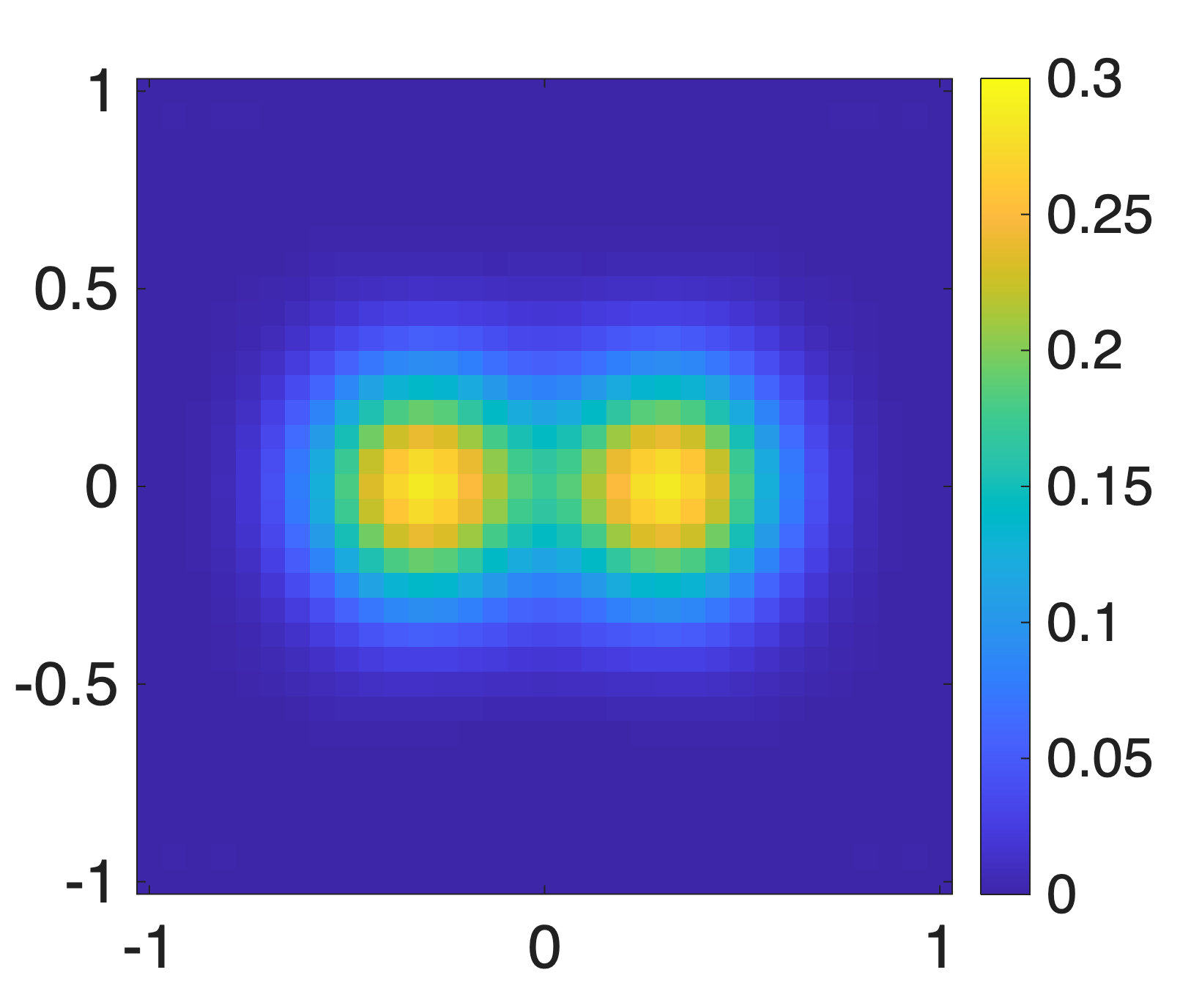}
\caption{Coupled model}
\end{subfigure}\hfill
\begin{subfigure}[b]{0.31\textwidth}
\centering
\includegraphics[width=\linewidth]{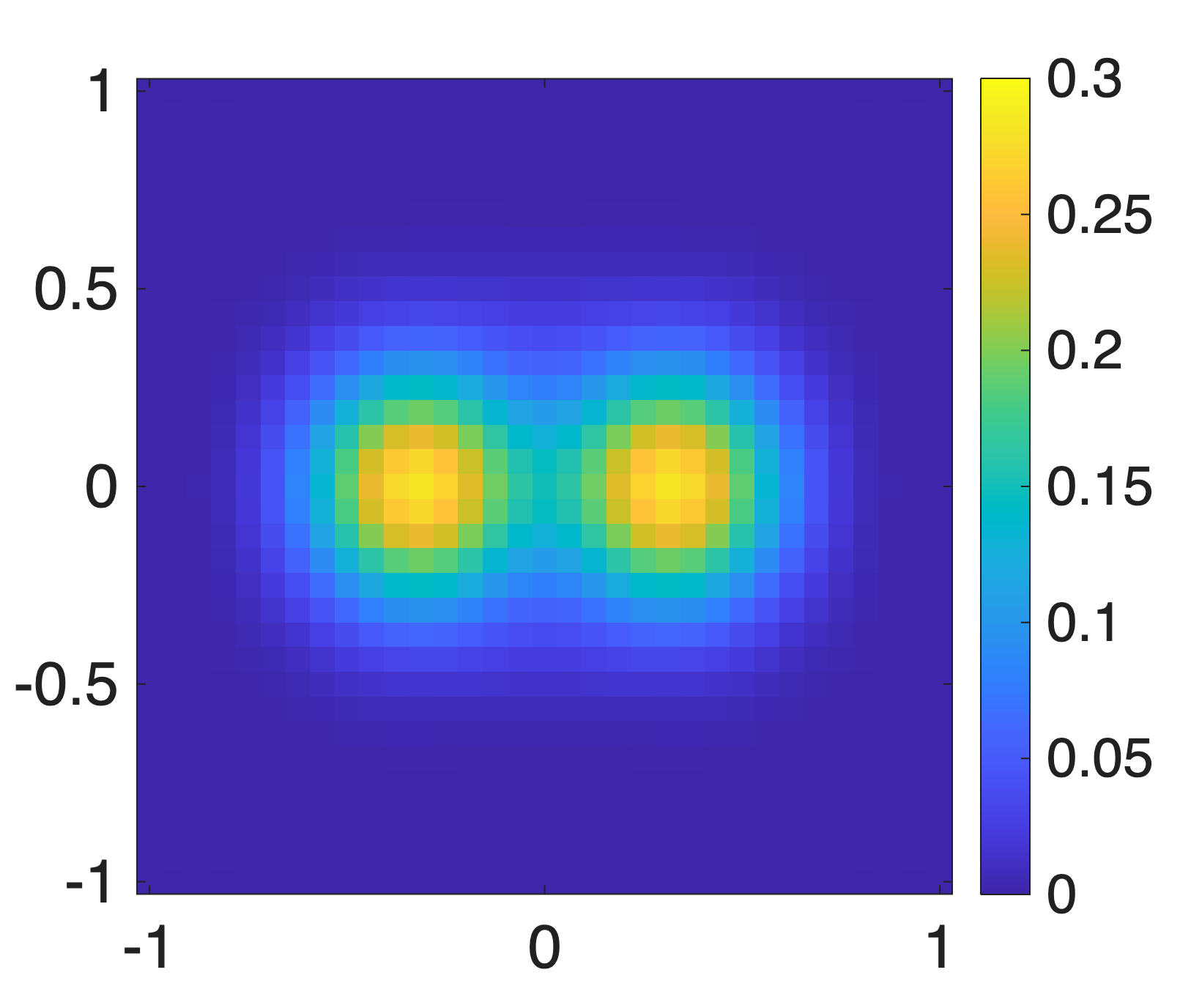}
\caption{Decoupled model}
\end{subfigure}

\medskip
\begin{subfigure}[b]{0.31\textwidth}
\centering
\includegraphics[width=\linewidth]{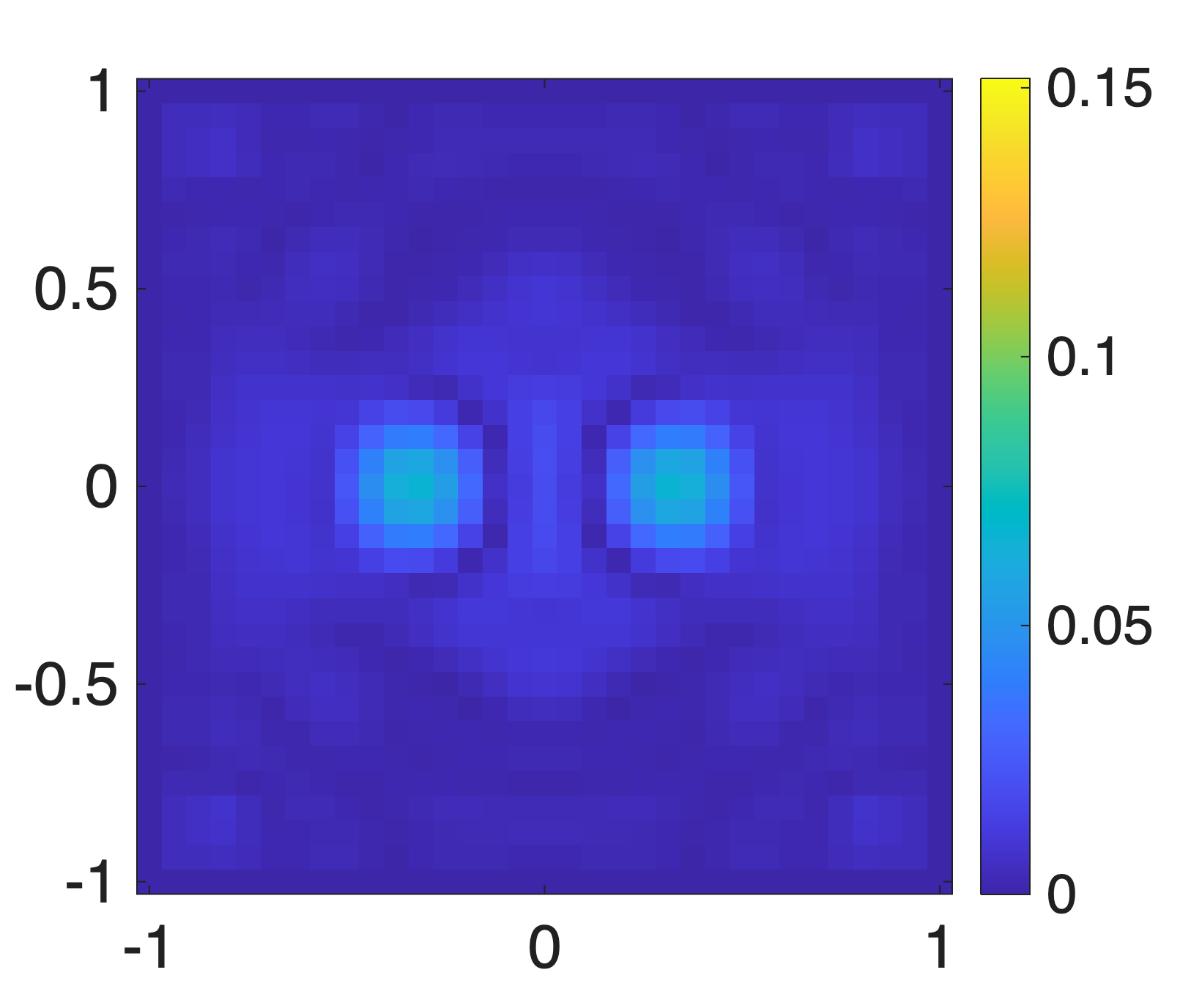}
\caption{Error, coupled}
\end{subfigure}\qquad
\begin{subfigure}[b]{0.31\textwidth}
\centering
\includegraphics[width=\linewidth]{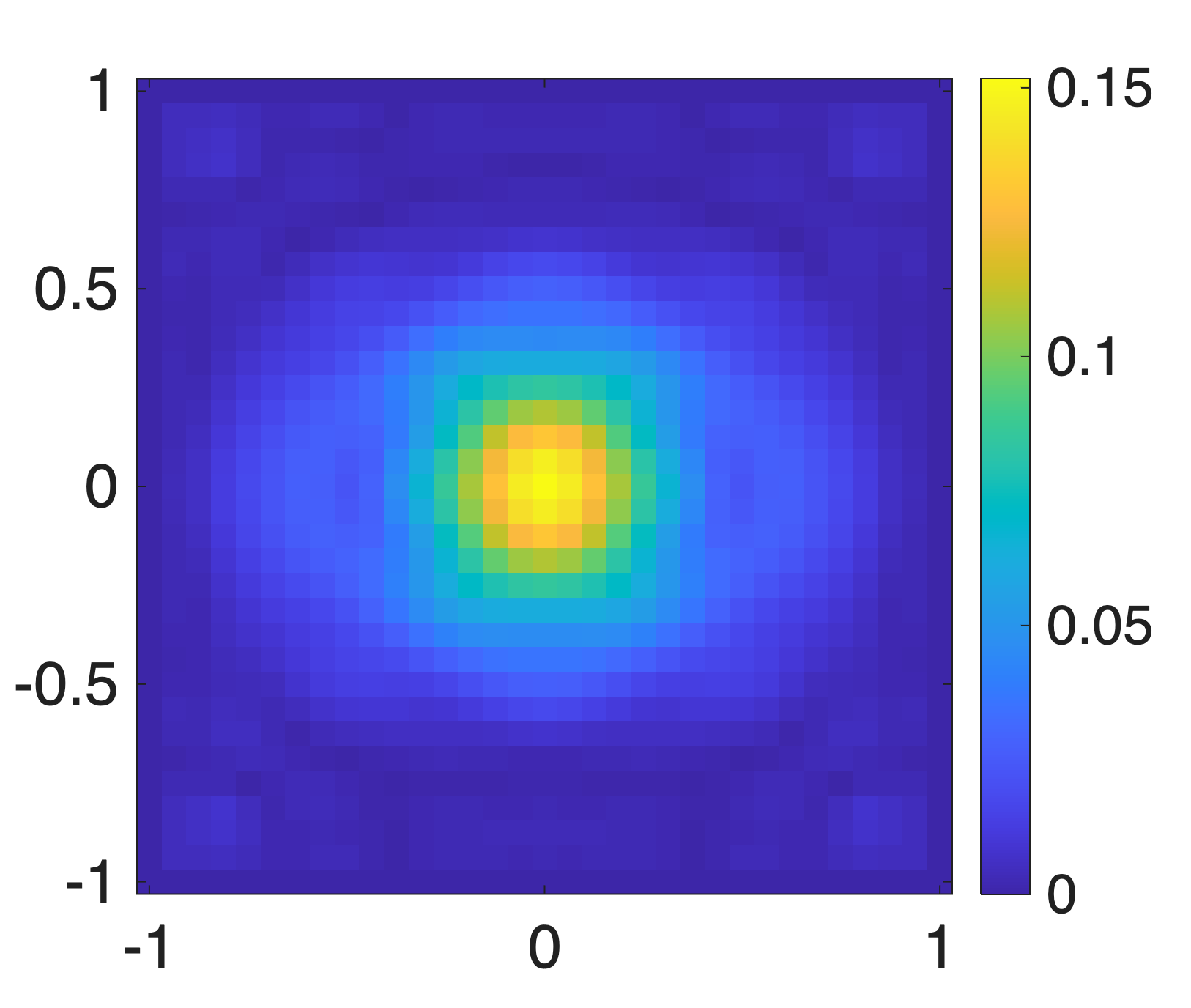}
\caption{Error, decoupled}
\end{subfigure}
\caption{Pump--probe test with $\delta=0$: the weak probe $g_2$, true and
reconstructed with the coupled and with the decoupled model (real parts),
and the relative pointwise errors $|g_2^{\mathrm{comp}}-g_2|/\max|g_2|$ of
the complex reconstructions on a common color scale.}
\label{fig:probe}
\end{figure}

In a second experiment, a strong pump drives a weak probe. Here
$\kappa=1$, $g_1$ has $\phi_1=e^{-(x^2+y^2)/0.35^2}$ and amplitude $A$,
and $g_2$ has the two-bump profile of Test~1 and amplitude $A/10$. The
pump modulates the phase of the probe through the cross-phase term
$\kappa|u_1|^2u_2$, while the probe has little effect on the pump.
Figure~\ref{fig:probe} compares the probe reconstructed with the coupled
and with the decoupled model. For $\delta=0$ the probe error is
$E_2=4.37\%$ with the coupled model and $E_2=13.14\%$ with the decoupled
one; for $\delta=5\%$ it is $4.97\pm0.15\%$ and $13.45\pm0.55\%$. The pump error is
about $2.5\%$ in both cases. Since the probe is ten times weaker than
the pump, the total error $E$ changes only from $2.52\%$ to $2.94\%$
without noise, and the effect of the coupling is visible in $E_2$: the
decoupled model has no cross-phase term, so it can account for the
phase modulation of the probe by the pump only through a change of the
probe's initial state.

\subsection{Effect of the temporal truncation}
\label{sec:numtrunc}

Corollary~\ref{cor:gstability} bounds the error by the projection error
$\|w(\cdot,0)\|$ plus a term that contains the truncation residual
$\mathcal E_{N,\mathbb R}$ and is amplified by $C_N=(N+1)/\sqrt T$. For fixed $R$ and $\Gamma$, the sufficient threshold
$\lambda_{\mathrm{stab}}$ depends on $N$ through $C_A=\|S_N\|_2^2$. A larger $N$ improves the
approximation of $u$ in $L^2(0,T;e^{-2t}dt)$, but this does not imply that
the endpoint error $E_{\mathrm{proj}}$ or the residual decreases
monotonically, and Table~\ref{tab:trunc} reports how they behave. Over
the tested range, $\|S_N\|_2$ grows from $301$ at $N=6$ to $1628$ at
$N=16$, as described by Lemma~\ref{lem:DN}. For Test~2 with $\delta=0$
and $\lambda,\epsilon$ fixed, the table lists $E_{\mathrm{proj}}$, the
relative residual
\[
\eta_N
:=
\frac{\|\mathcal E_{N,\mathbb R}\|_{L^2(\Omega)^{2K(N+1)}}}
{\|\Delta V_N^*\|_{L^2(\Omega)^{2K(N+1)}}},
\]
and the errors $E_{\mathrm{modal}}$ and $E$. The numerator is computed
from the forward solution through the endpoint residual identity
\eqref{eq:residual_identity}, which requires no spatial derivatives; the
denominator uses the discrete Laplacian. The residual is normalized by
$\Delta V_N^*$ because it is the defect of the reduced equation, in
which $\Delta V_N^*$ is the leading term.
Over the tested range, $E_{\mathrm{proj}}$ and $\eta_N$ decrease
monotonically, from $32.2\%$ and $63.0\%$ at $N=6$ to $2.5\%$ and
$10.6\%$ at $N=16$. The error $E$ is not monotone: it decreases from
$28.5\%$ at $N=6$ to $10.3\%$ at $N=12$, increases to $12.1\%$ at
$N=14$, and is smallest at $N=16$ with $6.8\%$; $E_{\mathrm{modal}}$
behaves in the same way. For Test~2 the baseline $N=12$, chosen on
Test~1, is therefore not the best choice. This is consistent with the
projection residual of Test~2 itself: at $\delta=5\%$, $\rho_N$ is
still $8.16\%$ at $N=12$ and reaches the noise level only at $N=19$.
A single $N$ for all tests is a compromise between data with different
temporal content; a choice of $N$ from the curve $\rho_N$ of each data
set would select a larger $N$ for Test~2. Within the tested range, the
growth of $C_N$ and $\|S_N\|_2$ in Corollary~\ref{cor:gstability} does
not show as an increase of $E$; the corollary gives only an upper
bound. In all cases reported in Tables~\ref{tab:recon} and~\ref{tab:trunc},
$E_{\mathrm{modal}}>E$, so the reconstruction is closer in
$L^2(\Omega)^K$ to $g$ than to $g_N^*$. The gap is largest at $N=6$,
where $E_{\mathrm{modal}}=52.56\%$, $E=28.51\%$, and the projection
error is $E_{\mathrm{proj}}=32.19\%$.

\begin{table}[htbp]
\centering
\caption{Test~2 with $\delta=0$: dependence on the truncation level $N$.
Errors and $\eta_N$ in percent.}
\label{tab:trunc}
\small
\begin{tabular}{ccccc}
\hline
$N$ & $E_{\mathrm{proj}}$ & $\eta_N$ & $E_{\mathrm{modal}}$ & $E$ \\
\hline
$6$  & $32.19$ & $63.00$ & $52.56$ & $28.51$ \\
$8$  & $15.67$ & $36.63$ & $26.25$ & $22.14$ \\
$10$ & $10.22$ & $28.67$ & $14.48$ & $12.08$ \\
$12$ & $5.40$  & $17.79$ & $11.35$ & $10.26$ \\
$14$ & $3.24$  & $12.16$ & $12.44$ & $12.11$ \\
$16$ & $2.49$  & $10.60$ & $7.15$  & $6.80$ \\
\hline
\end{tabular}
\end{table}

\subsection{A three-component example}
\label{sec:numK3}

\begin{figure}[htbp]
\centering
\begin{subfigure}[b]{0.31\textwidth}
\centering
\includegraphics[width=\linewidth]{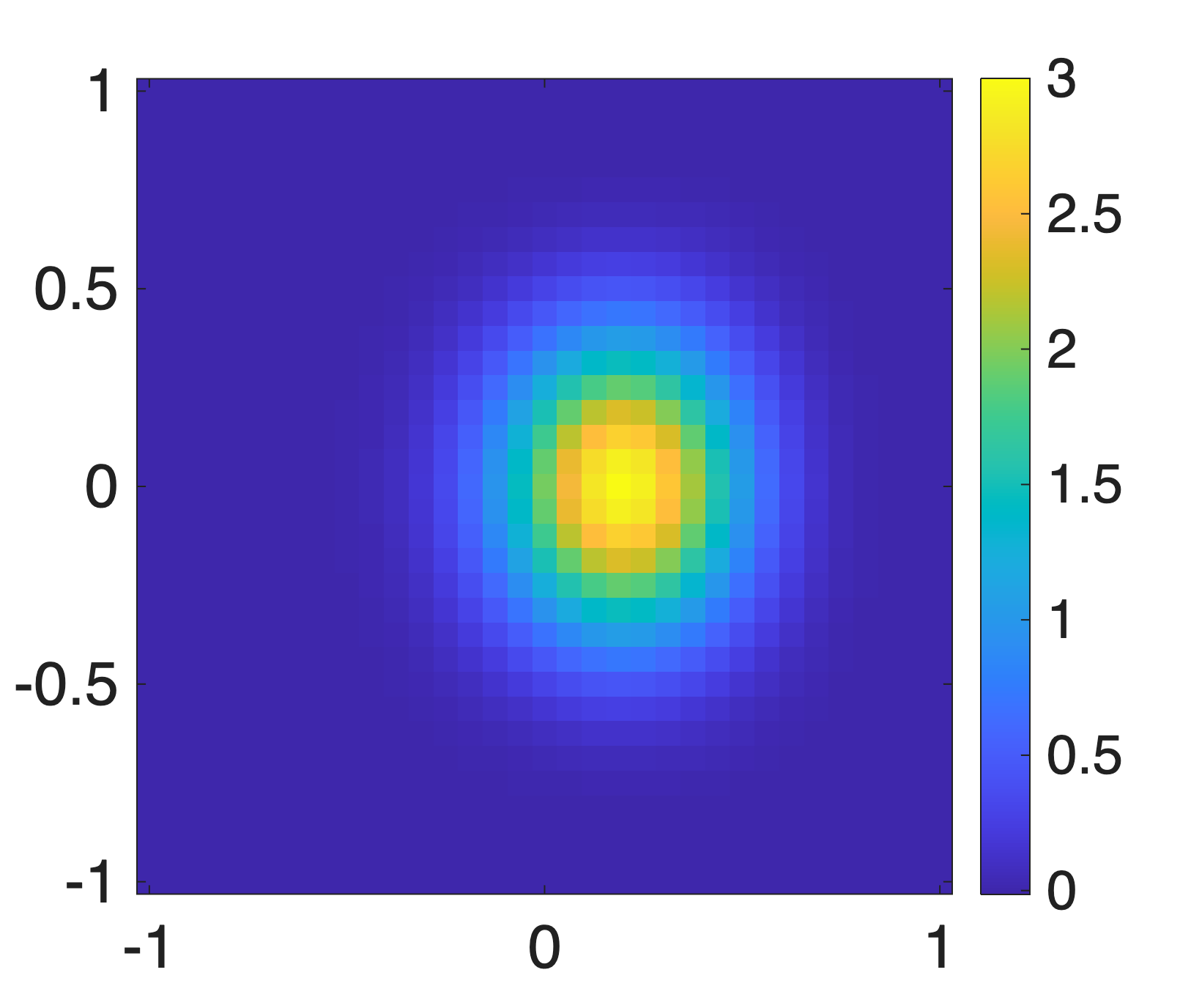}
\caption{True $g_1$}
\end{subfigure}\hfill
\begin{subfigure}[b]{0.31\textwidth}
\centering
\includegraphics[width=\linewidth]{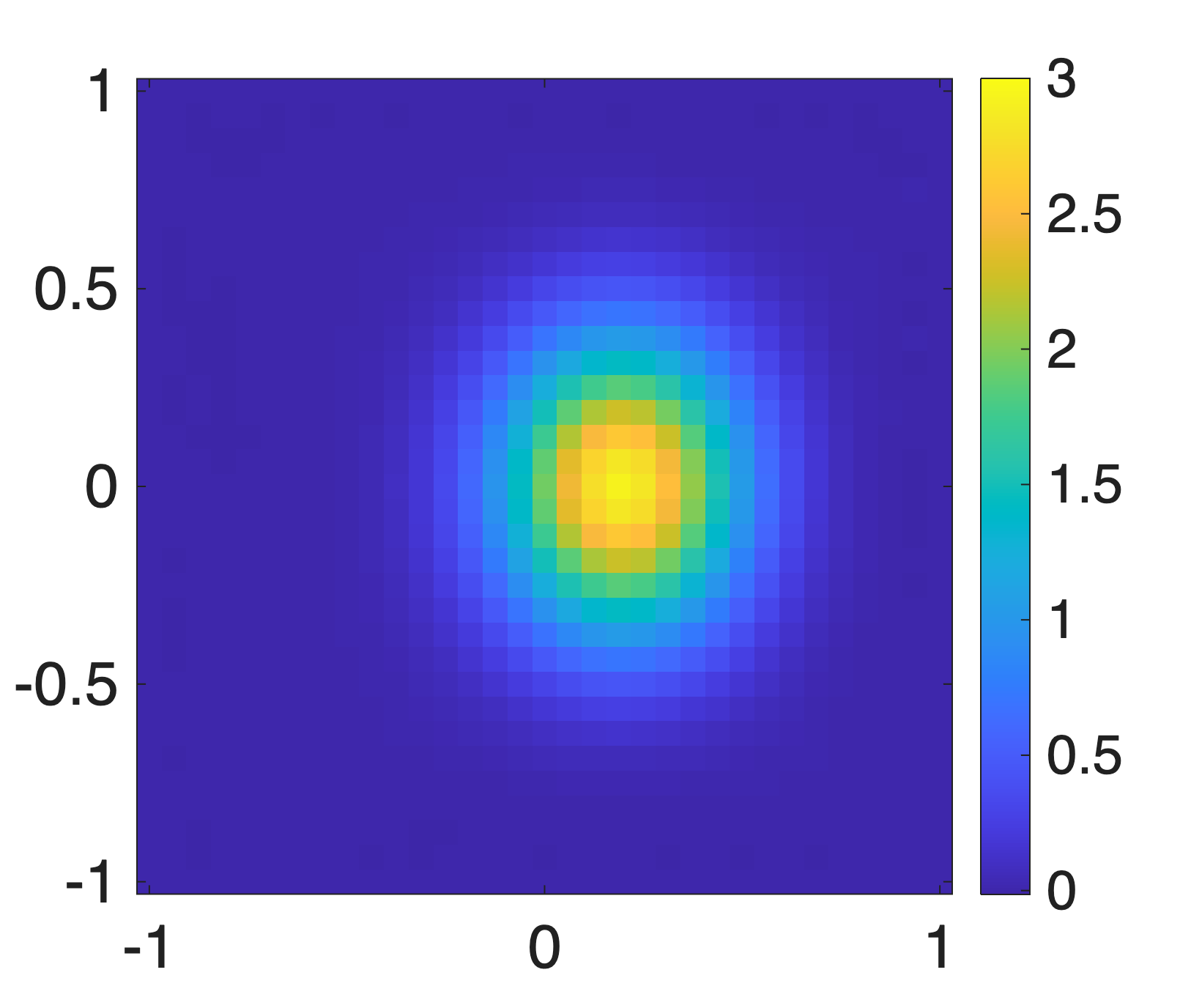}
\caption{Computed $\mathrm{Re}\,g_1$}
\end{subfigure}\hfill
\begin{subfigure}[b]{0.31\textwidth}
\centering
\includegraphics[width=\linewidth]{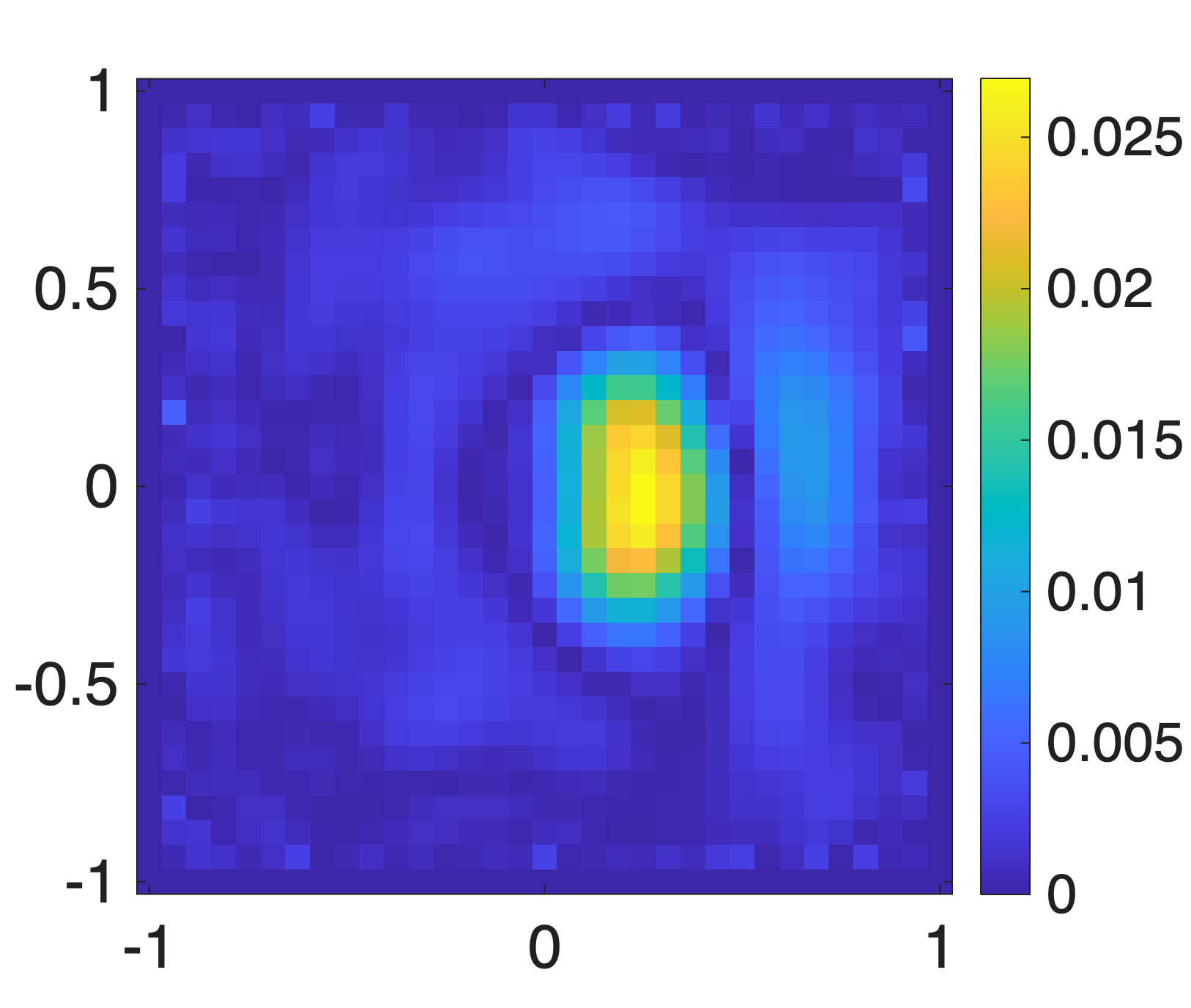}
\caption{Error $\mathrm{Re}\,g_1$}
\end{subfigure}

\medskip
\begin{subfigure}[b]{0.31\textwidth}
\centering
\includegraphics[width=\linewidth]{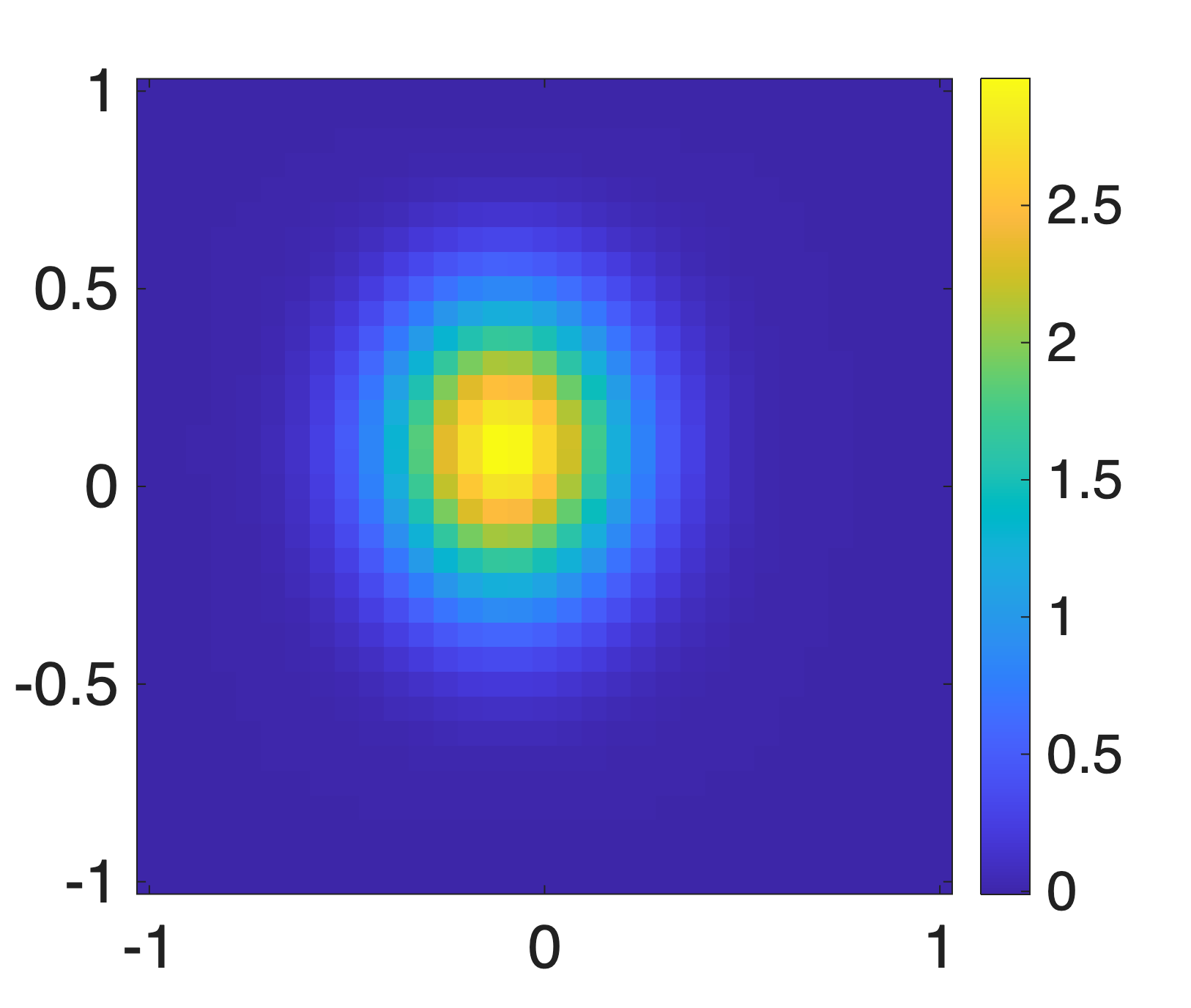}
\caption{True $g_2$}
\end{subfigure}\hfill
\begin{subfigure}[b]{0.31\textwidth}
\centering
\includegraphics[width=\linewidth]{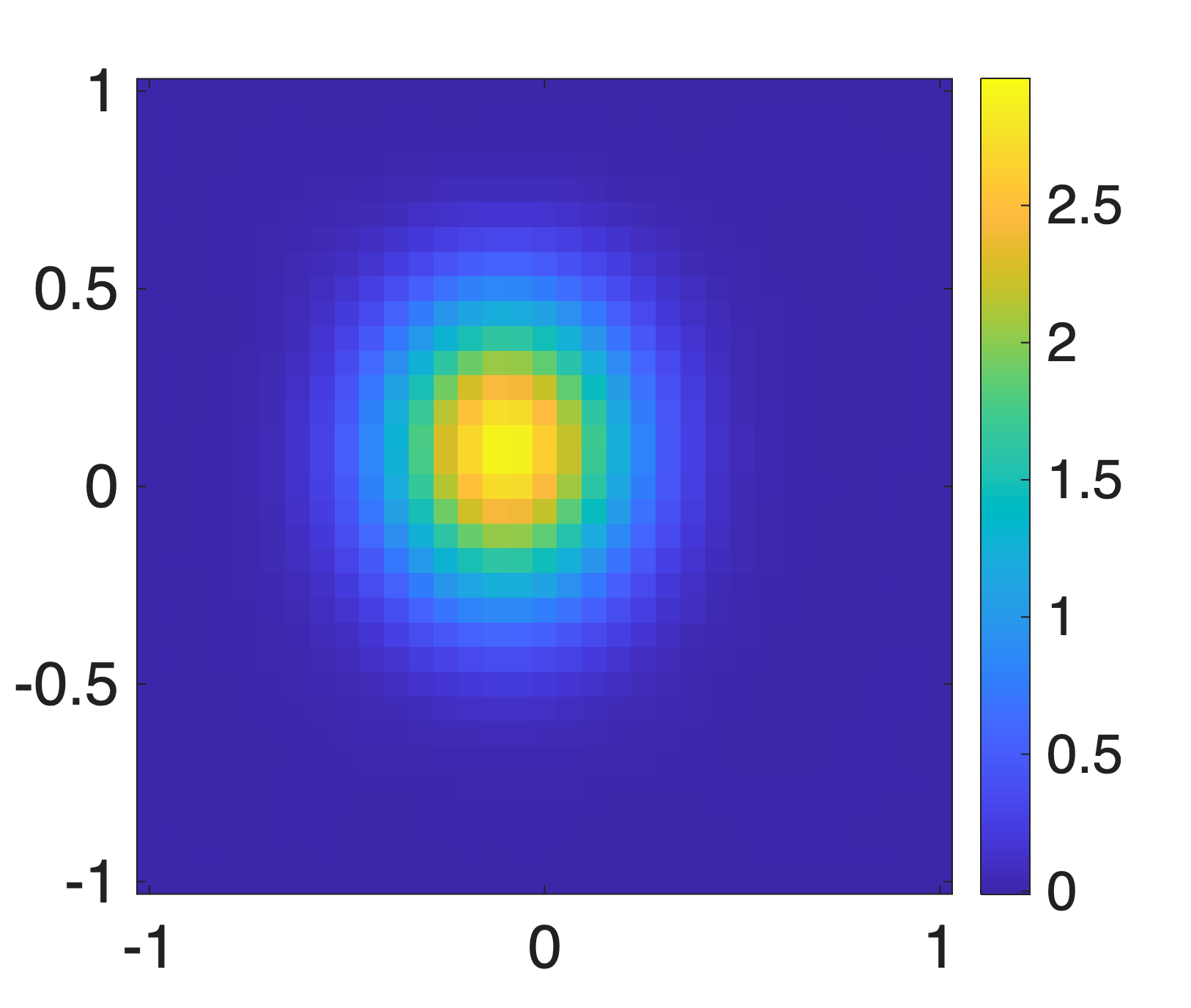}
\caption{Computed $\mathrm{Re}\,g_2$}
\end{subfigure}\hfill
\begin{subfigure}[b]{0.31\textwidth}
\centering
\includegraphics[width=\linewidth]{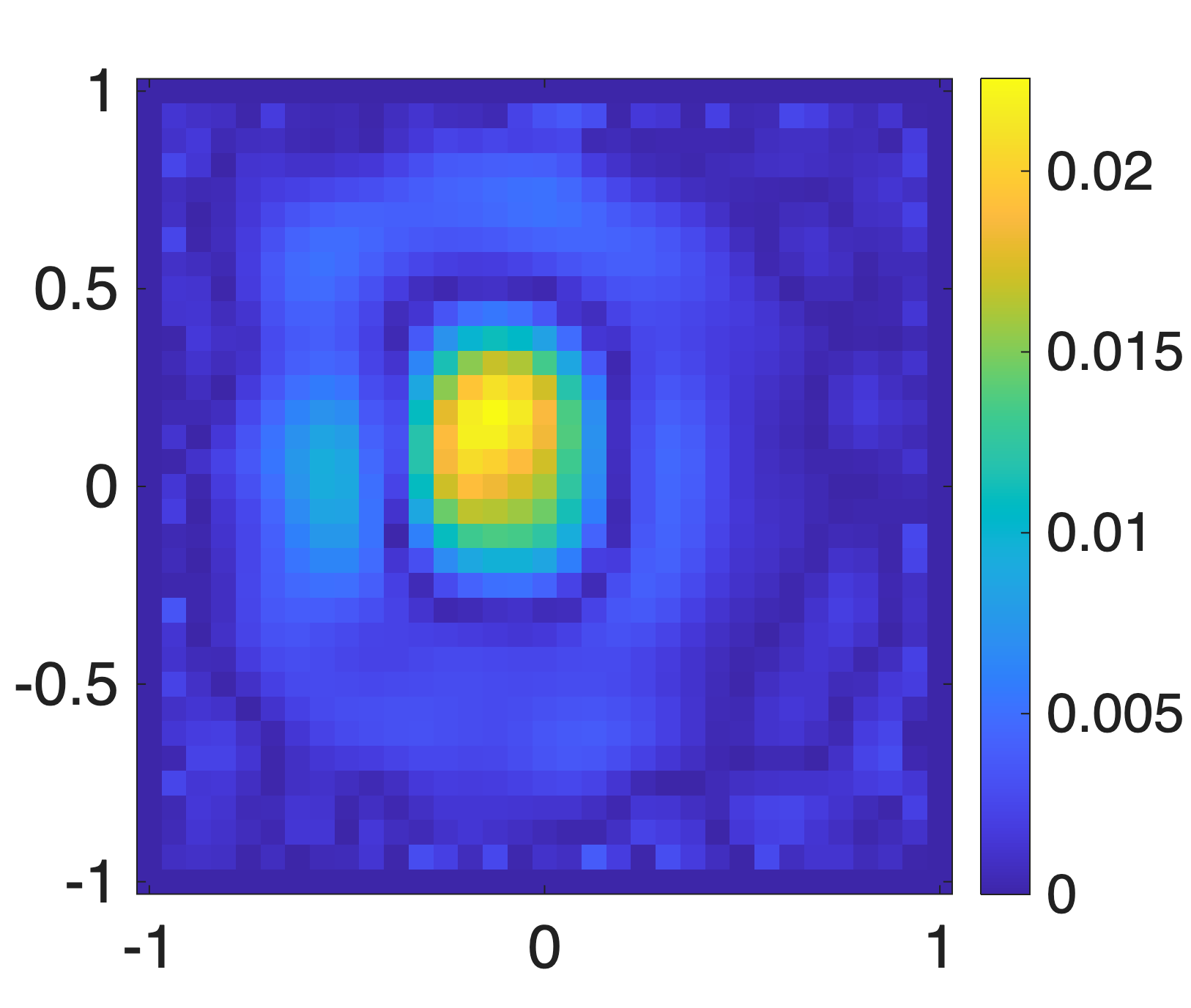}
\caption{Error $\mathrm{Re}\,g_2$}
\end{subfigure}

\medskip
\begin{subfigure}[b]{0.31\textwidth}
\centering
\includegraphics[width=\linewidth]{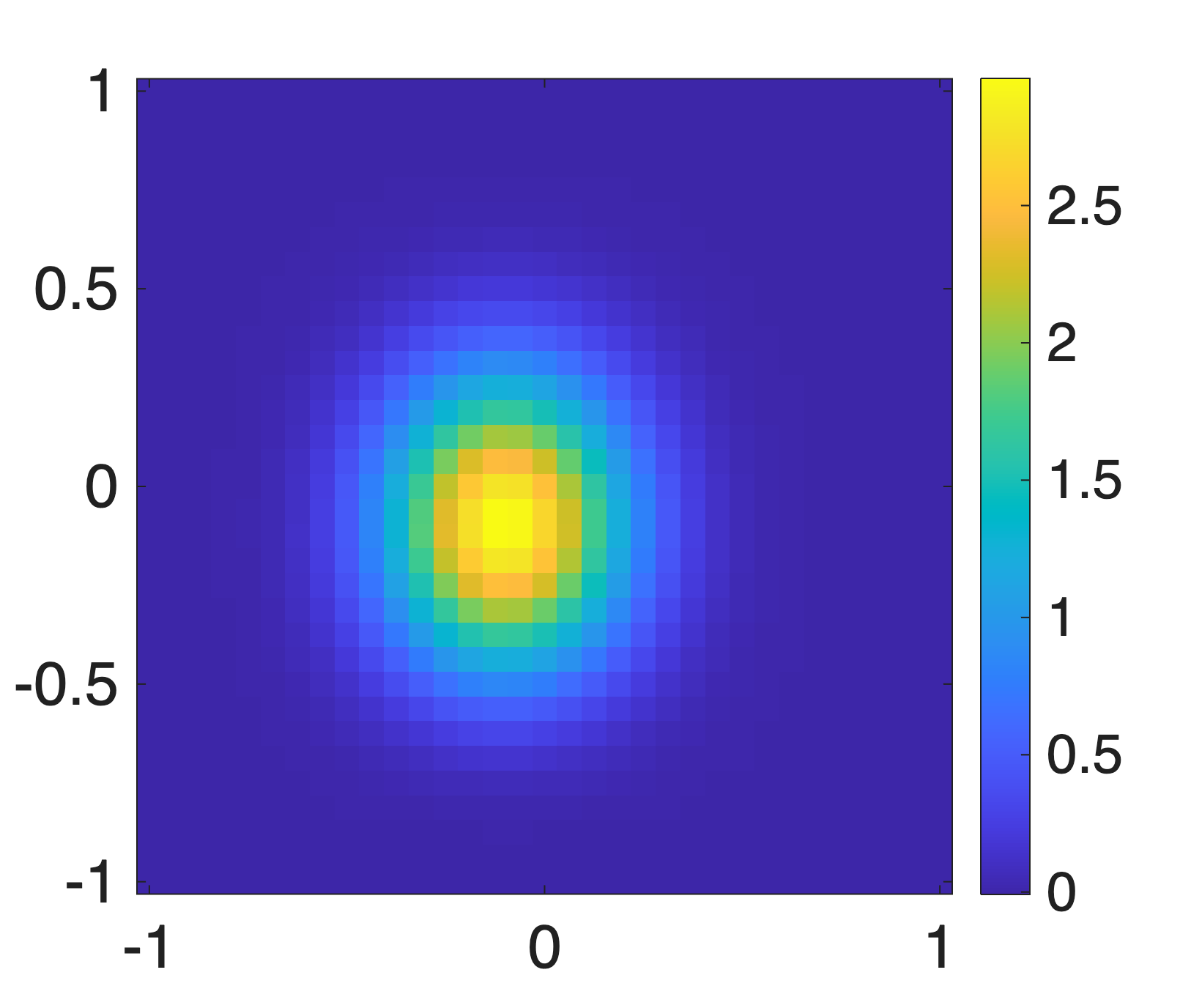}
\caption{True $g_3$}
\end{subfigure}\hfill
\begin{subfigure}[b]{0.31\textwidth}
\centering
\includegraphics[width=\linewidth]{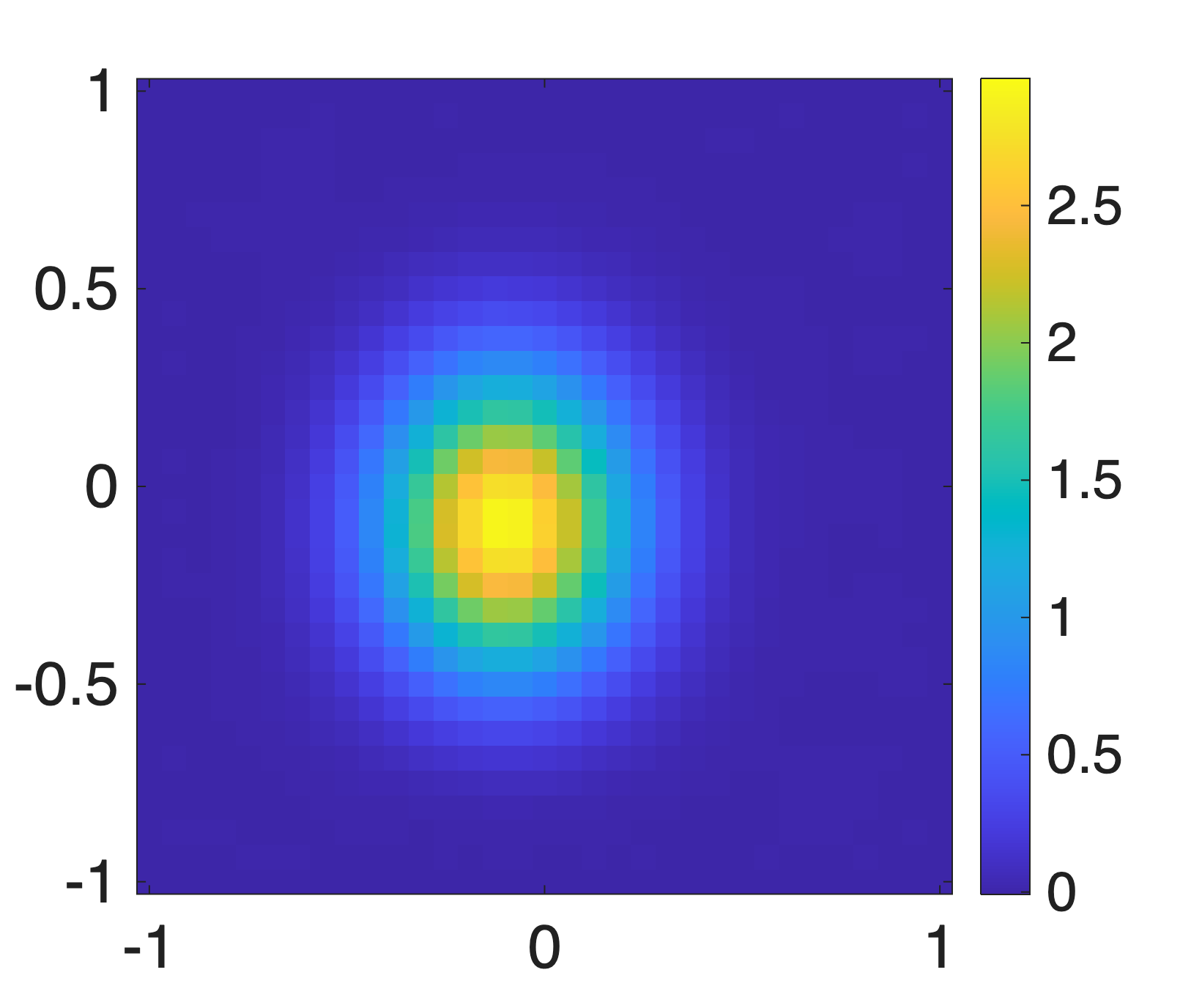}
\caption{Computed $\mathrm{Re}\,g_3$}
\end{subfigure}\hfill
\begin{subfigure}[b]{0.31\textwidth}
\centering
\includegraphics[width=\linewidth]{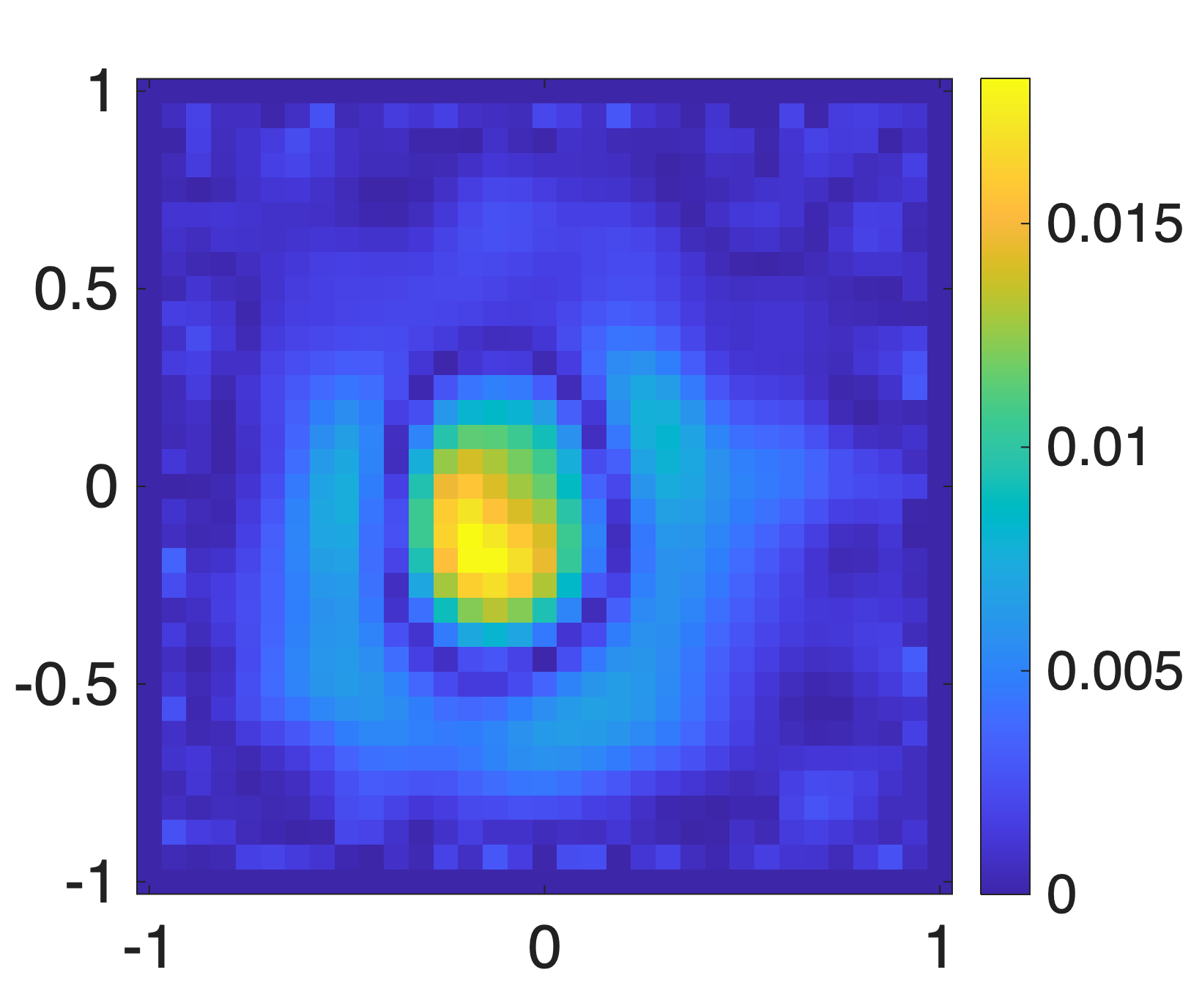}
\caption{Error $\mathrm{Re}\,g_3$}
\end{subfigure}
\caption{Three-component Manakov system with $\delta=10\%$: true initial
states, real parts of the computed initial states, and the relative
pointwise error of the real part
$|\mathrm{Re}(g_j^{\mathrm{comp}}-g_j)|/\max|\mathrm{Re}\,g_j|$. The
spurious imaginary part of the reconstruction ($1.8\%$ of $\|g\|$) is not
shown.}
\label{fig:K3}
\end{figure}

Finally, we take $K=3$ and $\gamma_{jk}=1$ for all $j,k$, the
three-component Manakov system. Then
$\|\Gamma\|_\infty=\||\Gamma|\|_2=3$, so Lemma~\ref{lem:lipschitz} gives
$L_{3,N}=9R^2$. The initial states are real, with
$\phi_j=\exp\!\big(-(x-c_j)^2/0.32^2-(y-d_j)^2/0.40^2\big)$ and
$(c_j,d_j)=\big(0.22\cos\frac{2\pi(j-1)}{3},\,0.13\sin\frac{2\pi(j-1)}{3}\big)$,
and all other parameters are as in Section~\ref{sec:numsetup}. Without
noise we obtain $E_1=3.06\%$, $E_2=2.53\%$, $E_3=2.40\%$ and
$E=2.68\%$; with $\delta=10\%$, $E_1=3.16\%$, $E_2=2.77\%$,
$E_3=2.45\%$ and $E=2.81\%$ (Figure~\ref{fig:K3}). This example demonstrates
successful reconstruction for $K=3$; since its initial states differ
from those of Tests~1--3, it is not a controlled comparison of accuracy
across the number of components.

\section{Concluding Remarks}
\label{sec:conclusion}
We have developed a Carleman--Picard framework for the inverse recovery
of initial data in $K$-component coupled nonlinear Schr\"odinger
systems from lateral Neumann measurements. After a finite-dimensional
time reduction, the inverse problem is transformed into an
overdetermined nonlinear elliptic system for the temporal modal
coefficients. The principal analytical contribution is a Lipschitz
estimate for the coupled modal nonlinearity obtained by bounding the
nonlinear product in the time variable and returning to modal
coordinates through Bessel's inequality and Parseval's identity. The
resulting constant depends only on the norms of the coupling matrix and
on a uniform bound for the truncated field, and carries no combinatorial
factor in the number of components or in the truncation level. Combined
with a componentwise Carleman estimate, this yields a globally
convergent reconstruction map that is a strict contraction for
sufficiently large Carleman parameter. We also established uniqueness
for the truncated reduced Cauchy problem and stability of both the modal
solution and the reconstructed initial state with respect to
perturbations in the projected boundary measurements. A separate
explicit computation of the temporal differentiation matrix shows that
the residual dependence of the convergence threshold on the truncation
level enters only through the linear modal term.

The numerical experiments for the two-component Manakov system
consider three tests with real, sign-changing and complex-valued
initial states, noise levels up to $20\%$ in the time-dependent Neumann
data, a comparison of the coupled and the decoupled reconstruction, and
the dependence on the truncation level. With fixed parameters, the
relative errors of the reconstructed initial states are between $4.0\%$
and $10.9\%$, and noise up to $20\%$ changes them by less than $0.8$
percentage points. The Picard iteration converged in at most $14$ steps
in these tests and, started from five random initial guesses, reached
practically identical reconstructions. In the tested configurations,
where the coupling signal in the data exceeds the projected noise level,
accounting for the coupling was essential: the decoupled reconstruction, which applies the scalar method to
each component, has errors between $7.5\%$ and $31\%$, about $1.2$ times
the coupling signal in the data, while the coupled reconstruction stays
between $4.0\%$ and $4.5\%$. In a pump--probe configuration, the coupled
model reduces the error of the weak probe from $13.1\%$ to $4.4\%$. A
single truncation level chosen on the smoothest test is a compromise
for data with faster temporal oscillations: for the ring and quadrupole
of Test~2, the error decreases from $10.3\%$ at $N=12$ to $6.8\%$ at
$N=16$.

The present analysis is formulated for the temporally truncated
reduced system. Corollary~\ref{cor:gstability} bounds the error of the
reconstructed initial state by the projection error and the truncation
residual, but it does not show that these quantities tend to zero as
$N\to\infty$, and the amplification factor $C_N$ grows with $N$. A
natural direction for future work is therefore to establish
convergence with respect to the temporal truncation parameter and to
study its interaction with measurement noise and regularization. Other
directions include inverse recovery for larger coupled systems, more
general coupling matrices, and extensions to additional nonlinear
dispersive systems.

\section*{Funding}
This research did not receive any specific grant from funding agencies in the public, commercial, or not-for-profit sectors.

\section*{Declaration of competing interest}
The author declares that he has no known competing financial interests or personal relationships that could have appeared to influence the work reported in this paper.

\section*{Code and data availability}
The MATLAB source code and saved numerical results for the experiments
in Section~\ref{sec:numerics} are available on Zenodo at
\url{https://doi.org/10.5281/zenodo.24735300}.

 \section*{Acknowledgments}
 The author thanks Dr. Loc H. Nguyen for his guidance and helpful discussions during this work.

\end{document}